\documentclass[reqno,11pt]{amsart}
\usepackage[margin=1in]{geometry}
\usepackage[T1]{fontenc}
\usepackage{lmodern}
\usepackage[english]{babel}
\usepackage{amssymb,amsmath,amsthm}
\usepackage{graphicx,booktabs,array,multirow}
\usepackage[shortlabels]{enumitem}
\usepackage{placeins,needspace}
\usepackage[numbers,sort&compress]{natbib}
\usepackage[colorlinks,linkcolor=blue,citecolor=black,urlcolor=blue]{hyperref}
\usepackage{bookmark}
\theoremstyle{plain}
\newtheorem{theorem}{Theorem}[section]
\newtheorem{lemma}[theorem]{Lemma}
\newtheorem{proposition}[theorem]{Proposition}
\newtheorem{definition}[theorem]{Definition}
\theoremstyle{definition}
\newtheorem{remark}[theorem]{Remark}
\numberwithin{equation}{section}

\newcommand{\e}{\mathrm{e}}
\newcommand{\dif}{\mathrm{d}}
\newcommand{\RR}{\mathbb{R}}
\newcommand{\EE}{\mathbb{E}}
\newcommand{\assumptionlink}[2]{\hyperref[#1]{#2}}
\newcounter{tabnote}
\renewcommand{\thetabnote}{\alph{tabnote}}
\newcommand{\tabnotemark}[1]{\textsuperscript{\ref{#1}}}
\newcommand{\tabnotetext}[1]{\par\refstepcounter{tabnote}\label{#1}%
  \textsuperscript{\thetabnote}\enspace\ignorespaces}
\allowdisplaybreaks[2]

\begin{document}
\title[LLNs and CLTs for Time-Periodic SDEs]{Laws of Large Numbers and Central Limit Theorems for Time-Periodic SDEs with H\"{o}lder Continuous Coefficients}
\author[P.~Chen]{Peng Chen}
\address[P.~Chen]{School of Mathematics, Nanjing University of Aeronautics and Astronautics, Nanjing, 211106, P.R. China}
\email{chenpengmath@nuaa.edu.cn}
\author[X.~Sun]{Xiaobin Sun}
\address[X.~Sun]{School of Mathematics and Statistics/RIMS, Jiangsu Normal University, Xuzhou, 221116, P.R. China}
\email{xbsun@jsnu.edu.cn}
\author[Y.~Xie]{Yingchao Xie}
\address[Y.~Xie]{School of Mathematics and Statistics/RIMS, Jiangsu Normal University, Xuzhou, 221116, P.R. China}
\email{ycxie@jsnu.edu.cn}
\author[X.~Zhang]{Xiaolong Zhang}
\address[X.~Zhang]{School of Mathematics and Statistics, Anhui Normal University, Wuhu, Anhui, 241002, P.R. China}
\email{zhangxl.math@ahnu.edu.cn}
\thanks{Corresponding author: Xiaolong Zhang.}
\date{}
\begin{abstract}
In this paper, we study a class of additive functionals of time-periodic stochastic differential equations with H\"{o}lder continuous coefficients. First, under uniform ellipticity, spatial and temporal H\"{o}lder regularity, and a dissipative condition, we establish the existence and uniqueness of a periodic evolution system of measures on $\mathbb{R}_{+}$ and prove uniform weighted ergodicity. We then use these results to study the well-posedness and regularity of solutions to the associated nonautonomous Poisson equation, allowing coefficients that are merely measurable in time. Second, we establish laws of large numbers and central limit theorems, as well as quantitative convergence rates, for both continuous and discrete additive functionals. Our approach is based on a martingale--remainder decomposition derived from the nonautonomous Poisson equation. Finally, a periodically forced Ornstein--Uhlenbeck equation and numerical simulations of a periodic diffusion with H\"{o}lder continuous coefficients illustrate the theoretical results.
\end{abstract}
\maketitle
\hypersetup{
  pdftitle={Laws of Large Numbers and Central Limit Theorems for Time-Periodic SDEs with H\"{o}lder Continuous Coefficients},
  pdfauthor={Peng Chen, Xiaobin Sun, Yingchao Xie, Xiaolong Zhang},
  pdfsubject={Journal of Functional Analysis (ISSN 0022-1236, online ISSN 1096-0783)},
  pdfkeywords={time-periodic stochastic differential equation, periodic evolution system of measures, nonautonomous Poisson equation, law of large numbers, central limit theorem, Euler-Maruyama scheme}
}
{\small\tableofcontents}

\section{Introduction}
\label{sec:intro}

\subsection{Background}
Stochastic differential equations (SDEs) driven by Brownian motion usually can be described as follows:
\begin{equation}\label{1.1}
\dif X_t^{s,x}=b(t,X_t^{s,x})\,\dif t
+\sigma(t,X_t^{s,x})\,\dif W_t,
\qquad X_s^{s,x}=x,\quad t\geq s\geq0,
\end{equation}
where $W$ is a $d$-dimensional Brownian motion. The vector-valued coefficients
$b:\RR_+\times\RR^d\to\RR^d$ and
the matrix-valued coefficients $\sigma:\RR_+\times\RR^d\to\RR^{d\times d}$
are measurable. This kind of model describes dynamical
systems subject to random perturbations (see \cite{KP92,Oks03,Pav14}).
Time-periodic coefficients, that is $b$ and $\sigma$ are $\tau$-periodic in time for some $\tau>0$, describe systems driven by periodic signals in the presence of noise, such as nonequilibrium Langevin dynamics \cite{JPS15} and stochastic neuronal models \cite{HLT16}.
The long-time behavior of such systems has been studied extensively,
with results on periodic evolution systems of measures and asymptotic
properties of diffusion operators (see \cite{DPL07,LLZ10}), ergodicity
of periodic measures (see \cite{FZ20,FZZ23}), and numerical approximation
of these measures (see \cite{FLLZ25,FLZ21}).
This analysis describes periodic statistical regimes and provides a
basis for studying long-time transport and firing statistics and for
computing time averages numerically.

\vspace{0.1cm}
In this paper, we study the laws of large numbers (LLNs), central
limit theorems (CLTs), and quantitative convergence bounds for the
additive functionals of time-periodic SDEs with spatially H\"older
coefficients and their Euler--Maruyama (EM) approximations. More precisely, for a \(\tau\)-periodic observable \(\phi\) and a constant \(T>0\), we define the continuous-time empirical average by
\begin{align}\label{de:pm1}
 \pi_T^{s,x}(\phi)
=\frac1T\int_s^{s+T}\phi(t,X_t^{s,x})\,\dif t,
\end{align}
which we also call a continuous additive functional (CAF). In order to study the LLNs and CLTs of $ \pi_T^{s,x}(\phi)$, we impose
\phantomsection\label{H0}$(\mathbf H_0)$, consisting of the following four conditions:
\begin{enumerate}[leftmargin=3.8em]
    \item[$(\mathbf{H}^\sigma_{\gamma})$] \phantomsection\label{HG}
      There exists $\kappa_0\geq 1$ such that for all $t\geq 0$, $x,y,\xi\in\mathbb{R}^d$,
    \[
    \kappa_0^{-1}|\xi|^2 \leq \langle \sigma\sigma^*(t,x)\xi,\xi\rangle \leq \kappa_0|\xi|^2,
    \]
    and for some $\gamma\in(0,1]$,
    \[
    \|\sigma(t,x)-\sigma(t,y)\| \leq \kappa_0 |x-y|^\gamma.
    \]

    \item[$(\mathbf{H}^b_{\gamma})$] \phantomsection\label{HB}
    There exist $\kappa_1>0$ and $\gamma\in(0,1]$ such that for all $t\geq 0$, $x,y\in\mathbb{R}^d$,
    \[
    |b(t,0)| \leq \kappa_1, \quad |b(t,x)-b(t,y)| \leq \kappa_1\bigl(|x-y|^\gamma \vee |x-y|\bigr).
    \]

    \item[$(\mathbf{H}^{b}_{\mathrm{dis}})$] \phantomsection\label{HD}
There exist $\kappa_2>0$ and $\kappa_3\geq 0$ such that for all $t\geq0, x\in \mathbb{R}^d$,
\[\langle b(t,x),x\rangle\leq -\kappa_{2}|x|^{2}+\kappa_{3}.\]

    \item[$(\mathbf{H}^{b,\sigma}_{\mathrm{per}})$]
\phantomsection\label{HP}
There exists a $\tau>0$ such that for all $t\geq0,\; x\in \mathbb{R}^d$,
\[b(t,x)=b(t+\tau,x),\quad \sigma(t,x)=\sigma(t+\tau,x).\]
\end{enumerate}

For $K\in\mathbb N$, set $\eta=\tau/K$.
The EM approximation
is defined at the times $s+i\eta$ by
\begin{equation}\label{EM}
Y_{i+1}^{s,x}=Y_i^{s,x}+\eta b(s+i\eta,Y_i^{s,x})
+\sigma(s+i\eta,Y_i^{s,x})(W_{s+(i+1)\eta}-W_{s+i\eta}), \qquad i\geq0,
\end{equation}
with initial value $Y_0^{s,x}=x$. For $\theta>0$, set
$M_{\eta,\theta}=\lfloor\eta^{-1-\theta}\rfloor$ with
$\eta\to0$, and define the discrete empirical average by
\begin{align}\label{def:discrete-average}
 \hat\pi_{\eta,\theta}^{s,x}(\phi)
 =\frac{1}{M_{\eta,\theta}}
 \sum_{i=0}^{M_{\eta,\theta}-1}
 \phi(s+i\eta,Y_i^{s,x}),
\end{align}
which we also call a discrete additive functional (DAF) of the EM
scheme. In order to study the LLNs and CLTs of $\hat\pi_{\eta,\theta}^{s,x}(\phi)$, we impose \phantomsection\label{H}$(\mathbf H)$, which consists of
\hyperref[H0]{$(\mathbf H_0)$} and the additional condition
\begin{enumerate}[leftmargin=3.8em]
    \item[$(\mathbf{H}^{b,\sigma}_{\beta})$]
    \phantomsection\label{bshHG}
    There exist $\beta\in(0,2]$ and $\kappa_4>0$ such that, for all
    $t,r\geq0$ and $x\in\mathbb R^d$,
    \[
    |b(t,x)-b(r,x)|
    \leq \kappa_4(1+|x|)|t-r|^{\beta/2},\qquad
    \|\sigma(t,x)-\sigma(r,x)\|
    \leq \kappa_4|t-r|^{\beta/2}.
    \]
\end{enumerate}

We aim to establish the weak and strong LLNs with convergence rates, and we also obtain convergence rates in Kolmogorov distance for both CAFs and DAFs.
The key idea is to construct a periodic solution to the nonautonomous Poisson
equation associated with certain time-periodic, spatially H\"older
observables, thereby obtaining martingale decompositions of the
corresponding additive functionals. We next review the research
background and present our main contributions to LLNs and CLTs
for additive functionals of SDEs. We also present our well-posedness and
regularity results for nonautonomous Poisson equations, obtained using
the heat-kernel estimates of \cite{MPZ21} and commutator estimates
adapted from \cite{CXZZ24}. These results may support further applications
to time-periodic systems, motivated by the use of autonomous Poisson
equations in diffusion approximation, averaging, homogenization and
numerical approximation of invariant measures; see \cite{CXZZ24} and
the references therein.
The literature on LLNs and CLTs for additive functionals of
homogeneous diffusions (i.e., $b(t,x)=b(x)$ and $\sigma(t,x)=\sigma(x)$ ) is extensive; we mention only representative
results.  For CAFs, ergodic LLNs and quantitative
deviation estimates are established under various assumptions
(see \cite{MT59,GP07,CG08,MST10}), while CLTs and Gaussian-approximation have been studied (see \cite{Bha82,GM96,CCG12,Lez01}).
For DAFs of EM approximations of homogeneous
diffusions, decreasing-step
LLNs and fixed-step time-average error bounds are obtained
(see \cite{LP02,PP09,MST10,HMP20}), and CLTs for Euler empirical averages
are studied (see \cite{LP02,PP12,LTX22,PR23}).
Roughly speaking, one classical method to study these limits is to solve the following Poisson equation:
\begin{equation}\label{eq:intro-homogeneous-poisson}
  \mathcal Lu=-(\phi-\mu(\phi)),
\end{equation}
where $\mu$ is the unique invariant measure and $\mathcal L$ is the generator, i.e.,
\[
  \mathcal Lf(x)
   =\langle b(x),Df(x)\rangle
    +\frac12\langle\sigma(x)\sigma(x)^*,D^2f(x)\rangle_{\mathrm{HS}},\quad f\in C^2(\mathbb R^d).
\]
If this Poisson equation has a sufficiently regular and integrable solution
$u$, It\^o's formula gives a decomposition into a boundary term and
a martingale:
\begin{equation}\label{eq:intro-homogeneous-continuous-decomposition}
\int_0^T(\phi(X_t)-\mu(\phi))\,\dif t
=\underbrace{u(X_0)-u(X_T)}_{=:R_T\ \mbox{\scriptsize (boundary term)}}
+\underbrace{\int_0^T
  \bigl\langle\sigma(X_t)^*Du(X_t),\dif W_t\bigr\rangle}
  _{=:M_T\ \text{(martingale)}}.
\end{equation}
If $R_T+M_T=o(T)$ almost surely, the LLN
(see \cite[Eq.~(1.1)]{CCG12}) follows:
\[
\frac1T\int_0^T \phi(X_t)\,\dif t
=\mu(\phi)+\frac{R_T+M_T}{T}
\xrightarrow{\mathrm{a.s.}}\mu(\phi).
\]
If $R_T/\sqrt T\xrightarrow{\mathbb P}0$ and
$\langle M\rangle_T/T\xrightarrow{\mathbb P}
\int_{\mathbb R^d}|\sigma(x)^*Du(x)|^2\,\mu(\dif x)$,
the martingale CLT (see \cite{Reb80}) yields
\[
\frac1{\sqrt T}\int_0^T(\phi(X_t)-\mu(\phi))\,\dif t
=\frac{R_T+M_T}{\sqrt T}
\xrightarrow{\mathrm d}\mathcal N\left(
  0,\int_{\mathbb R^d}|\sigma(x)^*Du(x)|^2\,\mu(\dif x)
\right).
\]
The variance follows from the quadratic variation
(see \cite[Section~3]{CCG12}).
For the corresponding homogeneous EM chain $(Y_i)$ with step $\eta$,
the same Poisson solution gives the formal decomposition
\begin{equation}\label{eq:intro-homogeneous-discrete-decomposition}
\eta\sum_{i=0}^{N-1}(\phi(Y_i)-\mu(\phi))
=\underbrace{u(Y_0)-u(Y_N)}_{\text{boundary term}}
+\underbrace{\sum_{i=0}^{N-1}\Delta M_{i+1}^{\eta}}_{\text{martingale}}
+\underbrace{\sum_{i=0}^{N-1}R_i^{\eta}}_{\mbox{\scriptsize consistency }},
\end{equation}
where
\[
\Delta M_{i+1}^{\eta}
:=u(Y_{i+1})-\mathbb E[u(Y_{i+1})\mid\mathcal F_i],\qquad
R_i^{\eta}
:=\mathbb E[u(Y_{i+1})-u(Y_i)\mid\mathcal F_i]
-\eta\mathcal L u(Y_i).
\]
Here $\mathcal F_i$ is the EM history; the last sum accumulates the
one-step consistency defects.  At fixed $\eta$, an ergodic EM chain
generally has its own invariant mean $\mu_\eta(f)$ rather than $\mu(f)$;
numerical invariant-measure bias is well studied
(see \cite{MSH02,MST10,Tal90}).
Solvability and regularity estimates for the Poisson equation are
therefore central to this method.

The literature on LLNs and CLTs for additive functionals of
inhomogeneous SDEs is also extensive.
In periodic and asymptotically periodic settings, LLNs for CAFs have been established
for periodic diffusions and asymptotically periodic Markov
processes (see \cite{HL11,HLT16,JPS15,Oca23}).
CLTs for CAFs have been established for
periodically forced Langevin dynamics (see \cite{JPS15}).
LLNs for DAFs are available for
period-sampled diffusions and time-periodic Markov processes
(see \cite{EL09,GJQ06,HLT16,LL21}).
CLTs for DAFs have been proved for
finite-state time-periodic chains and period-sampled stochastic
Navier--Stokes dynamics (see \cite{EL09,LL21}).
As for homogeneous SDEs, martingale decompositions based on the
Poisson equation remain a powerful tool for studying LLNs and CLTs
of additive functionals for inhomogeneous SDEs.
We recall the $\tau$-periodic SDE~\eqref{1.1} to illustrate the
differences in the methods used to study inhomogeneous SDEs.
By \cite{MPZ21}, under \hyperref[HG]{$(\mathbf{H}^\sigma_{\gamma})$} and \hyperref[HB]{$(\mathbf{H}^b_{\gamma})$},  it is known that SDE \eqref{1.1} has a unique weak solution in law $\{X^{s,x}_{t}\}_{t\geq s}$.
Following the classical transition-semigroup framework in
\cite{DPL07,GL08,LLZ10}, we define
the two-parameter Markov transition semigroup $\{P_{s,t},\,0\leq s\leq t\}$ by
\begin{equation}\label{eq:intro-transition-family}
P_{s,t}f(x):=\mathbb E[f(X_t^{s,x})],\qquad \forall  f\in C_c^\infty(\mathbb R^d), \ 0\leq s\leq t,
\end{equation}
and its infinitesimal generator by
\begin{equation}\label{eq:intro-generator}
\mathcal A_t f(x)
=\langle b(t,x),Df(x)\rangle
+\frac{1}{2}\big\langle(\sigma\sigma^*)(t,x),D^2f(x)\big\rangle_{\mathrm{HS}},
\qquad\forall t>0,\quad f\in C^2(\mathbb R^d).
\end{equation}
Let $\{\mu_t\}_{t\geq0}$ be a
periodic evolution system (Definition~\ref{Def}), satisfying, for
$f\in C_c^\infty(\mathbb R^d)$ and $0\leq s\leq t$,
\begin{equation}\label{eq:intro-evolution-measures}
\mu_s(P_{s,t}f)=\mu_t(f),\qquad
\mu_{t+\tau}(f)=\mu_t(f).
\end{equation}
For a $\tau$-periodic observable $\phi$ with suitable integrability,
the counterpart of \eqref{eq:intro-homogeneous-poisson} is the
following nonautonomous Poisson equation (NPE):
\begin{equation}\label{eq:intro-inhomogeneous-poisson}
(\partial_t+\mathcal A_t)\Phi(t,x)
=-\bigl[\phi(t,x)-\mu_t(\phi(t,\cdot))\bigr],\qquad
\mu_t(\Phi(t,\cdot))=0.
\end{equation}
\mbox{Recalling \eqref{1.1} and \eqref{EM}, write}
$X_t:=X_t^{s,x}$, $t_i:=s+i\eta$, and $Y_i:=Y_i^{s,x}$.
Suppose that \eqref{eq:intro-inhomogeneous-poisson} admits a
$\tau$-periodic solution $\Phi$ with the required space-time regularity
and integrability (see \cite{GL08,GL09,LLZ10}).
Arguing as in \eqref{eq:intro-homogeneous-continuous-decomposition}
and \eqref{eq:intro-homogeneous-discrete-decomposition}, we obtain
the following continuous and discrete decompositions:
\begin{align*}
\int_s^{s+T}[\phi(t,X_t)-\mu_t(\phi(t,\cdot))]\,\dif t
&=\underbrace{\Phi(s,x)-\Phi(s+T,X_{s+T})}_{\text{boundary term}}
+\underbrace{\int_s^{s+T}\langle(\sigma^*D\Phi)(t,X_t),\dif W_t\rangle}_{\text{martingale}}
\end{align*}
and
\begin{align*}
\eta\sum_{i=0}^{N-1}[\phi(t_i,Y_i)-\mu_{t_i}(\phi(t_i,\cdot))]
&=\underbrace{\Phi(s,x)-\Phi(t_N,Y_N)}_{\text{boundary term}}
+\underbrace{\sum_{i=0}^{N-1}\Delta M^\eta_{i+1}}_{\text{martingale}}
+\underbrace{\sum_{i=0}^{N-1}R_i^{\eta}}_{\text{consistency error}},
\end{align*}
where
\[
\begin{gathered}
\Delta M^\eta_{i+1}
=\Phi(t_{i+1},Y_{i+1})
-\mathbb E[\Phi(t_{i+1},Y_{i+1})\mid\mathcal F_i],\\
R_i^{\eta}
=\mathbb E[\Phi(t_{i+1},Y_{i+1})-\Phi(t_i,Y_i)\mid\mathcal F_i]
-\eta(\partial_t+\mathcal A_{t_i})\Phi(t_i,Y_i).
\end{gathered}
\]
Compared with the homogeneous case, the NPE~\eqref{eq:intro-inhomogeneous-poisson}
requires time as well as space regularity, while the EM defect also
involves time increments of $\Phi$ and $(\partial_t+\mathcal A_t)\Phi$.
These additional estimates complicate the martingale decompositions
and remainder bounds underlying analogous LLN and CLT arguments
(see \cite{Reb80,Hae88}).
Here the period-averaged mean
\begin{align}\label{de:pm}
\mu^*(\phi):=\frac1\tau\int_0^\tau\mu_t(\phi(t,\cdot))\,\dif t
\end{align}
replaces the invariant-measure mean $\mu(f)$ of the homogeneous case,
since every integrable $\tau$-periodic function $f_t$ satisfies
\[
\frac1T\int_s^{s+T}f_t\,\dif t
-\frac1\tau\int_0^\tau f_t\,\dif t
=O(T^{-1}),\qquad T\to\infty.
\]

\subsection{Notation and function spaces}
\mbox{}\par
\phantomsection\label{sec:weighted-holder}

We collect here the notation and function spaces used throughout
the paper. We write $\mathbb R_+=[0,\infty)$,
$\mathbb N=\{1,2,\ldots\}$, and
$\mathbb N_0=\mathbb N\cup\{0\}$.
The symbols $a\wedge b$ and $a\vee b$ denote the minimum
and maximum, respectively, and $\lfloor a\rfloor$ denotes
the greatest integer not exceeding $a$.
All random variables and stochastic processes are considered
on a fixed filtered probability space
$(\Omega,\mathcal F,(\mathcal F_t)_{t\geq0},\mathbb P)$
satisfying the usual conditions.
For a random variable $Z$ and $m\geq1$, we write $\|Z\|_{L^m}:=(\mathbb E|Z|^m)^{1/m}.$

We use $|\cdot|$ and $\langle\cdot,\cdot\rangle$ for the
Euclidean norm and inner product, $\|\cdot\|$ for the matrix
operator norm, and $\langle\cdot,\cdot\rangle_{\mathrm{HS}}$
for the Hilbert--Schmidt inner product.
A superscript $*$ denotes matrix transpose or the dual action
of a transition operator, according to context.
For a differentiable scalar function $f$ on $\mathbb{R}^d$, $Df(x)$
is understood as a column vector, $D^2f(x)$ denotes its spatial
Hessian, and $D^kf(x)$ denotes its $k$-th order spatial derivative at $x$,
equipped with the standard finite-dimensional tensor norm.
For functions of several variables, we write $D_x^k f$ for the
$k$-th order derivative of $f$ with respect to $x$.
We denote by $C_b^2(\mathbb R^d)$ the space of bounded twice continuously
differentiable functions $f:\mathbb{R}^{d}\to \mathbb{R}$ with bounded first and second derivatives.

For nonnegative quantities $A,B$ and a list of parameters
$\Lambda$, we write $A\lesssim_\Lambda B$ if
$A\leq C_\Lambda B$ for some constant $C_\Lambda>0$
depending only on $\Lambda$ and the fixed structural parameters.
This constant is independent of all variables over which
the estimate is asserted uniformly or along which a limit
is taken.
We write $A\asymp_\Lambda B$ if both
$A\lesssim_\Lambda B$ and $B\lesssim_\Lambda A$.
When the subscript is omitted, the implicit constant may
depend on the structural parameters and those fixed in the
surrounding statement, but not on variables over which
the estimate is uniform.
The same convention applies to $O(\cdot)$.

To describe spatial regularity and polynomial growth,
we introduce the following weighted function spaces.
For $p\in\mathbb R$, set
\[
 V_p(x):=(1+|x|^2)^{p/2},\qquad x\in\mathbb R^d,
\]
and denote by $L^\infty_p(\mathbb R^d)$ the space of
measurable functions satisfying
\[
 \|f\|_{L^\infty_p(\mathbb R^d)}
 :=\sup_{x\in\mathbb R^d}\frac{|f(x)|}{V_p(x)}
 <\infty.
\]
For non-integer $\beta>0$, we define the weighted
H\"older space $\mathbf C_p^\beta(\mathbb R^d)$ by
\begin{align}\label{de:wh}
 \|f\|_{\mathbf C_p^\beta(\mathbb R^d)}
 :=\sum_{k=0}^{\lfloor\beta\rfloor}
 \|D^kf\|_{L^\infty_p(\mathbb R^d)}
 +\sup_{0<|v|\leq1}
 \frac{\|\delta_vD^{\lfloor\beta\rfloor}f\|_{L^\infty_p(\mathbb R^d)}}
 {|v|^{\beta-\lfloor\beta\rfloor}}<\infty,
\end{align}
where
\[
 \delta_vF(x):=F(x+v)-F(x),
\]
for any  vector-valued function $F:\mathbb R^d\to\mathbb R^m$.
For $k\in\mathbb N_0$, $\mathbf C_p^k(\mathbb R^d)$ denotes the
corresponding weighted space of $k$-times continuously differentiable
functions $f:\mathbb R^d\to\mathbb R$, equipped with the norm given by
the sum of the weighted suprema of their derivatives through order $k$.
In particular, for $k=0$,
\[
\|f\|_{\mathbf C_p^0(\mathbb R^d)}
:=\sup_{x\in\mathbb R^d}\frac{|f(x)|}{V_p(x)}.
\]
Thus, the integer-order spaces are understood in the classical sense,
rather than by substituting an integer exponent into \eqref{de:wh}.

Separately from the classical integer-order spaces,
we define the weighted Lipschitz space
$\operatorname{Lip}_p(\mathbb R^d)$ with norm
\begin{equation}\label{de:weighted-lip}
 \|f\|_{\operatorname{Lip}_p(\mathbb R^d)}
 :=\|f\|_{L^\infty_p(\mathbb R^d)}
 +\sup_{0<|v|\leq1}
 \frac{\|\delta_vf\|_{L^\infty_p(\mathbb R^d)}}{|v|}.
\end{equation}
To treat H\"older and Lipschitz regularity in a unified
manner, for $\alpha\in(0,1]$ and $p\geq0$, we set
\begin{equation}\label{eq:Hp-alpha}
 H_p^\alpha(\mathbb R^d):=
 \begin{cases}
 \mathbf C_p^\alpha(\mathbb R^d), & 0<\alpha<1,\\
 \operatorname{Lip}_p(\mathbb R^d), & \alpha=1,
 \end{cases}
\end{equation}
equipped with the corresponding norm.
In particular, $H_p^1(\mathbb R^d)=\operatorname{Lip}_p(\mathbb R^d)$ is not
identified with the classical space $\mathbf C_p^1(\mathbb R^d)$.
For background on H\"older--Lipschitz spaces,
we refer to \cite[Section 2.1]{Rai22}.
When $p=0$, these spaces reduce to their unweighted
counterparts, and we write
\[
 \mathbf C^\beta(\mathbb R^d):=\mathbf C_0^\beta(\mathbb R^d),
 \qquad
 \|f\|_{\mathbf C^\beta(\mathbb R^d)}:=\|f\|_{\mathbf C_0^\beta(\mathbb R^d)}.
\]

\phantomsection\label{de:time-spaces}
We next extend the above spatial spaces to time-dependent
and periodic functions.
Let $E$ be one of the function spaces defined above, or $E=\mathbb R$.
For a jointly measurable function
$f:\mathbb R_+\times\mathbb R^d\to\mathbb R$,
write $f_t=f(t,\cdot)$. For $E=\mathbb R$, we instead set $f_t=f(t)$ for a measurable scalar-valued function of time.
We say that $f\in L^\infty_{\mathrm{loc}}(\mathbb R_+;E)$
if $f_t\in E$ for almost every $t$, the map
$t\mapsto\|f_t\|_E$ is measurable, and, for every $T>0$,
\[
 \|f\|_{L^\infty_T(E)}
 :=\operatorname*{ess\,sup}_{0\leq t\leq T}
 \|f_t\|_E<\infty.
\]
In particular, for $\tau>0$, we denote by $L^\infty_{{ per,\tau}}(E)$ the subspace
of such equivalence classes satisfying
$f_{t+\tau}=f_t$ in $E$ for almost every $t\geq0$,
equipped with the norm
\[
 \|f\|_{L^\infty_{{ per,\tau}}(E)}
 :=\operatorname*{ess\,sup}_{0\leq t<\tau}\|f_t\|_E.
\]

\subsection{Main results}

\subsubsection{LLNs and CLTs of CAFs}\label{sec:functional}
In this subsection, we are going to study the asymptotic behavior of $\pi^{s,x}_{T}(\phi)$, as $T \to \infty$. Throughout this subsection, we suppose that Assumptions \hyperref[H0]{$(\mathbf H_0)$} hold. For convenience of writing, we write
$\Theta_{0}:=(d,\tau,\gamma,\kappa_0,\kappa_1,
    \kappa_2,\kappa_3,\kappa_4).$

\begin{theorem}[LLNs of CAFs]
\label{thm:WLLN}\label{thm:SLLN}
Let $\phi\in L^\infty_{{per,\tau}}
(H_p^\alpha(\mathbb R^d))$
with $\alpha\in(0,1]$ and $p>0$.
Then the following statements hold:
\begin{enumerate}[(i)]
\item For any $m\geq1$, there exists
$C=C(m,\Theta_{0},p,\alpha,
\|\phi\|_{L^\infty_{{per,\tau}}(H_p^\alpha(\mathbb R^d))})>0$ such that, for any
$x\in\mathbb R^d$ and $T\geq1$,
\[
 \sup_{s\geq0}
 \mathbb{E}|\pi_T^{s,x}(\phi)-\mu^*(\phi)|^m
 \leq CT^{-m/2}(1+|x|^{mp}).
\]
Consequently, for every $s\geq0$ and $x\in\mathbb R^d$,
\begin{align}
 \pi_T^{s,x}(\phi)\xrightarrow{\mathbb P}\mu^*(\phi)
 \qquad\text{as }T\to\infty.\label{WLLN}
\end{align}
\item For every fixed $s\geq0$, $x\in\mathbb R^d$, and
$\varepsilon\in(0,1/2)$, there exists a nonnegative random variable
$R_{\phi,\varepsilon}^{s,x}$ with
$\mathbb E[R_{\phi,\varepsilon}^{s,x}]<\infty$ such that, for all $T\geq1$,
\begin{align}
 \left|\pi_T^{s,x}(\phi)-\mu^*(\phi)\right|
 \leq R_{\phi,\varepsilon}^{s,x}T^{-1/2+\varepsilon}(1+|x|^p),
 \qquad \mathbb P\text{-a.s.}\label{SLLN}
\end{align}
\end{enumerate}
\end{theorem}
\begin{remark}
The result \eqref{WLLN} establishes the weak law of large numbers (WLLNs) of CAFs, whereas the result \eqref{SLLN} establishes the strong law of large numbers (SLLNs) of CAFs with a convergence rate $1/2-\varepsilon$ for any $\varepsilon\in (0,1/2)$.
\end{remark}

\vspace{0.2cm}
The SLLN only gives a pointwise convergence of $\pi_T^{s,x}(\phi)$ to the mean $\mu^*(\phi)$. However, in order to describe the fluctuations, it is important to study the asymptotic behavior of
the deviation between $\pi_T^{s,x}(\phi)$ and $\mu^*(\phi)$, i.e. to analyze the limit of $\sqrt{T} \, \bigl[ \pi^{s,x}_{T}(\phi) - \mu^*(\phi) \bigr]$, which is the functional CLT. Let $\Phi$ be the unique centered $\tau$-periodic solution of the NPE \eqref{eq:intro-inhomogeneous-poisson},
as established in Proposition~\ref{Regu2}.
We set
    \begin{equation}\label{bsi}
        Q_\phi(s,x):=|\sigma^*(s,x)D\Phi(s,x)|^2,
        \qquad
        \sigma_\phi^2:=\frac1\tau\int_0^\tau
        \mu_s(Q_\phi(s,\cdot))\,\mathrm ds\geq0.
    \end{equation}

Now, we are in a position to state the results about CLTs:

\begin{theorem}[CLTs of CAFs]\label{thm:CLT}
Let $\phi\in L^\infty_{{per,\tau}}
(H_p^\alpha(\mathbb R^d))$
with $\alpha\in(0,1]$ and $p>0$.
Then for every $\nu\in(0,1/4)$ and $x\in\mathbb R^d$, there exists a constant $C_\nu = C(\nu,x,\phi) > 0$, independent of $s$ and $T$, such that
    \begin{equation} \label{rate}
        \sup_{s\geq0}\sup_{z\in\mathbb R}\left[\Gamma_{\sigma_{\phi}}(z)\left|\mathbb{P}\left(\sqrt{T} \, \bigl[ \pi^{s,x}_{T}(\phi) - \mu^*(\phi) \bigr]\leq z\right)-\mathbb{P}\left(\sigma_{\phi}Z\leq z\right)\right| \right]\leq C_\nu T^{-\nu},\qquad T\geq1,
    \end{equation}
    where $Z\sim N(0,1)$ and
    \begin{align}\label{gamma}
    \Gamma_{\sigma_{\phi}}(z)=\mathbf{1}_{\{0<\sigma_{\phi}<\infty\}}+(1\wedge|z|)\mathbf{1}_{\{\sigma_{\phi}=0\}}
    \end{align}
    Consequently, for every $s\geq0$ and $x\in\mathbb R^d$,
\begin{equation}
        \sqrt{T} \, \bigl[ \pi^{s,x}_{T}(\phi) - \mu^*(\phi) \bigr] \xrightarrow{d} N(0, \sigma_\phi^2) \quad \text{as } T \to \infty. \label{M3}
    \end{equation}
\end{theorem}
\begin{remark}
The restriction $\nu<1/4$ in \eqref{rate} reflects the
quantitative martingale central limit theorem used in our proof.
For discussions of convergence rates in weakly mixing settings
and the limitations of normal approximation for general
martingales, we refer to \cite{Bol82,Shi06}.
We do not claim that this rate is optimal for the class of
time-periodic diffusions considered here.
An advantage of our martingale approach is that it provides
a unified framework for treating both the continuous-time
diffusions and their EM approximations in the joint
long-time and vanishing-step regime.
\end{remark}
\subsubsection{LLNs and CLTs of DAFs}\label{sec:discrete}

In this subsection, we study the LLNs and CLTs
for the discrete empirical average
$\hat{\pi}_{\eta,\theta}^{s,x}(\phi)$
defined in \eqref{def:discrete-average},
associated with the EM scheme \eqref{EM}. Throughout this subsection, we assume that Assumptions \hyperref[H]{$(\mathbf H)$} hold and that the
observable $\phi$ satisfies the following
temporal H\"older condition:
\begin{enumerate}[leftmargin=3.8em]
\item[$(\mathbf{H}^{\phi}_{\vartheta})$] \phantomsection\label{test}There exists $\vartheta\in(0,2]$ such that, for all $t,r\geq0$ and $x\in\mathbb R^d$,
\begin{align}\label{ph:t}
|\phi(t,x)-\phi(r,x)|\leq V_{p}(x)|t-r|^{\vartheta/2}.
\end{align}
\end{enumerate}

We use the abbreviation
\begin{equation}\label{eq:delta0}
\delta_0:=\alpha\wedge\vartheta\wedge\beta\wedge\gamma,\qquad T_{\eta,\theta}:=\eta M_{\eta,\theta},\qquad \Theta:=(\Theta_{0},\beta,\kappa_{4}).
\end{equation}

\begin{theorem}[LLNs of DAFs]
\label{disthm:WLLN}\label{disthm:SLLN}
Let $\phi\in L^\infty_{{per,\tau}}
(H_p^\alpha(\mathbb R^d))$
with $\alpha\in(0,1]$ and $p>0$,
and suppose that $\phi$ satisfies
\hyperref[test]{$(\mathbf H^\phi_\vartheta)$}.
Then the following statements hold:
\begin{enumerate}[(i)]
\item For every $m\geq1$, there exist $\eta_0>0$ and
$C=C(\Theta,p,m,\alpha,\vartheta,\theta,
\|\phi\|_{L^\infty_{{per,\tau}}(H_p^\alpha(\mathbb R^d))},\eta_0)>0$
such that, for every $\eta=\tau/K\in(0,\eta_0]$ with $K\in\mathbb N$,
\begin{align}\label{eq:discrete-lln-rate}
\sup_{s\geq0}
\mathbb{E}|\hat\pi_{\eta,\theta}^{s,x}(\phi)-\mu^*(\phi)|^m
\leq C V_{m(p+1)}(x)\eta^{(\theta\wedge\delta_0)m/2}.
\end{align}
The constant $C$ is independent of $s$, $x$, and $\eta$.
Consequently, for every $s\geq0$ and $x\in\mathbb R^d$,
\[
 \hat\pi_{\eta,\theta}^{s,x}(\phi)\xrightarrow{\mathbb P}\mu^*(\phi)
 \qquad\text{as }\eta\to0.
\]
\item For every $s\geq0$, $x\in\mathbb R^d$, and
$0<\varepsilon<(\theta\wedge\delta_0)/2$, there exist
$\eta_0>0$ and a non-negative random variable
$R_{\phi,\varepsilon,\theta}^{s,x}$ with
$\mathbb E[R_{\phi,\varepsilon,\theta}^{s,x}]<\infty$ such that, for
every $\eta=\tau/K\in(0,\eta_0]$ with $K\in\mathbb N$,
\[
 \left|\hat\pi_{\eta,\theta}^{s,x}(\phi)-\mu^*(\phi)\right|
 \leq R_{\phi,\varepsilon,\theta}^{s,x}
 V_{p+1}(x)\eta^\varepsilon,
 \qquad \mathbb P\text{-a.s.}
\]
\end{enumerate}
\end{theorem}

\begin{theorem}[CLTs of DAFs]\label{discrete thm}
Let $\phi$ satisfy the assumptions of
Theorem~\ref{disthm:WLLN}, and assume that
$0<\theta<\delta_0$. Set $p_*:=p+1$.
Then for every $\nu\in(0,1/4)$ and $x\in\mathbb R^d$, there exists a constant $C_{\nu}>0$, independent of $s$ and $\eta$, such that, for every $\eta=\tau/K\in(0,\eta_0]$ with $K\in\mathbb N$,
\begin{align}\label{disrate}
&\sup_{s\geq0}\sup_{z\in\mathbb R}
\left[\Gamma_{\sigma_\phi}(z)
\left|\mathbb P\left(\sqrt{T_{\eta,\theta}}
[\hat\pi_{\eta,\theta}^{s,x}(\phi)-\mu^*(\phi)]\leq z\right)
-\mathbb P(\sigma_\phi Z\leq z)\right|\right]\nonumber\\
\leq& C_\nu V_{p_*}(x)
\left\{\eta^{\frac{\delta_0-\theta}{4}}
+\eta^{\nu(\theta\wedge\beta\wedge\gamma)}\right\},
\end{align}
where $\Gamma_{\sigma_\phi}$ is defined by \eqref{gamma},
$Z\sim N(0,1)$ and $\sigma_\phi^2$ is defined in \eqref{bsi}.
Consequently, for every $s\geq0$ and $x\in\mathbb R^d$,
\begin{align}\label{disclt}
\sqrt{T_{\eta,\theta}}
\left[\hat\pi_{\eta,\theta}^{s,x}(\phi)-\mu^*(\phi)\right]
\xrightarrow{\mathrm d}N(0,\sigma_\phi^2)
\qquad\text{as }\eta\to0.
\end{align}
\end{theorem}

\subsection{Innovation and contribution}

In view of the above discussion, our innovation and contributions concern two aspects:
quantitative limit theorems for CAFs and DAFs, and regularity of the
associated periodic Poisson equation. We describe them below.

\smallskip
\noindent\emph{1. Periodic Poisson equations with H\"older coefficients.}\par
Solvability and space-time regularity of
\eqref{eq:intro-inhomogeneous-poisson} remain key to the analysis;
the two approaches discussed above extend to the periodic setting
with the following differences:
\begin{itemize}[leftmargin=2em,itemsep=2pt,topsep=3pt,beginpenalty=10000]
\item \emph{PDE approach.}
Unlike the homogeneous elliptic problem, the
NPE~\eqref{eq:intro-inhomogeneous-poisson} couples time phases through
$\partial_tu$ and must satisfy a periodic boundary condition in time.
One must therefore solve a periodic parabolic problem and control
time and space derivatives jointly, rather than solve frozen-time
elliptic equations (see \cite{LLZ10,GL08,GL09}).

\item \emph{Probabilistic approach.}
The centered transition semigroup formally gives the probabilistic
representation
\[
\Phi(s,x)=\int_s^\infty
\bigl[P_{s,t}\phi(t,\cdot)(x)-\mu_t(\phi(t,\cdot))\bigr]\,\dif t.
\]
Under suitable assumptions, short-time smoothing and long-time decay
justify convergence and differentiation of this integral, verifying
that it solves \eqref{eq:intro-inhomogeneous-poisson} with the required
space-time regularity; see \cite[Proposition~2.7]{SWX24}
for a nonlinear nonautonomous construction.
\end{itemize}
In this paper, our approach follows the commutator and heat-kernel techniques
developed in \cite{CXZZ24}, which were used there to study
regularity for autonomous Poisson equations.
We extend these techniques to nonautonomous Poisson equations
with coefficients merely measurable in time
and establish weighted $\mathbf C_p^{2+\kappa}$-regularity
for every $0<\kappa<\alpha\wedge\gamma$, where $\alpha$ and
$\gamma$ are the spatial H\"older exponents of the observable
and the coefficients, respectively. The strict exponent loss seems necessary. Indeed, an
Ornstein-Uhlenbeck example in Remark~\ref{rem:npe-comparison}
shows that a centered observable in $C_c^1$ may yield a
Poisson solution that is not $C^3$.
\par

\smallskip
\noindent\emph{2. Quantitative limit theorems.}
Table~\ref{tab:contribution-limit} compares our results with
\cite{BH25,GS21,LTX22,HLT16} in terms of coefficient regularity and
convergence rates. We retain the LLN and CLT powers listed for homogeneous
CAFs while allowing both coefficients to be spatially H\"older and
time-periodic. For DAFs, we also obtain almost-sure LLN rates and
explicit Kolmogorov bounds.
\begin{itemize}[leftmargin=2em,itemsep=3pt,topsep=3pt]
\item \emph{CAFs.}
Under \assumptionlink{H0}{$(\mathbf H_0)$}, both coefficients and periodic
observables may be merely measurable in time and H\"older continuous
in space. For observables with polynomial weights, the $L^m$ LLN rate
is $T^{-\frac12}$, the almost-sure rate is $T^{-\frac12+\epsilon}$,
and, for positive asymptotic variance, the Kolmogorov rate is
$T^{-\frac14+\epsilon}$, with arbitrarily small $\epsilon>0$; see
Theorems~\ref{thm:WLLN} and~\ref{thm:CLT}.
These powers match those in \cite{BH25}, which requires a Lipschitz
diffusion coefficient, while the periodic LLN quoted from
\cite{HLT16} gives no rate. Shirikyan~\cite[Introduction]{Shi06}
discusses $1/4$ as a conjecturally critical threshold in the weakly
mixing setting, with endpoint obstructions for general martingales.
\item \emph{DAFs.}
Under \assumptionlink{H}{$(\mathbf H)$} and temporal H\"older regularity
of the observable, we obtain the $L^m(\Omega)$ rate $\eta^a$ and the almost-sure
rate $\eta^{a-\epsilon}$ along a single EM trajectory. For positive asymptotic variance, we obtain the
Kolmogorov bound of order
$\eta^{\frac{\theta\wedge\beta\wedge\gamma}{4}-\epsilon}+\eta^{\frac{\delta_0-\theta}{4}}$,
with arbitrarily small $\epsilon>0$.
For $0<\theta<\delta_0$, the $L^m$ convergence rate
is of order $T^{-1/2}$, as in \cite{GS21}.
While \cite{GS21,LTX22} establish qualitative convergence
in Kolmogorov distance, our results provide explicit
convergence rates for time-periodic SDEs with H\"older
continuous coefficients. Moreover, the discrete CLT
has the same asymptotic variance as its continuous-time
counterpart; see Theorems~\ref{disthm:WLLN}
and~\ref{discrete thm}.
\end{itemize}
Our CLT proofs reduce to LLNs for the normalized quadratic variations,
together with estimates of the boundary and discretization remainders.
Brownian interpolation makes the EM martingale continuous, allowing us
to apply Haeusler's inequality \cite[Theorem~2, p.~278]{Hae88} to both
CAFs and DAFs. This converts quantitative LLN estimates into
Kolmogorov bounds and lets the two CLT proofs use the same argument.
\par

\begin{table}[!htbp]
\caption{LLNs, CLTs and rates for SDEs in $\mathbb R^d$.}
\label{tab:contribution-limit}
\begin{minipage}{\linewidth}
\centering
\fontsize{9}{11}\selectfont
\setlength{\tabcolsep}{2pt}
\renewcommand{\arraystretch}{1.26}
% Equal outer insets keep the LLN rates together under their shared heading.
\newcommand{\ratecolwidth}{\dimexpr(\linewidth-300pt-16\tabcolsep)/2\relax}
\begin{tabular}{>{\centering\arraybackslash}m{29pt}
                >{\centering\arraybackslash}m{53pt}
                >{\centering\arraybackslash}m{65pt}
                >{\centering\arraybackslash}m{49pt}
                >{\centering\arraybackslash}m{65pt}
                >{\centering\arraybackslash}m{39pt}
                >{\centering\arraybackslash\advance\leftskip by 28pt\relax}m{\ratecolwidth}
                >{\centering\arraybackslash\advance\rightskip by 28pt\relax}m{\ratecolwidth}}
\toprule
\multicolumn{1}{c}{\multirow{2}{*}{\textbf{Type}}} & \multirow{2}{*}{\textbf{Reference}} & \multicolumn{2}{c}{$b;\sigma:\ (\frac{\beta}{2},\gamma)$} & \multicolumn{2}{c}{$\phi:\ (\frac{\vartheta}{2},\alpha)$} & \multicolumn{2}{c}{\multirow{2}{*}{\textbf{Convergence rate}}} \\
\cmidrule(lr){3-4}\cmidrule(lr){5-6}
\multicolumn{1}{c}{} & & \textbf{Time} & \textbf{Space} & \textbf{Time} & \textbf{Space} & \multicolumn{2}{c}{} \\
\midrule
\multicolumn{6}{l}{\hspace{3pt}\textbf{(a) LLNs}} & $L^m$ & a.s. \\
\midrule
 & \cite{BH25}\tabnotemark{fn:limit-drift} & T-ind. & $(0,1);\,1$ & T-ind. & $1$
 & $T^{-\frac12}$ & $T^{-\frac12+\epsilon}$ \\
 & \cite{HLT16} & \mbox{T-per.\ $\infty$} & $\infty$ & T-per. & $L^1(\bar\mu)$
 & --- & $o(1)$ \\
\multicolumn{1}{c}{\multirow{-3}{*}{CAFs}} & \textbf{Our result}
 & T-per. & $(0,1]$ & T-per. & $(0,1]$
 & $\boldsymbol{T^{-\frac12}}$ & $\boldsymbol{T^{-\frac12+\epsilon}}$ \\
\cmidrule{1-8}
 & \cite{GS21} & T-ind. & $(0,1]$ & T-ind. & $(0,1]$
 & $T^{-\frac12}$ & --- \\
\multicolumn{1}{c}{\multirow{-2}{*}{DAFs}} & \textbf{Our result}
 & \mbox{T-per.\ $(0,1]$} & $(0,1]$ & \mbox{T-per.\ $(0,1]$} & $(0,1]$
 & $\boldsymbol{\eta^a}$ & $\boldsymbol{\eta^{a-\epsilon}}$ \\
\midrule
\multicolumn{6}{l}{\hspace{3pt}\textbf{(b) CLTs}} & \multicolumn{2}{c}{$d_{\rm K}$: Kolmogorov distance} \\
\midrule
 & \cite{BH25}\tabnotemark{fn:limit-drift} & T-ind. & $(0,1);\,1$ & T-ind. & $(0,1]$
 & \multicolumn{2}{c}{$T^{-\frac14+\epsilon}$} \\
\multicolumn{1}{c}{\multirow{-2}{*}{CAFs}} & \textbf{Our result}
 & T-per. & $(0,1]$ & T-per. & $(0,1]$
 & \multicolumn{2}{c}{$\boldsymbol{T^{-\frac14+\epsilon}}$} \\
\cmidrule{1-8}
 & \cite{GS21} & T-ind. & $(0,1]$ & T-ind. & $(0,1]$ & \multicolumn{2}{c}{$o(1)$} \\
 & \cite{LTX22} & T-ind. & \mbox{$1;$ Const.} & T-ind. & $1$ & \multicolumn{2}{c}{$o(1)$} \\
\multicolumn{1}{c}{\multirow{-3}{*}{DAFs}} & \textbf{Our result}
 & \mbox{T-per.\ $(0,1]$} & $(0,1]$ & \mbox{T-per.\ $(0,1]$} & $(0,1]$
 & \multicolumn{2}{c}{$\boldsymbol{\eta^{\frac{\theta\wedge\beta\wedge\gamma}{4}-\epsilon}+\eta^{\frac{\delta_0-\theta}{4}}}$} \\
\bottomrule
\end{tabular}\par
\smallskip
\raggedright\rmfamily\footnotesize
Equal $b,\sigma$ indices appear once. The index $1$ denotes Lipschitz regularity
and $\infty$ denotes smoothness. \textsf{T-per.} and \textsf{T-ind.} mean
time-periodic and time-independent, respectively. \textsf{Const.} means spatially constant.
Here $\bar\mu$\tabnotemark{fn:limit-lifted} is the invariant measure,
$o(1)$ denotes convergence and a dash indicates that no bound is given.
We write $\delta_0:=\min\{\alpha,\vartheta,\beta,\gamma\}$ and
$a:=\frac{\theta\wedge\delta_0}{2}$, with $0<\theta<\delta_0$ and small $\epsilon>0$.
\tabnotetext{fn:limit-drift}
In \cite{BH25}, $b=b_0+b_1$ and the index is for $b_0$.
The term $b_1$ is locally Lipschitz for the LLN and one-sided Lipschitz for the CLT.
\tabnotetext{fn:limit-lifted}
See Branicki and Uda \cite[Section~4.1.1 and (4.29)]{BU21} for the lifted process.
With this paper's periodic measures $\mu_t$, set
$\bar\mu(\mathrm dt,\mathrm dx):=\tau^{-1}\mathrm dt\,\mu_t(\mathrm dx)$,
$0\le t<\tau$. Then $\bar\mu(\phi)=\mu^*(\phi)$, with $\mu^*$ defined in~\eqref{de:pm}.
\end{minipage}
\end{table}
\Needspace{2\baselineskip}
\smallskip

The remainder of the paper is organized as follows.  The notation and function
spaces used throughout are collected at the end of this introduction.
Subsection~\ref{sec:Evolution system of measures} constructs the
periodic evolution system of measures and proves weighted exponential
ergodicity.
 Section~\ref{sec:poisson} treats the centered periodic Poisson
equation.  Section~\ref{sec:main} proves the continuous and discrete limit
theorems.  Section~\ref{sec:example} gives the periodic
Ornstein--Uhlenbeck example. Appendix~\ref{app:backward-kolmogorov} establishes the forward and
backward Kolmogorov identities and their classical time-regularity
consequences.

\section{Nonautonomous Poisson equations}
\label{sec:poisson}
Assume that \assumptionlink{H0}{$(\mathbf H_0)$} holds.
We use the weighted H\"older--Lipschitz spaces
$H_p^\alpha(\mathbb R^d)$ introduced in Section \ref{sec:weighted-holder}.
Recall the transition evolution family
$\{P_{s,t}\}_{0\leq s\leq t}$ and the associated generators
$\{\mathcal A_t\}_{t\geq0}$ defined in
\eqref{eq:intro-transition-family} and
\eqref{eq:intro-generator}, respectively. We consider the nonautonomous Poisson equation (NPE):
\begin{equation}\label{2MTimePE}
\partial_t\Phi(t,x)+\mathcal A_t\Phi(t,x)
=
-H(t,x),
\qquad
t\in\RR_+,\quad x\in\RR^d,
\end{equation}
where $H\in L^\infty_{{\rm Per}}
(H_p^\alpha(\mathbb R^d))$
with $p\geq0$ and $\alpha\in(0,1]$,
and $H$ satisfies \emph{centering condition}, that is,
\begin{equation}\label{CenCon}
\mu_t(H(t,\cdot))=0,\quad \forall t\geq 0.
\end{equation}
Here, $\{\mu_t\}_{t\geq0}$ denotes the evolution system of
measures associated with $\{P_{s,t}\}_{0\leq s\leq t}$ (see
Definition~\ref{Def}). Following \cite[Section~2]{KP10}, we interpret the NPE
\eqref{2MTimePE} through the following integral identity.

\begin{definition}\label{def:npe-solution}
A measurable and locally bounded function $\Phi\in C\bigl(\RR_+;C^2_{\mathrm{loc}}(\mathbb R^d)\bigr)$
is called a solution of the NPE \eqref{2MTimePE} if, for every
$x\in\RR^d$ and $0\leq s\leq t$,
\begin{equation}\label{eq:poisson-integral-time}
\Phi(t,x)-\Phi(s,x)
=
-\int_s^t
\bigl[
\mathcal A_r\Phi(r,\cdot)(x)+H(r,x)
\bigr]
\,\dif r.
\end{equation}
\end{definition}

It is standard to consider the following
candidate solution of the NPE \eqref{2MTimePE}:
\begin{equation}\label{SPE21}
\Phi(t,x)
:=
\int_t^\infty
P_{t,r}H(r,\cdot)(x)\,\dif r.
\end{equation}
We are now ready to state the main result of this section.

\begin{proposition}\label{Regu2}
Let \assumptionlink{H0}{$(\mathbf H_0)$} hold
and let $H\in L^\infty_{{per,\tau}}
(H_p^\alpha(\mathbb R^d))$
with $p\geq0$ and $\alpha\in(0,1]$.
Suppose that $H$ satisfies the centering condition
\eqref{CenCon}.
Then $\Phi$ defined by \eqref{SPE21}
is a $\tau$-periodic solution
of the NPE \eqref{2MTimePE} and satisfies the centering condition~\eqref{CenCon}.
Moreover, for every $\kappa\in(0,\alpha\wedge\gamma)$, and $q=p$ for $p>0$, or any $q>0$ for $p=0$, there is a constant
$C=C(\Theta_0,p,q,\alpha,\kappa)>0$ such that
\begin{equation}\label{E2}
\begin{aligned}
\|\Phi\|_{L^\infty_{{per,\tau}}(\mathbf C_q^{2+\kappa}(\mathbb R^d))}
+\|\partial_t\Phi\|_{L^\infty_{{per,\tau}}(\mathbf C_{q+1}^{\kappa}(\mathbb R^d))}
\leq C\|H\|_{L^\infty_{{per,\tau}}(H_p^\alpha(\mathbb R^d))}.
\end{aligned}
\end{equation}
Furthermore, $\Phi$ is unique $\tau$-periodic solution of the NPE \eqref{2MTimePE} satisfying the centering condition \eqref{CenCon} and $\sup_{0\leq t\leq\tau}|\Phi(t,x)|
\leq C V_m(x), x\in\mathbb R^d$
for some constants $C,m>0$.
\end{proposition}

{
\begin{remark}\label{rem:npe-comparison}
\normalfont
\textup{(i)} For nonautonomous Poisson equations,
\cite[Theorem~3.1]{CS17} characterizes classical periodic solvability
on $\mathbb T^d$, while \cite[Theorem~3.15]{LLZ10} establishes
periodic solvability and local Sobolev regularity on $\mathbb R^d$.
Proposition~\ref{Regu2}, under $(\mathbf H_0)$, provides global
polynomially weighted H\"older estimates for the centered periodic
solution and its time derivative, allowing merely measurable
periodic time dependence and spatially H\"older coefficients.

\textup{(ii)} The exponent loss in \eqref{E2},
$0<\kappa<\alpha\wedge\gamma$, can be arbitrarily small.
The following example illustrates why the classical third-order
endpoint cannot generally be attained.
Consider the Ornstein--Uhlenbeck process on $\mathbb R^2$ given by
\[
\dif X_t=-X_t\,\dif t+\sqrt{2}\,\dif W_t,
\qquad
\mathcal L=\Delta-x\cdot\nabla,
\qquad
\mu=N(0,I_2).
\]
Choose a radial cutoff $\chi\in C_c^\infty(B_{1/2}(0))$
equal to one on $B_{1/4}(0)$, and define
\[
U(x)=
\begin{cases}
\displaystyle
\chi(x)(x_1^3-3x_1x_2^2)
\log\log\frac{\mathrm e}{|x|},
& 0<|x|<1/2,\\
0,& \text{otherwise}.
\end{cases}
\]
Then $f:=-\mathcal LU\in C_c^1(\mathbb R^2)$ satisfies
$\mu(f)=0$, and the centered periodic solution corresponding to
$H(t,x)=f(x)$ is $\Phi(t,x)=U(x)$.
However, $U\notin C^3_{\mathrm{loc}}(\mathbb R^2)$.
Thus, even with smooth coefficients and a time-independent
forcing in $C_c^1(\mathbb R^2)$, the classical third-order
regularity may fail. This illustrates the near-optimality of
the spatial regularity in \eqref{E2} when $\alpha=\gamma=1$.
\end{remark}
}

{To prove Proposition~\ref{Regu2}, we estimate the integrand in
\eqref{SPE21} near $r=t$ by short-time regularization
(Proposition~\ref{PES}) and at infinity by exponential ergodicity
(Proposition~\ref{PES-long}). Section~\ref{sec:poisson-proof} then proves
the time regularity and uniqueness.}

\subsection{Short-time regularity of the transition semigroup}
\label{sec:transition-preliminaries}
{Throughout this subsection,}
\hyperref[HG]{$(\mathbf H^\sigma_\gamma)$} and
\hyperref[HB]{$(\mathbf H^b_\gamma)$} are in force.
{Let $\rho\in C_c^\infty(B_1)$ be nonnegative with
$\int\rho\,\dif x=1$, and define}
\begin{align}\label{de:smb}
    (b*\rho)(t, x) := (b(t, \cdot) * \rho)(x) = \int_{\mathbb{R}^d} b(t, y) \rho(x - y) dy,
\end{align}
where $C_c^\infty(B_1)$ is the space of all smooth functions supported on a ball of radius $1$ of $\mathbb{R}^d$.
Under \hyperref[HB]{$(\mathbf H^b_\gamma)$}, the vector field
$b*\rho$ is globally Lipschitz in space. Hence, for
every $s\geq0$ and $x\in\mathbb R^d$, the integral equation
\begin{equation}\label{eq:tf}
\theta_{t,s}(x)
=
x+\int_s^t
(b*\rho)(r,\theta_{r,s}(x))\,\dif r,
\qquad t\geq s,
\end{equation}
admits a unique global absolutely continuous solution.
For $T>0$, write
$\mathcal D_T:=\{(s,t):s\geq0,\ 0<t-s\leq T\}$ and denote by
\begin{align}\label{eq:gk}
 g_\lambda(t,x):=t^{-d/2}\exp\bigl(-\lambda^2|x|^2/t\bigr),\qquad \lambda, t>0.
\end{align}

The following density estimates, from \cite{MPZ21}, provide both the
minorization bound used in Section~\ref{sec:Evolution system of measures}
and the derivative bounds used in Proposition~\ref{PES} below.
\begin{lemma}
    \label{le:he}
Let $T>0$. The following bounds hold
for $(s,t)\in\mathcal D_T$ and $x,y\in\RR^d$.
    \begin{enumerate}
        \item[$(i)$] \textrm{(Two-sided bounds)} For some
        $\lambda_0\in(0,1]$ and $C_0\geq1$, it holds that
        \[
        C_0^{-1} g_{\lambda_0^{-1}}\bigl(t-s,\theta_{t,s}(x)-y\bigr) \leq p(s,x,t,y) \leq C_0 g_{\lambda_0}\bigl(t-s,\theta_{t,s}(x)-y\bigr).
        \]
        \item[$(ii)$] (Gradient in $x$) For some $\lambda_1\in(0,1]$ and $C_1>0$,
it holds that
        \[
        |D_x p(s,x,t,y)| \leq C_1 (t-s)^{-1/2} g_{\lambda_1}\bigl(t-s,\theta_{t,s}(x)-y\bigr).
        \]
        \item[$(iii)$] (Second derivative in $x$) For some $\lambda_2,C_2>0$, it holds that
        \[
        \|D_x^2 p(s,x,t,y)\| \leq C_2 (t-s)^{-1} g_{\lambda_2}\bigl(t-s,\theta_{t,s}(x)-y\bigr).
        \]
    \end{enumerate}
Here, all constants depend only on $T,d,\gamma,\kappa_0,\kappa_1$.
\end{lemma}

We also use the following moment bound to remove stopping
times and pass to limits.

\begin{lemma}\label{lem:finite-time-moments}
For every $m,T>0$, there is a constant $C>0$
depending only on $m,T,d,\kappa_0,\kappa_1$, such that, for all $x\in\RR^d$,
\begin{equation}\label{eq:c3-finite-moments}
\sup_{s\geq0}\EE\!\left[\sup_{s\leq r\leq s+T}V_m(X_r^{s,x})\right]
\leq CV_m(x).
\end{equation}

\end{lemma}
\begin{proof}
Fix $s\geq0$, $x\in\RR^d$ and $m,T>0$, and write $X_r:=X_r^{s,x}$ for simplicity.
Note that
\begin{equation}\label{eq:weight-derivatives}
 DV_m(y)=myV_{m-2}(y),\qquad
 D^2V_m(y)=m(m-2)V_{m-4}(y)yy^{*}+mV_{m-2}(y)\mathbb{I}_d,
\end{equation}
where \(\mathbb{I}\) is the \(d\times d\) identity matrix. By \hyperref[HB]{$(\mathbf H^b_\gamma)$} and
\hyperref[HG]{$(\mathbf H^\sigma_\gamma)$}, we have
\[
 |\mathcal A_rV_m(y)|\lesssim V_m(y),\qquad
 |\sigma^*(r,y)DV_m(y)|^2\lesssim V_m(y)^2.
\]
For $R>|x|$, let $\tau_R:=\inf\{r\geq s:|X_r|\geq R\}$.
By It\^o's formula, for $s\leq t\leq s+T$, we have
\[
 V_m(X_{t\wedge\tau_R})
 =V_m(x)+\int_s^{t\wedge\tau_R}\mathcal A_rV_m(X_r)\,\dif r+M_t^R,
\]
where $M_t^R$ is a square integrable martingale defined as:
\[
 M_t^R:=\int_s^{t\wedge\tau_R}
 \langle\sigma^*(r,X_r)DV_m(X_r),\dif W_r\rangle.
\]
Set
\[
 F_R(t):=\EE\!\left[\sup_{s\leq v\leq t}V_m(X_{v\wedge\tau_R})\right].
\]
By the Burkholder-Davis-Gundy inequality, we have
\begin{align*}
 \EE\!\left[\sup_{s\leq v\leq t}|M_v^R|\right]
 &\lesssim \EE\!\left[\left(
       \int_s^{t\wedge\tau_R}V_m(X_r)^2\,\dif r\right)^{1/2}\right]\\
 &\lesssim\EE\!\left[
       \left(\sup_{s\leq v\leq t}V_m(X_{v\wedge\tau_R})\right)^{1/2}
       \left(\int_s^{t\wedge\tau_R}V_m(X_r)\,\dif r\right)^{1/2}\right].
\end{align*}
By the Young inequality, we have there is $C>0$ such that
\[
 \EE\!\left[\sup_{s\leq v\leq t}|M_v^R|\right]\leq
\tfrac12F_R(t)+C\int_s^tF_R(r)\,\dif r.
\]
Then we have
\[
 F_R(t)\leq2V_m(x)+C\int_s^tF_R(r)\,\dif r.
\]
As $\sup_{r\in[s,s+T]}F_R(r)<\infty$, then by Gronwall's inequality, we have
\[
\EE\!\left[\sup_{s\leq v\leq t}V_m(X_{v\wedge\tau_R})\right]\leq 2
\e^{C T}V_m(x).
\]
Since $\tau_R\uparrow\infty$ almost surely as $R\to\infty$,
by Fatou's lemma, we have, uniformly in $s\geq0$,
\[
 \EE\!\left[\sup_{s\leq r\leq s+T}V_m(X_r)\right]
 \leq\liminf_{R\to\infty}F_R(s+T)
 \leq2\e^{C T}V_m(x),
\]
which implies \eqref{eq:c3-finite-moments}.
\end{proof}

Before presenting the short-time regularity bound by the heat-kernel estimates presented in Lemma \ref{le:he},
we also nees the weighted H\"older estimates as below (see \cite{CXZZ24}).

\begin{lemma}\label{Le:Cs}
Let $p\geq0$ and $\beta\geq0$.
Then the following statements hold.
\begin{itemize}
\item[(1)] Let $\beta>0$ be non-integer and let
$m\in\mathbb N$ satisfy $m>\beta$. Then
\begin{align*}
\|f\|_{\mathbf C_p^\beta(\mathbb R^d)}
\asymp
\|f\|_{L^\infty_p(\mathbb R^d)}
+\sup_{0<|v|\leq1}
\frac{\|\delta_v^m f\|_{L^\infty_p(\mathbb R^d)}}{|v|^\beta}=: \|f\|_{L^\infty_p(\mathbb R^d)}
+[f]_{\mathbf C_p^\beta(\mathbb R^d)}.
\end{align*}

\item[(2)] Let $\beta>0$ be non-integer and let
$\theta\in(0,1)$ be such that $\theta\beta$ is not an integer.
Then
\begin{align*}
\|f\|_{\mathbf C_p^{\theta\beta}(\mathbb R^d)}
\lesssim
\|f\|_{L^\infty_p(\mathbb R^d)}^{1-\theta}
\|f\|_{\mathbf C_p^\beta(\mathbb R^d)}^\theta.
\end{align*}

\item[(3)] Let $\beta_1,\beta_2>0$ be non-integer and $p_1,p_2\geq0$.
Then
\begin{align*}
\|fg\|_{\mathbf C_{p_1+p_2}^{\beta_1\wedge\beta_2}(\mathbb R^d)}
\lesssim
\|f\|_{\mathbf C_{p_1}^{\beta_1}(\mathbb R^d)}
\|g\|_{\mathbf C_{p_2}^{\beta_2}(\mathbb R^d)}.
\end{align*}

\item[(4)] Let $\alpha>0$ and let $k\in\mathbb N$
satisfy $k>\alpha$. For $0<\beta\leq\alpha$, we have
\[
\|\delta_v^k f\|_{\mathbf C_p^\beta(\mathbb R^d)}
\lesssim
|v|^{\alpha-\beta}V_p(v)
\|f\|_{\mathbf C_p^\alpha(\mathbb R^d)},
\qquad v\in\mathbb R^d.
\]
For $\beta=0$, the corresponding estimate reads
\[
\|\delta_v^k f\|_{L_p^\infty(\mathbb R^d)}
\lesssim
|v|^\alpha V_p(v)
\|f\|_{\mathbf C_p^\alpha(\mathbb R^d)},
\qquad v\in\mathbb R^d.
\]
\end{itemize}
\end{lemma}

We are now ready to state the main result of this subsection.
\begin{proposition}\label{PES}
Let
\hyperref[HG]{$(\mathbf H^\sigma_\gamma)$} and
\hyperref[HB]{$(\mathbf H^b_\gamma)$} hold and
$\phi\in H_p^\alpha(\mathbb R^d)$ with $p\geq0$ and $\alpha\in(0,1]$.
For every $\kappa\in(0,\alpha\wedge\gamma)$, there is a constant
$C=C(d,\gamma,\kappa_0,\kappa_1,p,\alpha,\kappa)>0$ such that,
for all $s\geq0$ and $0<h\leq1$,
\begin{equation}\label{eq:c3-short-smoothing}
 \|P_{s,s+h}\phi\|_{\mathbf C_p^{2+\kappa}(\mathbb R^d)}
 \leq C h^{\frac{\alpha\wedge\gamma-\kappa}{2}-1}
 {\|\phi\|_{H_p^\alpha(\mathbb R^d)}},
\end{equation}
\end{proposition}

\begin{proof}
\emph{Step 1:}
By Lemma~\ref{lem:finite-time-moments}, we have for any $s\geq 0$,
\begin{equation}\label{eq:c3-local-semigroup}
\sup_{h\in[0,1]}\|P_{s,s+h}\phi\|_{L^\infty_p(\mathbb R^d)}\lesssim\|\phi\|_{L^\infty_p(\mathbb R^d)}.
\end{equation}
and similarly get for any $s\geq 0$ and $x\in\mathbb{R}^d$,
\begin{equation}\label{PES3}
\sup_{h\in[0,1]}V_p(\theta_{s+h,s}(x))\lesssim V_p(x).
\end{equation}
By Lemma~\ref{le:he} (ii) and (iii), we have for $i=1,2$ and $0<h\leq1$,
\begin{equation}\label{eq:c3-rough-derivatives}
\begin{aligned}
\|D^iP_{s,s+h}\phi\|_{L^\infty_p(\mathbb R^d)}
&\leq \|\phi\|_{L^\infty_p(\mathbb R^d)}\sup_{x\in\mathbb{R}^d}\int_{\RR^d}|D_x^ip(s,x,s+h,y)|
 V_p(y)|\,\dif y/V_p(x)\\
&\overset{\eqref{eq:c3-finite-moments}}\lesssim h^{-i/2}\|\phi\|_{L^\infty_p(\mathbb R^d)}.
\end{aligned}
\end{equation}
On the other hand, noting that $\int_{\RR^d}D_x^ip(s,x,s+h,y)\,\dif y=0$, then we have
\[
D^iP_{s,s+h}\phi(x)
=\int_{\RR^d}D_x^ip(s,x,s+h,y)
 \bigl(\phi(y)-\phi(\theta_{s+h,s}(x))\bigr)\,\dif y.
\]
By the definition of $H_p^\alpha(\mathbb R^d)$ in
\eqref{eq:Hp-alpha}, we have for any
$\alpha\in(0,1]$ and $z\in\mathbb R^d$,
\begin{equation}\label{PES1}
\|\delta_z\phi\|_{L^\infty_p(\mathbb R^d)}
\lesssim (|z|^\alpha\wedge1)V_p(z)\|\phi\|_{H_p^\alpha(\mathbb R^d)}.
\end{equation}
Since for each fixed $\lambda>0$,
\begin{equation}\label{PES2}
\int_{\RR^d}g_\lambda(h,z)(|z|^\alpha\wedge1)V_p(z)\,\dif z
\overset{\eqref{eq:gk}}\lesssim h^{\alpha/2},\qquad 0<h\leq1,
\end{equation}
combining these bounds with \eqref{PES3}, we get
\begin{equation}\label{PES4}
\|D^iP_{s,s+h}\phi\|_{L^\infty_p(\mathbb R^d)}
\lesssim h^{(\alpha-i)/2}\|\phi\|_{H_p^\alpha(\mathbb R^d)},
\qquad i=1,2,\quad 0<h\leq1.
\end{equation}
Put $\zeta:=2+\kappa-(\alpha\wedge\gamma)\in(0,2)$.
Interpolating
\eqref{eq:c3-local-semigroup} and
\eqref{eq:c3-rough-derivatives} yields
\begin{equation}\label{eq:c3-second-difference}
\|\delta_v^2P_{s,s+r}\psi\|_{L^\infty_p(\mathbb R^d)}
\lesssim |v|^\zeta r^{-\zeta/2}\|\psi\|_{L^\infty_p(\mathbb R^d)},
\quad 0<r\leq1,\quad 0<|v|\leq1.
\end{equation}

\emph{Step 2.}
For any operators $A,B$, denote $[A,B]:=AB-BA$. Since $H_p^\alpha(\mathbb R^d)\subset\mathbf C_p^{\alpha/2}(\mathbb R^d)$,
Proposition~\ref{prop:app-backward-kolmogorov}(iii) gives
\[
[\delta_v,P_{s,s+h}]\phi
=-\int_0^h P_{s,s+r}[\mathcal A_{s+r},\delta_v]P_{s+r,s+h}\phi\,\dif r,
\]
where
\begin{align}\label{eq:c1}
[\mathcal A_t,\delta_v]f(x)
=-\langle\delta_vb(t,x),Df(x+v)\rangle
-\tfrac12\langle\delta_v(\sigma\sigma^*)(t,x),D^2f(x+v)\rangle_{\mathrm{HS}}.
\end{align}
Then we have
\begin{align}\label{eq:c11}
\delta_v^3P_{s,s+h}\phi
={}&\int_0^h\delta_v^2P_{s,s+r}
       [\langle\delta_vb(s+r,\cdot),D(P_{s+r,s+h}\phi)(\cdot+v)\rangle]\,\dif r\nonumber\\
&+\tfrac12\int_0^h\delta_v^2P_{s,s+r}
       [\langle\delta_v(\sigma\sigma^*)(s+r,\cdot),D^2(P_{s+r,s+h}\phi)(\cdot+v)\rangle_{\mathrm{HS}}]\,\dif r\nonumber\\
&+\delta_v^2P_{s,s+h}\delta_v\phi
=:Q_1+Q_2+Q_3.
\end{align}
We note that for any $t\geq 0$ and $0<|v|\leq1$,
\[\|\delta_vb(t,\cdot)\|_{L^\infty(\mathbb R^d)}+
\|\delta_v(\sigma\sigma^*)(t,\cdot)\|_{L^\infty(\mathbb R^d)}\lesssim |v|^\gamma.\]
By \eqref{PES4} and \eqref{eq:c3-second-difference}, we have
\begin{align*}
\|Q_1\|_{L^\infty_p(\mathbb R^d)}
&\lesssim \|\phi\|_{H_p^\alpha(\mathbb R^d)}|v|^{\zeta+\gamma}
 \int_0^h r^{-\zeta/2}(h-r)^{(\alpha-1)/2}\,\dif r\\
 &\lesssim \|\phi\|_{H_p^\alpha(\mathbb R^d)}|v|^{\zeta+\gamma}h^{-\zeta/2},\\
\|Q_2\|_{L^\infty_p(\mathbb R^d)}
&\lesssim \|\phi\|_{H_p^\alpha(\mathbb R^d)}|v|^{\zeta+\gamma}
 \int_0^h r^{-\zeta/2}(h-r)^{(\alpha-2)/2}\,\dif r\\
 &\lesssim \|\phi\|_{H_p^\alpha(\mathbb R^d)}|v|^{\zeta+\gamma}h^{-\zeta/2},\\
\|Q_3\|_{L^\infty_p(\mathbb R^d)}
&\lesssim \|\phi\|_{H_p^\alpha(\mathbb R^d)}|v|^{\zeta+\alpha}h^{-\zeta/2}.
\end{align*}
Since $\zeta+(\alpha\wedge\gamma)=2+\kappa$, we have
\begin{equation}\label{eq:c3-third-difference}
\|\delta_v^3P_{s,s+h}\phi\|_{L^\infty_p(\mathbb R^d)}
\lesssim |v|^{2+\kappa}h^{-\zeta/2}\|\phi\|_{H_p^\alpha(\mathbb R^d)}.
\end{equation}
{By Lemma~\ref{Le:Cs}(1), \eqref{eq:c3-local-semigroup} and
\eqref{eq:c3-third-difference}, we have \eqref{eq:c3-short-smoothing}.}
\end{proof}

\subsection{Long-time regularity of the transition semigroup}
\label{sec:Evolution system of measures}
In this section, under \assumptionlink{H0}{$(\mathbf H_0)$}, we establish
existence and uniqueness of the periodic evolution system and the weighted exponential convergence  in Lemma~\ref{th:VE}.
Together with Proposition~\ref{PES}, this gives the long-time weighted
regularity estimate in Proposition \ref{PES-long}. Before that, we first introduce some basic concepts and auxiliary results for later use.

\begin{definition}\label{Def}
{A family of probability measures $\{\mu_t\}_{t\geq0}$ is an
\emph{evolution system of measures} for $\{P_{s,t}\}_{0\leq s\leq t}$ with initial law
$\pi$ if $\mu_0=\pi$ and}
\[
\mu_s(P_{s,t} f) = \mu_t(f),\ \ \forall\, 0 \le s \le t,\ f\in\mathcal{B}_b(\mathbb R^d).
\]
Such a system is $\tau$-periodic if, in addition,
$\mu_{t+\tau}=\mu_t$ for every $t\geq0$.
\end{definition}
\begin{remark}\label{Re1}
{The evolution system of measures $\{\mu_{t}\}_{t\geq 0}$ is uniquely determined by the initial distribution $\pi$. Specifically, under \hyperref[HG]{$(\mathbf{H}^\sigma_{\gamma})$} and \hyperref[HB]{$(\mathbf{H}^b_{\gamma})$}, for any initial value $\xi$ with $\mathcal{L}_{\xi}=\pi$ independent of $\{W_t\}_{t\geq 0}$, the SDE \eqref{1.1} admits a unique weak solution $\{X^{\xi}_{0,t}; t\geq 0\}$ in law. Denote by $X^{\pi}_{t}:=X^{\xi}_{0,t}$. We have
\begin{equation*}
dX^{\pi}_{t}=b(t,X^{\pi}_{t})\,\mathrm{d}t+\sigma(t,X^{\pi}_{t})\,\mathrm{d} W_t,\quad X^{\pi}_{0}=\xi.
\end{equation*}
Consequently, $\mu_t=\mathcal{L}_{X^{\pi}_{t}}$ is uniquely well-defined for any $t\geq 0$ (see \cite[Theorem 1.2]{MPZ21}). Then we denote by
$\{\mu^{\pi}_t\}_{t\geq0}$ the \textbf{evolution system of measures} for $\{P_{s,t}\}_{0\leq s\leq t}$ on $\RR_{+}$ with initial distribution $\mu^{\pi}_0=\pi$. Based on the observations above, for different initial distributions $\pi$, the constructed $\{\mu^{\pi}_t\}_{t\geq0}$ are different. Our goal now is to find a family of $\{\mu^{\pi}_t\}_{t\geq0}$ that possesses periodic properties. The key step to achieve this is to find an appropriate initial distribution $\pi$.}
\end{remark}

Additionaly, under \hyperref[HP]{$(\mathbf{H}^{b,\sigma}_{\mathrm{per}})$}, the  transition family is $\tau$-periodic in the sense that
\begin{align*}
P_{s,t}(x,\cdot) = P_{s+\tau, t+\tau}(x,\cdot), \qquad \forall x \in \mathbb{R}^d,\; t \ge s.
\end{align*}
{Define
\[
P_{0,\tau}^0:=\mathrm{Id},\qquad
P_{0,\tau}^n:=\underbrace{P_{0,\tau}\circ\cdots\circ P_{0,\tau}}_{n\text{ times}},
\qquad n=1,2,\ldots.
\]
For $p>0$, set $\mathcal P_p:=\{\mu\in\mathcal P:\mu(V_p)<\infty\}$
and define the weighted total variation distance for
$\mu_1,\mu_2\in\mathcal P_p$ by}
\[
\|\mu_1-\mu_2\|_{\!\,_{\mathrm{Var};V_p}}:=\sup_{\varphi:\|\varphi\|_{L^\infty_p(\mathbb R^d)}\leq 1}|\mu_1(\varphi)-\mu_2(\varphi)|.
\]

The next lemma gives the exponential ergodicity of the skeleton Markov chain of the Markov semigroup $\{P_{s,t}\}_{0\leq s\leq t}$.

\begin{lemma}\label{LHM}
Let $p>0$.
The Markov transition semigroup $\{P^n_{0,\tau}\}_{n\in\mathbb{N}_0}$ has a unique invariant measure
$\mu_*\in\mathcal P_p$, and there are constants $C,\lambda>0$, depending only on
$\Theta_0,p$, such that, for
$n\in\mathbb N_0$ and $x\in\RR^d$,
\begin{align*}
\|P^n_{0,\tau}(x,\cdot)-\mu_*\|_{\!\,_{\mathrm{Var};V_p}}
\leq C \e^{-\lambda n}V_p(x).
\end{align*}

\end{lemma}
\begin{proof}
{By \cite[Theorem~1.2]{HM11}, it suffices to verify the
following conditions for some $\gamma_0\in(0,1)$, $\gamma_1>0$ and
$\gamma_2\in(0,1]$.}
\begin{enumerate}
 \item[$(1)$]
\phantomsection\label{AS1}
For any $x\in\mathbb{R}^d$
      \begin{align}
      P_{0,\tau}V_p(x)\leq \gamma_0 V_p(x)+\gamma_1.\label{ME}
      \end{align}
\item[$(2)$]
\phantomsection\label{AS2}
There exists a probability measure $\nu$ such that for any $A\in\mathcal{B}(\mathbb{R}^d)$,
    \begin{align}
    \inf_{x\in \mathcal{C}_{p,R}} P_{0,\tau}(x,A)\geq \gamma_2 \nu(A),\label{Ir}
     \end{align}
    where $\mathcal{C}_{p,R}:=\{x: V_p(x)\leq R\}$ with some $R>2\gamma_1/(1-\gamma_0)$.
\end{enumerate}

We first check condition \hyperref[AS1]{$(1)$}. {By \eqref{eq:app-forward-integral} with $\psi=V_p$, for each $s\geq0$, $p\geq4$ and almost every $t>s$, we have}
\begin{align}\label{ME1}
\frac{\dif }{\dif t}\mathbb{E}[V_p(X^{s,x}_{t})]=
\mathbb{E}[\mathcal{A}_tV_p(X^{s,x}_{t})],\quad \mathbb{E}[V_p(X^{s,x}_{s})]=V_p(x).
\end{align}
{By \eqref{eq:weight-derivatives},
\hyperref[HG]{$(\mathbf{H}^\sigma_{\gamma})$} and
\hyperref[HD]{$(\mathbf{H}^{b}_{\mathrm{dis}})$}, there exist constants
$\tilde\kappa_2,\tilde\kappa_3>0$ such that}
\begin{align}
\mathcal{A}_tV_p(x)\overset{\eqref{eq:intro-generator}}
=&\langle b(t,x),DV_p(x)\rangle +
 \frac12 \big\langle (\sigma\sigma^*)(t,x),D^2V_p(x)\big\rangle_{\mathrm{HS}}\nonumber\\
 \leq &- \tilde{\kappa}_2 V_{p}(x) +\tilde{\kappa}_3.\label{in:Ap}
\end{align}
This implies
\begin{align*}
\frac{\dif }{\dif t}\mathbb{E}[V_p(X_{t}^{s,x})]\overset{\eqref{ME1}}\leq &- \tilde{\kappa}_2
\mathbb{E}[ V_{p}(X_{t}^{s,x})] +\tilde{\kappa}_3.
\end{align*}
By Gronwall's inequality and Lemma \ref{lem:finite-time-moments}, we have
\begin{align}
\mathbb{E}[V_p(X_{t}^{s,x})]\leq\mathrm{e}^{-\tilde{\kappa}_2(t-s)}V_p(x)+\tilde{\kappa}_3/\tilde{\kappa}_2,\label{VPEM}
\end{align}
for $p\geq4$. For $0<p<4$, the corresponding estimate follows from
the case $p=4$ and Jensen's inequality. After changing the constants, \eqref{VPEM} and hence
\eqref{ME} hold for every $p>0$.

{To verify \hyperref[AS2]{$(2)$}, we use the linear growth of
$b*\rho$ and Gronwall's inequality in \eqref{eq:tf} to obtain}
\begin{align}\label{k:s2}
|\theta_{s+t,s}(x)|\leq C_T(1+|x|),
\qquad s\geq0,\quad 0\leq t\leq T.
\end{align}
{Fix $T\geq\tau$. The lower bound in Lemma~\ref{le:he} gives}
\begin{align*}
p(0,x;\tau,y)\geq C_0^{-1} g_{\lambda_0^{-1}}\bigl(\tau,\theta_{\tau,0}(x)-y\bigr)
\geq \underline p_R(y),\qquad x\in\mathcal C_{p,R},
\end{align*}
where
\[
\underline p_R(y):=C_0^{-1}\tau^{-d/2}
\exp\left[-\lambda_0^{-2}
\frac{\bigl(C_T(1+R^{1/p})+|y|\bigr)^2}{\tau}\right].
\]
The function $\underline p_R$ is strictly positive and integrable. Set
\[
\gamma_2:=\int_{\mathbb R^d}\underline p_R(y)\,\mathrm dy,
\qquad
\nu(A):=\gamma_2^{-1}\int_A\underline p_R(y)\,\mathrm dy.
\]
Since $\underline p_R$ is a lower bound for a probability density,
$0<\gamma_2\leq1$, and
\[
\inf_{x\in\mathcal C_{p,R}}P_{0,\tau}(x,A)
\geq\gamma_2\nu(A).
\]
Thus \eqref{Ir} holds. The Lyapunov--minorization theorem now gives
the claimed $V_p$-uniform geometric ergodicity.
\end{proof}

By Lemma~\ref{LHM}, we further get the periodic evolution system and
weighted exponential convergence for the transition family $\{P_{s,t}\}_{0\leq s\leq t}$.
\begin{lemma}\label{th:VE}
There exists a $\tau$-periodic evolution system $\{\mu_t\}_{t\geq0}$
for $\{P_{s,t}\}_{0\leq s\leq t}$. Moreover, for every $p>0$, there are constants $C,\lambda>0$,
depending only on $\Theta_0,p$, such that,
for all $t>s\geq0$ and $x\in\RR^d$,
\begin{align}\label{eq:VE}
\|P_{s,t}(x,\cdot)-\mu_t\|_{{\rm Var}; V_p}
\leq C \e^{-\lambda (t-s)}V_p(x).
\end{align}
{This system is unique among periodic evolution systems
$\{\nu_t\}_{t\geq0}$ with $\nu_0(V_{p'})<\infty$ for some $p'>0$.}
\end{lemma}
\begin{proof}
Fix $p>0$. Constants depend only on $\Theta_0,p$.
By Lemma~\ref{LHM}, $P_{0,\tau}$ has an invariant measure
$\mu_0\in\mathcal P_p$ satisfying
\begin{equation}\label{PTE1}
\|P_{0,\tau}^n(x,\cdot)-\mu_0\|_{{\rm Var};V_p}
\lesssim \e^{-\lambda n}V_p(x),\qquad n\in\mathbb N_0.
\end{equation}
The invariant measures obtained for different $p$ coincide by uniqueness
in $\mathcal P_{p_1\wedge p_2}$. Set $\mu_t=P_{0,t}^*\mu_0$.
The Chapman-Kolmogorov identity gives the evolution property, and
periodicity of $\{P_{s,t}\}_{0\leq s\leq t}$ gives
\begin{equation}\label{eq:periodic-measure-direct}
\mu_{t+\tau}
=P_{\tau,t+\tau}^*P_{0,\tau}^*\mu_0
=P_{0,t}^*\mu_0=\mu_t.
\end{equation}
By \eqref{VPEM} and invariance of $\mu_0$,
\begin{equation}\label{PTE2}
P_{s,t}V_p(x)\lesssim V_p(x),\qquad
\sup_{t\geq0}\mu_t(V_p)\lesssim_p1.
\end{equation}

For $s\in[0,\tau)$ and $n\geq1$, periodicity yields
\begin{equation}\label{p2}
P_{s,s+n\tau}=P_{s,s+\tau}^n
=P_{s,\tau}P_{0,(n-1)\tau}P_{0,s}.
\end{equation}
If $|\varphi|\leq V_p$, then \eqref{PTE1}-\eqref{p2} imply
\begin{align*}
|P_{s,s+n\tau}\varphi(x)-\mu_s(\varphi)|
&\leq P_{s,\tau}
 \bigl|P_{0,(n-1)\tau}P_{0,s}\varphi-\mu_0(P_{0,s}\varphi)\bigr|(x)\\
&\lesssim_p \e^{-\lambda(n-1)}P_{s,\tau}V_p(x)
\lesssim \e^{-\lambda n}V_p(x).
\end{align*}
For $n=0$, the same bound follows from
$|\varphi(x)-\mu_s(\varphi)|\leq V_p(x)+\mu_s(V_p)$ and
\eqref{PTE2}. Hence
\begin{equation}\label{Vp-ergodicity}
\|P_{s,s+\tau}^n(x,\cdot)-\mu_s\|_{{\rm Var};V_p}
\lesssim\e^{-\lambda n}V_p(x),\qquad n\in\mathbb N_0.
\end{equation}
For $t>s$, put $m=\lfloor(t-s)/\tau\rfloor$. The evolution property
and \eqref{PTE2} give
\begin{align*}
P_{s,t}\varphi(x)-\mu_t(\varphi)
&=(P_{s,s+\tau}^m-\mu_s)P_{s+m\tau,t}\varphi(x),\\
\|P_{s,t}(x,\cdot)-\mu_t\|_{{\rm Var};V_p}
&\lesssim\e^{-\lambda m}V_p(x)
\lesssim\e^{-(\lambda/\tau)(t-s)}V_p(x).
\end{align*}
Periodicity extends this bound to every $s\geq0$, proving
\eqref{eq:VE} after renaming the rate.

If $\{\nu_t\}_{t\geq0}$ is another periodic evolution system with
$\nu_0\in\mathcal P_{p'}$ for some $p'>0$, then
$P_{0,\tau}^*\nu_0=\nu_\tau=\nu_0$.
Lemma~\ref{LHM} gives $\nu_0=\mu_0$, and therefore
$\nu_t=P_{0,t}^*\nu_0=\mu_t$ for all $t\geq0$.
\end{proof}

By Proposition \ref{PES} and Lemma~\ref{th:VE}, we have the following long-time weighted
regularity estimate for the transition family $\{P_{s,t}\}_{0\leq s\leq t}$.

\begin{proposition}\label{PES-long}
Let \assumptionlink{H0}{$(\mathbf H_0)$} hold
and $\{\mu_t\}_{t\geq0}$ be the periodic evolution system of measures from
Lemma~\ref{th:VE}. For any fixed $p>0$ and $\alpha\in(0,1]$, it holds that for every $\kappa\in(0,\alpha\wedge\gamma)$, there are constants $C,\lambda>0$,
depending only on $\Theta_0,p,\alpha,\kappa$, such that, for $s\geq0$, $h>1$, and $\phi\in H_p^\alpha(\mathbb R^d)$,
\begin{equation}\label{eq:c3-long-smoothing}
\|P_{s,s+h}\phi-\mu_{s+h}(\phi)\|_{\mathbf C_p^{2+\kappa}(\mathbb R^d)}
\leq C\e^{-\lambda h}\|\phi\|_{L^\infty_p(\mathbb R^d)}.
\end{equation}
\end{proposition}

\begin{proof}
By
\eqref{eq:c3-local-semigroup} and \eqref{eq:c3-rough-derivatives}, we prove that
\[
\|P_{s+1/2,s+1}\psi\|_{\mathbf C_p^\alpha(\mathbb R^d)}
\lesssim\|\psi\|_{L^\infty_p(\mathbb R^d)}.
\]
Applying Proposition~\ref{PES}, we directly get
\begin{equation}\label{eq:c3-unit-smoothing}
\|P_{s,s+1}\psi\|_{\mathbf C_p^{2+\kappa}(\mathbb R^d)}
\lesssim\|\psi\|_{L^\infty_p(\mathbb R^d)}.
\end{equation}
Lemma~\ref{th:VE} gives,
for each fixed $p>0$,
\[
\|P_{r,t}\phi-\mu_t(\phi)\|_{L^\infty_p(\mathbb R^d)}
\lesssim \e^{-\lambda_p(t-r)}\|\phi\|_{L^\infty_p(\mathbb R^d)},\qquad r<t.
\]
For $h>1$, by the semigroup property, we have
\[
P_{s,s+h}\phi-\mu_{s+h}(\phi)
=P_{s,s+1}\bigl(P_{s+1,s+h}\phi-\mu_{s+h}(\phi)\bigr).
\]
By \eqref{eq:c3-unit-smoothing}, we have
\[
\|P_{s,s+h}\phi-\mu_{s+h}(\phi)\|_{\mathbf C_p^{2+\kappa}(\mathbb R^d)}
\lesssim\|P_{s+1,s+h}\phi-\mu_{s+h}(\phi)\|_{L^\infty_p(\mathbb R^d)}
\lesssim \e^{-\lambda(h-1)}\|\phi\|_{L^\infty_p(\mathbb R^d)}
\]
and complete the proof.
\end{proof}

\subsection{Proof of Proposition~\ref{Regu2}}
\label{sec:poisson-proof}
We are now ready to prove the main result of this section. Specifically, we use Proposition \ref{PES} and  Proposition \ref{PES-long} to verity \eqref{SPE21} is well-defined, and use Proposition~\ref{prop:app-backward-kolmogorov}(ii) to verify  the candidate solution \eqref{SPE21} is the solution of the NPE \eqref{2MTimePE}. Finally, uniqueness follows from periodicity and exponential ergodicity.

\begin{proof}[Proof of Proposition~\ref{Regu2}]
Take $q=p$ for $p>0$ and any $q>0$ for $p=0$, and fix
$\kappa\in(0,\alpha\wedge\gamma)$. We use the periodic representative
of $H$ specified in the statement. Due to $q\geq p$, by Lemma \ref{Le:Cs}, we have
\begin{equation}\label{eq:c3-weight-embedding}
H_p^\alpha(\mathbb R^d)\subset H_q^\alpha(\mathbb R^d),
\qquad V_{p+1}\leq V_{q+1}.
\end{equation}

\emph{Step 1.}
By Proposition \ref{PES} and  Proposition \ref{PES-long} and the centering condition
\eqref{CenCon}, we have
\begin{equation}\label{eq:c3-poisson-integrand}
\|P_{t,t+h}H(t+h,\cdot)\|_{\mathbf C_q^{2+\kappa}(\mathbb R^d)}
\lesssim \|H\|_{L^\infty_{{per,\tau}}(H_p^\alpha(\mathbb R^d))}
\begin{cases}
h^{-1+(\alpha\wedge\gamma-\kappa)/2},&0<h\leq1,\\
\e^{-\lambda h},&h>1.
\end{cases}
\end{equation}
Since $\kappa<\alpha\wedge\gamma$, integration in $h$ gives absolute
convergence of \eqref{SPE21} and
\begin{equation}\label{eq:c3-poisson-spatial}
\sup_{t\geq0}\|\Phi(t,\cdot)\|_{\mathbf C_q^{2+\kappa}(\mathbb R^d)}
\lesssim \|H\|_{L^\infty_{{per,\tau}}(H_p^\alpha(\mathbb R^d))}.
\end{equation}
By periodicity of $\{P_{s,t}\}_{0\leq s\leq t}$ and $H$, we have
\[
\Phi(t+\tau,x)
=\int_t^\infty P_{t+\tau,r+\tau}H(r+\tau,\cdot)(x)\,\dif r
=\Phi(t,x).
\]
The moment bound \eqref{PTE2} and \eqref{eq:c3-poisson-integrand} give
\[
\int_t^\infty\mu_t\bigl(|P_{t,r}H(r,\cdot)|\bigr)\,\dif r<\infty.
\]
By Fubini's theorem and the evolution property, we have
\[
\mu_t(\Phi(t,\cdot))
=\int_t^\infty\mu_r(H(r,\cdot))\,\dif r=0.
\]

\emph{Step 2.}
By \eqref{eq:app-weighted-generator} and \eqref{eq:c3-poisson-integrand}, we have
 for $0<v-r\leq1$,
\[
|\mathcal A_rP_{r,v}H(v,\cdot)(x)|
\lesssim V_{q+1}(x)\|H\|_{L^\infty_{{per,\tau}}(H_p^\alpha(\mathbb R^d))}
(v-r)^{-1+(\alpha\wedge\gamma-\kappa)/2},
\]
and for $v-r>1$,
\[
|\mathcal A_rP_{r,v}H(v,\cdot)(x)|
\lesssim V_{q+1}(x)\|H\|_{L^\infty_{{per,\tau}}(H_p^\alpha(\mathbb R^d))}
\e^{-\lambda(v-r)}.
\]
As $\kappa<\alpha\wedge\gamma$, we have
\[
\int_s^t\int_r^\infty
 |\mathcal A_rP_{r,v}H(v,\cdot)(x)|\,\dif v\,\dif r
\lesssim(t-s)V_{q+1}(x)\|H\|_{L^\infty_{{per,\tau}}(H_p^\alpha(\mathbb R^d))}.
\]
By \eqref{eq:app-backward-integral}, then we have
\[
P_{s,v}H(v,\cdot)(x)
=H(v,x)+\int_s^v\mathcal A_rP_{r,v}H(v,\cdot)(x)\,\dif r,
\]
and
\[
(P_{t,v}-P_{s,v})H(v,\cdot)(x)
=-\int_s^t\mathcal A_rP_{r,v}H(v,\cdot)(x)\,\dif r.
\]
Splitting \eqref{SPE21} at $t$ and using Fubini's theorem, we have
\begin{align*}
\Phi(t,x)-\Phi(s,x)
&=-\int_s^tP_{s,v}H(v,\cdot)(x)\,\dif v
  +\int_t^\infty(P_{t,v}-P_{s,v})H(v,\cdot)(x)\,\dif v\\
&=-\int_s^tH(v,x)\,\dif v
  -\int_s^t\int_s^v\mathcal A_rP_{r,v}H(v,\cdot)(x)\,\dif r\,\dif v\\
&\quad-\int_t^\infty\int_s^t\mathcal A_rP_{r,v}H(v,\cdot)(x)\,\dif r\,\dif v\\
&=-\int_s^t H(r,x)\,\dif r
  -\int_s^t\int_r^\infty\mathcal A_rP_{r,v}H(v,\cdot)(x)\,\dif v\,\dif r.
\end{align*}
By \eqref{eq:c3-poisson-integrand}, we similarly have
\[
\int_r^\infty\mathcal A_rP_{r,v}H(v,\cdot)(x)\,\dif v
\overset{\eqref{SPE21}}=\mathcal A_r\Phi(r,\cdot)(x).
\]
Hence
\[
\Phi(t,x)-\Phi(s,x)
=-\int_s^t[H(r,x)+\mathcal A_r\Phi(r,\cdot)(x)]\,\dif r,
\]
which proves \eqref{eq:poisson-integral-time}.

For a compact $K\subset\RR^d$ and $t_0\geq0$, split \eqref{SPE21}
at $t_0+\delta$, where $0<\delta\leq1/2$ and $|t-t_0|<\delta/2$.
By \eqref{eq:c3-poisson-integrand}, we have
\[
\left\|\int_t^{t_0+\delta}P_{t,r}H(r,\cdot)\,\dif r\right\|_{C^2(K)}
\lesssim\delta^{(\alpha\wedge\gamma-\kappa)/2}
\|H\|_{L^\infty_{{per,\tau}}(H_p^\alpha(\mathbb R^d))}.
\]
On $[t_0+\delta,\infty)$, Proposition~\ref{prop:app-backward-kolmogorov}(ii)
and \eqref{eq:c3-poisson-integrand} allow dominated convergence in
$C^2(K)$ as $t\to t_0$. Letting $\delta\downarrow0$, we obtain
$\Phi\in C(\RR_+;C^2_{\mathrm{loc}}(\mathbb R^d))$.
Thus \eqref{eq:poisson-integral-time} gives
\begin{equation}\label{eq:c3-poisson-classical}
\partial_t\Phi=-\mathcal A_t\Phi-H\quad\text{for a.e. }t.
\end{equation}

By \hyperref[HB]{$(\mathbf H^b_\gamma)$},
\hyperref[HG]{$(\mathbf H^\sigma_\gamma)$} and Lemma~\ref{Le:Cs}(3), we have
\begin{equation}\label{eq:c3-generator-weight}
\|\mathcal A_tf\|_{\mathbf C_{q+1}^\kappa(\mathbb R^d)}
\lesssim\|f\|_{\mathbf C_q^{2+\kappa}(\mathbb R^d)},\qquad \forall f\in\mathbf C_q^{2+\kappa}(\mathbb R^d).
\end{equation}
Since $\kappa<\alpha$ and $q\geq p$, we have
\[
\|H(t,\cdot)\|_{\mathbf C_{q+1}^\kappa(\mathbb R^d)}
\lesssim\|H\|_{L^\infty_{{per,\tau}}(H_p^\alpha(\mathbb R^d))}.
\]
Together with \eqref{eq:c3-poisson-spatial}--\eqref{eq:c3-generator-weight},
this proves \eqref{E2}.

\emph{Step 3.}
Let $\widetilde\Phi$ be another centered, $\tau$-periodic
solution with the stated polynomial growth, and set
$U=\Phi-\widetilde\Phi$. Then
\[
\partial_tU+\mathcal A_tU=0,\qquad
\mu_t(U(t,\cdot))=0,\qquad
|U(t,x)|\leq C V_m(x)
\]
for some $C,m>0$, with the equation understood as in
Definition~\ref{def:npe-solution}.
Applying the localization argument in the proof of
\eqref{eq:app-forward-integral} to time mollifications of $U$,
and using Lemma~\ref{lem:finite-time-moments} and periodicity,
we have, for $t\geq0$ and $n\in\mathbb N$,
\[
U(t,x)=P_{t,t+n\tau}U(t+n\tau,\cdot)(x)
      =P_{t,t+n\tau}U(t,\cdot)(x).
\]
By the centering condition on $H$ and Lemma~\ref{th:VE}, we have
\begin{align*}
|U(t,x)|
=\left|P_{t,t+n\tau}U(t,\cdot)(x)
-\mu_{t+n\tau}(U(t,\cdot))\right|
\lesssim \e^{-\lambda n\tau}V_m(x)
\|U(t,\cdot)\|_{L^\infty_m(\mathbb R^d)}
\longrightarrow0
\quad(n\to\infty),
\end{align*}
which proves uniqueness. For $p=0$, the argument applies to every
fixed $q>0$; the solution \eqref{SPE21} is independent of $q$.
\end{proof}

\section{Proofs of the main results}
\label{sec:main}

\subsection{Proofs of LLNs and CLTs of CAFs}

We now apply the NPE \eqref{2MTimePE} developed above to establish the laws of large numbers for the time-inhomogeneous SDE \eqref{1.1}. To this end, we first make a suitable decomposition based on the NPE \eqref{2MTimePE} and then prove the laws of large numbers. We begin by recalling the following basic result (see \cite[Lemma 5.1]{SWX24}).

\begin{lemma}\label{Periodic property}
Let $h:\mathbb{R}_+\to\mathbb{R}$ be bounded, measurable, and
$\tau$-periodic. Then, for any $T>0$,
\begin{align*}
\sup_{a\geq0}\left|\frac{1}{T}\int^{T+a}_a h(s)\,ds-\frac{1}{\tau}\int^{\tau}_0h(s)\,ds\right|\leq \frac{2\tau \|h\|_{L^\infty_{{per,\tau}}(\mathbb R)}}{T}.
\end{align*}
\end{lemma}

Now, we are in the position to prove Theorem~\ref{thm:WLLN}

\begin{proof}[Proof of Theorem~\ref{thm:WLLN}]

\emph{Part (i).}
Since $\phi\in L^\infty_{{per,\tau}}(H_p^\alpha(\mathbb R^d))$,
we choose a $\tau$-periodic representative with
uniformly bounded spatial norm.
By \eqref{VPEM} and \eqref{eq:VE}, we have
\begin{align}\label{pm:I1}
\sup_{t\geq0}|\mu_t(\phi(t,\cdot))|
\lesssim \|\phi\|_{L^\infty_{{per,\tau}}(H_p^\alpha(\mathbb R^d))}.
\end{align}
Set $H(t,x):=\phi(t,x)-\mu_t(\phi(t,\cdot)),$
then $H$ is $\tau$-periodic and satisfies
\[
\mu_t(H(t,\cdot))=0,\qquad
\|H\|_{L^\infty_{{per,\tau}}(H_p^\alpha(\mathbb R^d))}
\lesssim \|\phi\|_{L^\infty_{{per,\tau}}(H_p^\alpha(\mathbb R^d))}.
\]
By Proposition~\ref{Regu2}, for any
$\kappa\in(0,\alpha\wedge\gamma)$,
there exists a unique centered $\tau$-periodic solution
\[
\Phi\in L^\infty_{{per,\tau}}(\mathbf C_p^{2+\kappa}(\mathbb R^d)),
\qquad
\partial_t\Phi\in
L^\infty_{{per,\tau}}(\mathbf C_{p+1}^{\kappa}(\mathbb R^d)),
\]
satisfying
\begin{align}\label{e:Phi}
\partial_t\Phi(t,x)+\mathcal A_t\Phi(t,x)
=-H(t,x)\quad\text{for a.e. }t.
\end{align}
Applying It\^o's formula to $\Phi(t,X_t^{s,x})$ (using Proposition 2.2, with a modifying argument if necessary)
and using \eqref{e:Phi}, we obtain
\begin{align*}
\Phi(s+T,X_{s+T}^{s,x})-\Phi(s,x)
=-\int_s^{s+T}H(t,X_t^{s,x})\,\dif t+M_{s,s+T},
\end{align*}
where
\begin{align}\label{deco2}
M_{s,s+t}:=\int_s^{s+t}
\left\langle \sigma^*(r,X_r^{s,x})
D\Phi(r,X_r^{s,x}),\dif W_r\right\rangle.
\end{align}
Consequently,
\begin{align}\label{P:I}
\pi_T^{s,x}(\phi)-\mu^*(\phi)
=\frac{1}{T}\left[M_{s,s+T}+D_{s,T}
-\bigl(\Phi(s+T,X_{s+T}^{s,x})-\Phi(s,x)\bigr)\right],
\end{align}
where
\[
D_{s,T}:=\int_s^{s+T}\mu_t(\phi(t,\cdot))\,\dif t
-T\mu^*(\phi).
\]

By \eqref{E2} and \eqref{VPEM}, for every $m\geq1$,
we have
\begin{align}\label{M1-a}
\mathbb E|\Phi(s+T,X_{s+T}^{s,x})|^m
+|\Phi(s,x)|^m
\lesssim V_{mp}(x).
\end{align}
Moreover, since $h(t):=\mu_t(\phi(t,\cdot))$
is $\tau$-periodic, Lemma~\ref{Periodic property}
and \eqref{pm:I1} yield
\begin{align}\label{M1-2}
\sup_{s\geq0}|D_{s,T}|
\leq 2\tau\|h\|_{L^\infty_{{per,\tau}}(\mathbb R)}
\lesssim \|\phi\|_{L^\infty_{{per,\tau}}(H_p^\alpha(\mathbb R^d))}.
\end{align}

For every $m\geq2$, it follows from
\eqref{P:I}, \eqref{M1-a} and \eqref{M1-2} that
\begin{align*}
\mathbb E|\pi_T^{s,x}(\phi)-\mu^*(\phi)|^m
\lesssim
\frac{V_{mp}(x)}{T^m}
+\frac{1}{T^m}\mathbb E|M_{s,s+T}|^m.
\end{align*}
By the Burkholder--Davis--Gundy (BDG) inequality,
H\"older's inequality, \eqref{E2}
and \eqref{VPEM}, we have
\begin{align}\label{b1}
\frac{1}{T^m}\mathbb E|M_{s,s+T}|^m
\lesssim&
\frac{1}{T^m}\mathbb E\left[
\left(\int_s^{s+T}
|\sigma^*(t,X_t^{s,x})D\Phi(t,X_t^{s,x})|^2
\,\dif t\right)^{m/2}\right]\nonumber\\
\lesssim&
\frac{1}{T^{m/2+1}}\int_s^{s+T}
\mathbb E[V_{mp}(X_t^{s,x})]\,\dif t
\lesssim \frac{V_{mp}(x)}{T^{m/2}}.
\end{align}
Consequently, for $T\geq1$,
\begin{align}\label{m2high}
\sup_{s\geq0}
\mathbb E|\pi_T^{s,x}(\phi)-\mu^*(\phi)|^m
\lesssim \frac{V_{mp}(x)}{T^{m/2}}.
\end{align}
The case $1\leq m<2$ follows directly from
H\"older's inequality and \eqref{m2high}
with $m=2$. This proves the desired estimate.
The convergence in probability then follows
from Markov's inequality.

\medskip
\noindent\emph{Part (ii).}
For $I_n=[2^n,2^{n+1}]$ with $n\in\mathbb{N}_0$, set
\[
A_n:=\sup_{0\leq u\leq 2^{n+1}}|M_{s,s+u}|,\qquad
B_n:=\sup_{u\in I_n}V_p(X_{s+u}^{s,x}).
\]
Fix $\varepsilon\in(0,1/2)$. For any $T\in I_n$,
by \eqref{P:I}, \eqref{M1-2} and \eqref{E2}, we have
\[
\begin{aligned}
T^{1/2-\varepsilon}
|\pi_T^{s,x}(\varphi)-\mu^*(\varphi)|
\lesssim&
2^{-n(1/2+\varepsilon)}(A_n+B_n+V_p(x))\\
\leq&
\sum_{n=0}^{\infty}
2^{-n(1/2+\varepsilon)}(A_n+B_n+V_p(x))
=:R_\infty.
\end{aligned}
\]
It remains to prove that
\begin{equation}\label{lesst}
R_\infty<\infty,\qquad \mathbb{P}\text{-a.s.}
\end{equation}
For every $m\geq2$, one can derive from Doob's maximal inequality
and \eqref{b1} that
\begin{equation}\label{AN}
\mathbb{E}[A_n^m]
\lesssim
\mathbb{E}\left[
\left(\int_s^{s+2^{n+1}}
|\sigma^*(t,X_t^{s,x})D\Phi(t,X_t^{s,x})|^2
\,\mathrm{d}t\right)^{m/2}
\right]
\lesssim 2^{nm/2}V_{mp}(x).
\end{equation}
whereas by \eqref{eq:c3-finite-moments}
\begin{equation}\label{BN}
\begin{aligned}
\mathbb{E}[B_n^m]
=\mathbb{E}\left[
\sup_{u\in I_n}V_{mp}(X_{s+u}^{s,x})
\right]
\leq
\sum_{k=2^n}^{2^{n+1}-1}
\mathbb{E}\left[
\sup_{v\in[0,1]}V_{mp}(X_{s+k+v}^{s,x})
\right]
\lesssim 2^nV_{mp}(x).
\end{aligned}
\end{equation}
Given $q>0$, choose $m>2\vee q\vee(1/2-\varepsilon)^{-1}$. By \eqref{AN} and \eqref{BN}, we obtain
\[
\begin{aligned}
\left(\mathbb E R_\infty^q\right)^{1/q}
\leq \left(\mathbb E R_\infty^m\right)^{1/m}
&\lesssim V_p(x)
\sum_{n=0}^{\infty}
2^{-n(1/2+\varepsilon)}
\left(2^{n/2}+2^{n/m}+1\right)\\
&\lesssim V_p(x)
\sum_{n=0}^{\infty}2^{-n\varepsilon}
\leq C_{\varepsilon,m}V_p(x).
\end{aligned}
\]
which proves \eqref{lesst}. Thus denote
\[
R_{\phi,\varepsilon}^{s,x}
:=CV_p(x)^{-1}R_\infty
\]
with a sufficiently large constant $C>0$, we have
\[
\sup_{T\geq1}
T^{1/2-\varepsilon}
|\pi_T^{s,x}(\phi)-\mu^*(\phi)|
\leq R_{\phi,\varepsilon}^{s,x}V_p(x),
\qquad \mathbb{P}\text{-a.s.}
\]
Moreover, $\mathbb{E}[(R_{\phi,\varepsilon}^{s,x})^q]
<\infty$ for every $q>0$.
The proof is complete.
\end{proof}

Next, we prove the CLTs for CAFS. We first recall the continuous-time quantitative martingale central limit inequality given in \cite[Theorem~2, p.~278]{Hae88}.

\begin{lemma}\label{continu-martingale}
Let \(r>1\), and let \(L\) be a continuous, locally square-integrable
martingale with \(L_0=0\). Then
\begin{equation}\label{eq:haeusler-continuous}
  d_{\mathrm{K}}(L_1,Z)
  \leq C_r\left(
  \mathbb E\left|\langle L\rangle_1-1\right|^r
  \right)^{\frac{1}{2r+1}}.
\end{equation}
where \(\langle L\rangle\) denotes the quadratic variation process of \(L\),
\(Z\sim N(0,1)\) and \(C_r>0\) is a constant depending only on \(r\).
\end{lemma}

\begin{proof}[Proof of Theorem~\ref{thm:CLT}]
By \eqref{P:I}, we have
\begin{align}
\sqrt{T}\left(\pi^{s,x}_{T}(\phi)
-\mu^{\ast}(\phi)\right)
=\frac{1}{\sqrt{T}}
\left[M_{s,s+T}+D_{s,T}
-(\Phi(s+T,X^{s,x}_{s+T})-\Phi(s,x))\right].
\label{M3-1}
\end{align}
Next, following the approach in \cite{Shi06},
we decompose the left-hand side of \eqref{M3-1}
into two parts: the additive functional of the
associated martingale and the corresponding remainder
term. To achieve the desired convergence rate for the
CLT, we employ Lemma \ref{continu-martingale} to handle
the martingale part, while exploiting the moment
estimates to deal with the remainder term.

Recall the fundamental inequality from \cite{Shi06}:
for any real-valued random variables \(\xi,\zeta\)
and any \(q>0,\sigma>0\),
\begin{align*}
\sup_{z\in\mathbb{R}}
|\mathbb{P}(\xi\leq z)-\mathbb{P}(\sigma Z\leq z)|
\leq
\sup_{z\in\mathbb{R}}
|\mathbb{P}(\zeta\leq z)-\mathbb{P}(\sigma Z\leq z)|
+\mathbb{P}(|\xi-\zeta|>q)+c_\sigma q,
\end{align*}
where \(c_\sigma:=\frac{1}{\sigma\sqrt{2\pi}}\).
As a consequence of the decomposition \eqref{M3-1},
if $\sigma_\phi^2>0$, we obtain the following bound
for any \(q>0\):
\begin{align*}
&\sup_{z\in\mathbb{R}}
\left|\mathbb{P}\left(
\sqrt{T}\left(\pi^{s,x}_{T}(\phi)
-\mu^{\ast}(\phi)\right)\leq z\right)
-\mathbb{P}(\sigma_{\phi}Z\leq z)\right|\\
\leq&
\sup_{z\in\mathbb{R}}
\left|\mathbb{P}\left(
\frac{M_{s,s+T}}{\sqrt{T}}\leq z\right)
-\mathbb{P}(\sigma_{\phi}Z\leq z)\right|
+\mathbb{P}\left(
\frac{\left|D_{s,T}
-(\Phi(s+T,X^{s,x}_{s+T})-\Phi(s,x))\right|}
{\sqrt{T}}>q\right)
+c_{\sigma_\phi}q.
\end{align*}
Consequently, to establish the desired result
\eqref{rate} for $\sigma_\phi^2>0$,
it suffices to show that for any
\(\nu\in(0,1/4)\), there exists a constant
\(C_\nu>0\) satisfying
\begin{equation}
\begin{aligned}
\mathbb{P}\left(
\frac{\left|D_{s,T}
-(\Phi(s+T,X^{s,x}_{s+T})-\Phi(s,x))\right|}
{\sqrt{T}}>T^{-\frac14}\right)
\leq C_\nu V_p(x)T^{-\frac14}
\end{aligned}
\end{equation}
and
\begin{equation}\label{large0}
\sup_{z\in\mathbb{R}}
\left|\mathbb{P}\left(
\frac{M_{s,s+T}}{\sqrt{T}}\leq z\right)
-\mathbb{P}(\sigma_{\phi}Z\leq z)\right|
\leq C_\nu V_p(x)T^{-\nu}.
\end{equation}

For the first inequality, one can derive from
Markov's inequality, \eqref{M1-a}
and \eqref{M1-2} that
\begin{align*}
&\mathbb{P}\left(
\frac{\left|D_{s,T}
-(\Phi(s+T,X^{s,x}_{s+T})-\Phi(s,x))\right|}
{\sqrt{T}}>T^{-\frac14}\right)\\
\leq&
T^{-\frac14}\EE\left[
|\Phi(s+T,X^{s,x}_{s+T})-\Phi(s,x)|
+|D_{s,T}|\right]
\lesssim
V_p(x)T^{-\frac14}.
\end{align*}

For the second inequality, we will estimate the
quadratic variation of the martingale
$\{M_{s,s+t}\}_{t\geq0}$.
The quadratic variation of \(M\) is
\begin{equation}\label{eq:continuous-bracket}
\langle M\rangle_{s,s+T}
=\int_s^{s+T}Q_\phi(t,X_t^{s,x})\,\dif t.
\end{equation}
By the periodicity of $\sigma$ and $\Phi$,
$Q_\phi$ is $\tau$-periodic.
Moreover, by Proposition~\ref{Regu2} and
\hyperref[HG]{$(\mathbf H^\sigma_\gamma)$},
we have $Q_\phi\in L^\infty_{{per,\tau}}
(H_{2p}^{\gamma}(\mathbb R^d)).$ Since $\mu^*(Q_\phi)=\sigma_\phi^2$,
by Theorem~\ref{thm:WLLN} (i),
for every $r>1$,
\begin{equation}\label{eq:continuous-rate-bracket}
\sup_{s\geq0}\mathbb E\left|
\frac{\langle M\rangle_{s,s+T}}{T}
-\sigma_\phi^2
\right|^r
\leq C V_{2pr}(x)T^{-r/2},
\qquad T\geq1.
\end{equation}
If $\sigma_\phi^2>0$, set
\begin{align*}
L_u^T
:=\frac{M_{s,s+uT}}{\sigma_\phi\sqrt{T}},
\quad 0\leq u\leq1,
\end{align*}
then $L^T$ is a continuous square-integrable martingale
and $L_0^T=0$.
Therefore, one can derive from
Lemma \ref{continu-martingale}
and \eqref{eq:continuous-rate-bracket} that
\begin{align*}
\sup_{z\in\mathbb{R}}
\left|\mathbb{P}\left(
\frac{M_{s,s+T}}{\sqrt{T}}\leq z\right)
-\mathbb{P}(\sigma_{\phi}Z\leq z)\right|
=&\sup_{z\in\mathbb{R}}
\left|\mathbb{P}\left(
\frac{M_{s,s+T}}{\sigma_{\phi}\sqrt{T}}\leq z\right)
-\mathbb{P}(Z\leq z)\right|\\
\leq&
C_r\left(\mathbb E
\left|\langle L^T\rangle_1-1\right|^r
\right)^{\frac{1}{2r+1}}\\
\leq&
C V_{\frac{2pr}{2r+1}}(x)
T^{-\frac{r}{4r+2}}\\
\leq&
C V_p(x)T^{-\frac{r}{4r+2}}.
\end{align*}
Hence, given $\nu\in(0,\frac14)$,
choose $r>\max\{1,\frac{2\nu}{1-4\nu}\}$,
then $\frac{r}{4r+2}>\nu$, which proves
\eqref{large0}.

Combining the above estimates and taking
$q=T^{-\frac14}$, we obtain
\begin{align*}
\sup_{s\geq0}\sup_{z\in\mathbb{R}}
\left|\mathbb{P}\left(
\sqrt{T}\left(\pi^{s,x}_{T}(\phi)
-\mu^{\ast}(\phi)\right)\leq z\right)
-\mathbb{P}(\sigma_\phi Z\leq z)\right|\lesssim_\nu
V_p(x)\left(T^{-\nu}+T^{-\frac14}\right)
\lesssim_\nu V_p(x)T^{-\nu},
\end{align*}
which proves \eqref{rate} for the case
$\sigma_\phi^2>0$.

If $\sigma_\phi^2=0$, since for any integrable
real-valued random variable $\xi$ and any
$0\neq z\in\mathbb{R}$,
\begin{align}\label{conequality}
&(1\wedge|z|)
\left|\mathbb{P}(\xi\leq z)
-\mathbf{1}_{[0,\infty)}(z)\right|\nonumber\\
=&(1\wedge|z|)
\left[\mathbb{P}(\xi>z)\mathbf{1}_{(0,\infty)}(z)
+\mathbb{P}(-\xi\geq-z)\mathbf{1}_{(-\infty,0)}(z)\right]
\leq\mathbb{E}|\xi|.
\end{align}
Then we have by It\^o's isometry and
Theorem \ref{thm:WLLN} (i) that
\begin{align*}
\EE\left|\frac{M_{s,s+T}}{\sqrt{T}}\right|
\leq
\left(\frac{\mathbb{E}|M_{s,s+T}|^2}{T}\right)^{\frac12}=\left(
\frac{\mathbb{E}\left[
\int_s^{s+T}Q_\phi(t,X_t^{s,x})\,\dif t
\right]}{T}-\sigma_\phi^2
\right)^{\frac12}
\leq C V_p(x)T^{-\frac14}.
\end{align*}
Moreover, by \eqref{M1-a}
and \eqref{M1-2}, we have
\begin{align*}
\EE\left[
\frac{\left|D_{s,T}
-(\Phi(s+T,X^{s,x}_{s+T})-\Phi(s,x))\right|}
{\sqrt{T}}\right]
\lesssim V_p(x)T^{-\frac12}.
\end{align*}
Consequently, by \eqref{M3-1} and
\eqref{conequality}, we obtain
\begin{align*}
&\sup_{s\geq0}\sup_{z\in\mathbb{R}}
(1\wedge|z|)
\left|\mathbb{P}\left(
\sqrt{T}\left(\pi^{s,x}_{T}(\phi)
-\mu^\ast(\phi)\right)\leq z\right)
-\mathbb{P}(\sigma_\phi Z\leq z)\right|\\
\leq&
\sup_{s\geq0}\EE\left|
\sqrt{T}\left(\pi^{s,x}_{T}(\phi)
-\mu^\ast(\phi)\right)\right|
\lesssim
V_p(x)\left(T^{-\frac14}+T^{-\frac12}\right)
\lesssim
V_p(x)T^{-\frac14}
\leq V_p(x)T^{-\nu},
\end{align*}
which proves \eqref{rate} for the case
$\sigma_\phi^2=0$. The proof is complete.
\end{proof}

\subsection{Proofs of LLNs and CLTs of DAFs}

We now prove Theorems~\ref{disthm:WLLN} and~\ref{discrete thm}. Recall that \(t_i:=s+i\eta\) for \(i\in\mathbb N_0\). For \(r\geq s\), set
\begin{equation}\label{eq:grid-map}
 \ell_r^s:=s+\eta\left\lfloor\frac{r-s}{\eta}\right\rfloor,
\end{equation}
so that \(\ell_r^s=t_i\) on \([t_i,t_{i+1})\). We then introduce the following standard continuous-time interpolation of the EM scheme,
\begin{equation}\label{eq:em-interpolation}
 \bar Y_t^{s,x}=x+
 \int_s^t b\bigl(\ell_r^s,\bar Y_{\ell_r^s}^{s,x}\bigr)\,\mathrm dr
 +\int_s^t\sigma\bigl(\ell_r^s,
          \bar Y_{\ell_r^s}^{s,x}\bigr)\,\mathrm dW_r,
 \qquad t\geq s.
\end{equation}
Consequently, \(\bar Y_{t_i}^{s,x}=Y_i^{s,x}\) for every \(i\in\mathbb N_0\).

\begin{lemma}
\label{lem:em-moments}
For every \(m>0\), there exist \(\eta_0\in(0,1]\) and \(C>0\), independent of \(\eta\) and \(x\), such that for every step size \(\eta\in(0,\eta_0]\) and every \(x\in\mathbb{R}^d\),
\begin{align}
 \sup_{s\geq0}\sup_{i\geq0}
 \mathbb{E} V_m(Y_i^{s,x})
 +\sup_{s\geq0}\sup_{t\geq s}
 \mathbb{E} V_m(\bar{Y}_t^{s,x})
 &\leq C V_m(x), \label{eq:em-moment}\\
 \sup_{s\geq0}\sup_{i\geq0}
 \sup_{t\in[t_i,t_{i+1}]}
 \mathbb{E}|\bar{Y}_t^{s,x}-Y_i^{s,x}|^m&\leq C V_m(x)\eta^{m/2}. \label{eq:em-increment}
\end{align}
\end{lemma}

\begin{proof}
Here we only consider the case \(m\geq4\), while the case \(0<m<4\) follows from Jensen's inequality.

For \(m\geq 4\), using \eqref{eq:weight-derivatives}, under assumptions \hyperref[HG]{\((\mathbf{H}^{\sigma}_{\gamma})\)} and \hyperref[HD]{\((\mathbf{H}^{b}_{\mathrm{dis}})\)}, it follows from the Taylor expansion that, for any \(\eta\in(0,\eta_{0}]\), there exist constants \(\tilde{\kappa}_{1},\tilde{\kappa}_{2}>0\), depending on \(\kappa_{0},\kappa_{1},\kappa_{2},\kappa_{3},m\), such that
\begin{align*}
\mathbb{E}[V_{m}(Y_{i+1}^{s,x})]\leq (1-\tilde{\kappa}_{1}\eta)\mathbb{E}[V_{m}(Y_{i}^{s,x})]+\tilde{\kappa}_{2}\eta.
\end{align*}
Then, by induction, we obtain
\begin{align*}
\mathbb{E}[V_{m}(Y_{i+1}^{s,x})]\leq& (1-\tilde{\kappa}_{1}\eta)^{i+1}\mathbb{E}[V_{m}(x)]+\tilde{\kappa}_{2}\eta\sum_{j=0}^{i}(1-\tilde{\kappa}_{1}\eta)^{j}
\leq\mathbb{E}[V_{m}(x)]+\frac{\tilde{\kappa}_{2}}{\tilde{\kappa}_{1}},
\end{align*}
which implies
\begin{align}\label{dismom}
\sup_{s\geq0}\sup_{i\geq0}
 \mathbb{E} V_m(Y_i^{s,x})\leq CV_{m}(x).
\end{align}
Moreover, for any \(t\geq s\), there exists an integer \(i\geq0\) such that \(t\in[t_i,t_{i+1})\). Thus, one can derive from \eqref{eq:em-interpolation}, \hyperref[HG]{\((\mathbf{H}^\sigma_{\gamma})\)} and \hyperref[HD]{\((\mathbf{H}^{b}_{\mathrm{dis}})\)} that
\begin{align*}
\mathbb{E}[V_{m}(\bar{Y}_{t}^{s,x})]=& \mathbb{E}\left[V_{m}\left(Y_{i}^{s,x}+(t-t_i)b(t_i,Y_{i}^{s,x})+\sigma(t_i,Y_{i}^{s,x})(W_{t}-W_{t_i})\right)\right]\\
\leq&3^{m}\mathbb{E}\left[V_{m}\left(Y_{i}^{s,x}\right)+\eta^{m}V_{m}(b(t_i,Y_{i}^{s,x}))+V_{m}(\sigma(t_i,Y_{i}^{s,x})(W_{t}-W_{t_i}))\right]\\
\leq&C\mathbb{E}\left[V_{m}(Y_{i}^{s,x})+1\right],
\end{align*}
then by \eqref{dismom}, we have
\begin{align*}
\sup_{s\geq0}\sup_{t\geq s}
 \mathbb{E} V_m(\bar{Y}_t^{s,x})\leq CV_{m}(x).
\end{align*}
For inequality \eqref{eq:em-increment}, recalling \eqref{eq:em-interpolation}, one can derive from \hyperref[HG]{\((\mathbf{H}^\sigma_{\gamma})\)} and \hyperref[HB]{\((\mathbf{H}^b_{\gamma})\)} that
\begin{align*}
\mathbb{E}|\bar{Y}_{t}^{s,x}-Y_{i}^{s,x}|^{m}=&\mathbb{E}\left|(t-t_i)b(t_i,Y_{i}^{s,x})+\sigma(t_i,Y_{i}^{s,x})(W_t-W_{t_i})\right|^{m}\\
\leq&C\left[(t-t_i)^m\mathbb{E}|b(t_i,Y_{i}^{s,x})|^m+(t-t_i)^{\frac{m}{2}}\mathbb{E}\|\sigma(t_i,Y_{i}^{s,x})\|^m\right]\\
\leq&C\eta^{\frac{m}{2}}(1+\mathbb{E}|Y_{i}^{s,x}|^m)\leq C(1+|x|^{m})\eta^{\frac{m}{2}}.
\end{align*}
The proof is complete.
\end{proof}

Let $\phi\in L^\infty_{{per,\tau}}
(H_p^\alpha(\mathbb R^d))$
with $\alpha\in(0,1]$ and $p>0$. For any $M\geq1$, $s\ge0$ and $x\in\mathbb{R}^d$, define
\begin{align*}
\bar{\pi}_{M}^{s,x}(\phi):=\frac{1}{M\eta}\int_{s}^{s+M\eta}\phi(r,\bar{Y}^{s,x}_{r})dr=\frac{1}{M\eta}\sum_{i=0}^{M-1}\int_{t_i}^{t_{i+1}}\phi(r,\bar{Y}_{r}^{s,x})\,dr.
\end{align*}
We first establish the following convergence result for $\bar{\pi}_{M}^{s,x}(\phi)$.

\begin{lemma}\label{dislem}
Assume that \assumptionlink{H}{\((\mathbf H)\)} holds, and let
\(\phi\in L^\infty_{{per,\tau}}(H_p^\alpha(\mathbb R^d))\) with
\(\alpha\in(0,1]\) and \(p>0\). Let \(M\eta\geq 1\).
Then, for every \(m\geq 1\), there exist an \(\eta_0>0\)
and a constant \(C>0\), independent of \(s\), \(x\), \(M\)
and \(\eta\), such that for every \(\eta\in(0,\eta_0]\),
\begin{align}\label{eq:discrete-lln-rate-mid}
\sup_{s\geq0}
\mathbb{E}
\left|\bar\pi_M^{s,x}(\phi)-\mu^*(\phi)\right|^m
\leq C V_{m(p+1)}(x)
\left[(M\eta)^{-\frac{m}{2}}
+\eta^{\frac{m\beta}{2}}
+\eta^{\frac{m\gamma}{2}}\right].
\end{align}
\end{lemma}

\begin{proof}
Here we only consider the case \(m>2\); the case \(1\leq m\leq2\)
then follows from the H\"{o}lder inequality.
The proof proceeds in three steps: we first represent
$\bar\pi_{M}^{s,x}(\phi)
-\frac{1}{M\eta}\int_{s}^{t_M}\mu_{t}(\phi(t,\cdot))\,dt$
as a sum of three terms via It\^{o}'s formula,
and then estimate each term separately.

According to Proposition \ref{Regu2}, for $t\in[t_i,t_{i+1})$,
applying It\^{o}'s formula to $\Phi(t,\bar{Y}^{s,x}_{t})$ yields
\begin{align*}
\Phi(t,\bar{Y}^{s,x}_{t})
={}&\Phi(t_i,\bar{Y}^{s,x}_{t_i})
+\int^{t}_{t_i}\Big[\partial_r\Phi(r,\bar{Y}^{s,x}_r)
+\langle D\Phi(r,\bar{Y}_{r}^{s,x}),
b(t_i,\bar{Y}^{s,x}_{t_i})\rangle\Big]\,dr\\
&+\frac{1}{2}\int^{t}_{t_i}
\langle D^{2}\Phi(r,\bar{Y}_{r}^{s,x}),
(\sigma\sigma^{*})(t_i,\bar{Y}^{s,x}_{t_i})
\rangle_{{\rm HS}}\,dr
+\hat{M}_{t_i,t}^{s,x},
\end{align*}
where
\begin{align*}
\hat{M}_{t_i,t}^{s,x}
:=\int_{t_i}^{t}\langle D\Phi(r,\bar{Y}^{s,x}_r),\sigma(t_i,\bar{Y}^{s,x}_{t_i})\,dW_{r}\rangle.
\end{align*}
Taking $t=t_{i+1}$ and rearranging, we obtain
\begin{align*}
\Phi(t_{i+1},\bar{Y}^{s,x}_{t_{i+1}})
-\Phi(t_i,\bar{Y}^{s,x}_{t_i})
=\int_{t_i}^{t_{i+1}}
\left[\partial_t\Phi(t,\bar{Y}^{s,x}_t)
+\mathcal{A}_{t}\Phi(t,\bar{Y}_{t}^{s,x})\right]dt
+\mathcal{H}_{\eta,i}+\mathcal{R}_{\eta,i},
\end{align*}
where
\begin{align*}
\mathcal{H}_{\eta,i}
=\int_{t_i}^{t_{i+1}}\langle D\Phi(t,\bar{Y}^{s,x}_t),\sigma(t,\bar{Y}^{s,x}_{t})\,dW_{t}\rangle,
\end{align*}
and
\begin{align*}
\mathcal{R}_{\eta,i}
={}&\int^{t_{i+1}}_{t_i}
\langle D\Phi(t,\bar{Y}_{t}^{s,x}),
b(t_i,\bar{Y}^{s,x}_{t_i})
-b(t,\bar{Y}_{t}^{s,x})\rangle\,dt\\
&+\frac{1}{2}\int^{t_{i+1}}_{t_i}
\langle D^{2}\Phi(t,\bar{Y}_{t}^{s,x}),
(\sigma\sigma^{*})(t_i,\bar{Y}^{s,x}_{t_i})
-(\sigma\sigma^{*})(t,\bar{Y}^{s,x}_{t})
\rangle_{{\rm HS}}\,dt\\
&+\int_{t_i}^{t_{i+1}}\langle D\Phi(t,\bar{Y}^{s,x}_t),(\sigma(t_i,\bar{Y}^{s,x}_{t_i})
-\sigma(t,\bar{Y}^{s,x}_{t}))\,dW_{t}\rangle.
\end{align*}
Combining this with \eqref{2MTimePE}, we get
\begin{align}\label{disrep}
&\bar{\pi}_{M}^{s,x}(\phi)
-\frac{1}{M\eta}\int_{s}^{t_M}
\mu_{t}(\phi(t,\cdot))\,dt\nonumber\\
={}&\frac{1}{M\eta}\sum_{i=0}^{M-1}
\int_{t_i}^{t_{i+1}}
\left[\phi(t,\bar{Y}_{t}^{s,x})
-\mu_{t}(\phi(t,\cdot))\right]dt\nonumber\\
={}&\frac{1}{M\eta}\sum_{i=0}^{M-1}
\left\{-\left(
\Phi(t_{i+1},\bar{Y}^{s,x}_{t_{i+1}})
-\Phi(t_i,\bar{Y}^{s,x}_{t_i})
\right)+\mathcal{H}_{\eta,i}
+\mathcal{R}_{\eta,i}\right\}\nonumber\\
={}&\frac{\Phi(s,x)-\Phi(t_M,\bar{Y}_{t_M}^{s,x})}{M\eta}
+\frac{1}{M\eta}\sum_{i=0}^{M-1}\mathcal{H}_{\eta,i}
+\frac{1}{M\eta}\sum_{i=0}^{M-1}\mathcal{R}_{\eta,i}.
\end{align}
We now estimate the three terms on the right-hand side
of \eqref{disrep} separately.

\medskip
\noindent\textbf{First term.} By \eqref{dismom},
\begin{align}\label{dis3}
\mathbb{E}\left|
\frac{\Phi(s,x)-\Phi(t_M,\bar{Y}_{t_M}^{s,x})}{M\eta}
\right|^{m}
\leq C(1+|x|^{mp})(M\eta)^{-m}.
\end{align}

\medskip
\noindent\textbf{Second term.}
By the BDG inequality
and \eqref{eq:em-moment},
\begin{align}\label{dis2}
\mathbb{E}\left|
\frac{1}{M\eta}\sum_{i=0}^{M-1}\mathcal{H}_{\eta,i}
\right|^{m}
=&\mathbb{E}\left|
\frac{1}{M\eta}\int_{s}^{t_M}
\langle D\Phi(t,\bar{Y}^{s,x}_t),\sigma(t,\bar{Y}^{s,x}_{t})\,dW_{t}\rangle
\right|^{m}\nonumber\\
\leq&C(M\eta)^{-m}
\mathbb{E}\left|
\int_{s}^{t_M}
\|\sigma^{\ast}(t,\bar{Y}^{s,x}_{t})
D\Phi(t,\bar{Y}^{s,x}_t)\|^2\,dt
\right|^{\frac{m}{2}}\nonumber\\
\leq&C(M\eta)^{-m}(M\eta)^{\frac{m-2}{2}}
\int_{s}^{t_M}
\mathbb{E}\left(1+|\bar{Y}_{t}^{s,x}|^{mp}\right)dt
\nonumber\\
\leq&C(1+|x|^{mp})(M\eta)^{-\frac{m}{2}}.
\end{align}

\medskip
\noindent\textbf{Third term.} We decompose
\begin{align*}
\mathbb{E}\left|
\sum_{i=0}^{M-1}\mathcal{R}_{\eta,i}
\right|^{m}
\leq{}&
3^{m}\mathbb{E}\left|
\sum_{i=0}^{M-1}\int^{t_{i+1}}_{t_i}
\langle D\Phi(t,\bar{Y}_{t}^{s,x}),
b(t_i,\bar{Y}^{s,x}_{t_i})
-b(t,\bar{Y}_{t}^{s,x})\rangle\,dt
\right|^{m}\\
&+3^{m}\mathbb{E}\left|
\frac{1}{2}\sum_{i=0}^{M-1}\int^{t_{i+1}}_{t_i}
\langle D^{2}\Phi(t,\bar{Y}_{t}^{s,x}),
(\sigma\sigma^{*})(t_i,\bar{Y}^{s,x}_{t_i})
-(\sigma\sigma^{*})(t,\bar{Y}^{s,x}_{t})
\rangle_{{\rm HS}}\,dt
\right|^{m}\\
&+3^{m}\mathbb{E}\left|
\sum_{i=0}^{M-1}\int_{t_i}^{t_{i+1}}
\langle D\Phi(t,\bar{Y}^{s,x}_t),(\sigma(t_i,\bar{Y}^{s,x}_{t_i})
-\sigma(t,\bar{Y}^{s,x}_{t}))\,dW_{t}\rangle
\right|^{m}.
\end{align*}

For the drift term, by Proposition \ref{Regu2},
\hyperref[HB]{$(\mathbf{H}^b_{\gamma})$}
and \hyperref[bshHG]{$(\mathbf{H}^{b,\sigma}_{\beta})$},
together with the H\"older inequality,
\begin{align*}
&\mathbb{E}\left|
\sum_{i=0}^{M-1}\int^{t_{i+1}}_{t_i}
\langle D\Phi(t,\bar{Y}_{t}^{s,x}),
b(t_i,\bar{Y}^{s,x}_{t_i})
-b(t,\bar{Y}_{t}^{s,x})\rangle\,dt
\right|^{m}\\
\leq{}&
M^{m-1}\eta^{m-1}
\sum_{i=0}^{M-1}\int_{t_i}^{t_{i+1}}
\mathbb{E}\left[
|D\Phi(t,\bar{Y}_{t}^{s,x})|^{m}
\left|b(t_i,\bar{Y}^{s,x}_{t_i})
-b(t,\bar{Y}_{t}^{s,x})\right|^{m}
\right]dt\\
\leq{}&
CM^{m-1}\eta^{m-1}
\sum_{i=0}^{M-1}\int_{t_i}^{t_{i+1}}
\mathbb{E}\left[
(1+|\bar{Y}_{t}^{s,x}|^{mp})
\left|b(t_i,\bar{Y}^{s,x}_{t_i})
-b(t,\bar{Y}_{t}^{s,x})\right|^{m}
\right]dt\\
\leq{}&
CM^{m-1}\eta^{m-1}
\sum_{i=0}^{M-1}\int_{t_i}^{t_{i+1}}
\mathbb{E}\Big[
(1+|\bar{Y}_{t}^{s,x}|^{mp})
\Big((1+|\bar{Y}_{t_i}^{s,x}|^{m})
(t-t_i)^{\frac{\beta m}{2}}\\
&\qquad\qquad\qquad\qquad\qquad\qquad
+|\bar{Y}_{t}^{s,x}-\bar{Y}_{t_i}^{s,x}|^{\gamma m}
\vee|\bar{Y}_{t}^{s,x}-\bar{Y}_{t_i}^{s,x}|^{m}
\Big)\Big]\,dt,
\end{align*}
so that \eqref{eq:em-moment}, \eqref{eq:em-increment}
and the H\"older inequality further imply
\begin{align*}
&\mathbb{E}\left|
\sum_{i=0}^{M-1}\int^{t_{i+1}}_{t_i}
\langle D\Phi(t,\bar{Y}_{t}^{s,x}),
b(t_i,\bar{Y}^{s,x}_{t_i})
-b(t,\bar{Y}_{t}^{s,x})\rangle\,dt
\right|^{m}\\
\leq{}&
C(1+|x|^{m(p+1)})M^{m-1}\eta^{m-1}
\sum_{i=0}^{M-1}\int_{t_i}^{t_{i+1}}
\left[(t-t_{i})^{\frac{\beta m}{2}}
+\eta^{\frac{\gamma m}{2}}\right]dt\\
\leq{}&
C(1+|x|^{m(p+1)})(M\eta)^{m}
\left[\eta^{\frac{\beta m}{2}}
+\eta^{\frac{\gamma m}{2}}\right].
\end{align*}

Similarly, for the diffusion-type term one obtains
\begin{align*}
&\mathbb{E}\left|
\frac{1}{2}\sum_{i=0}^{M-1}\int^{t_{i+1}}_{t_i}
\langle D^{2}\Phi(t,\bar{Y}_{t}^{s,x}),
(\sigma\sigma^{*})(t_i,\bar{Y}^{s,x}_{t_i})
-(\sigma\sigma^{*})(t,\bar{Y}^{s,x}_{t})
\rangle_{{\rm HS}}\,dt
\right|^{m}\\
\leq{}&
C(1+|x|^{m(p+1)})(M\eta)^{m}
\left[\eta^{\frac{\beta m}{2}}
+\eta^{\frac{\gamma m}{2}}\right].
\end{align*}

For the stochastic integral term,
recall \eqref{eq:em-interpolation};
by Proposition \ref{Regu2},
\hyperref[bshHG]{$(\mathbf{H}^{b,\sigma}_{\beta})$}
and \hyperref[HG]{$(\mathbf{H}^\sigma_{\gamma})$},
together with the BDG inequality,
\begin{align*}
&\mathbb{E}\left|
\sum_{i=0}^{M-1}\int_{t_i}^{t_{i+1}}
D\Phi(t,\bar{Y}^{s,x}_t)
\cdot(\sigma(t_i,\bar{Y}^{s,x}_{t_i})
-\sigma(t,\bar{Y}^{s,x}_{t}))\,dW_{t}
\right|^{m}\\
={}&
\mathbb{E}\left|
\int_{s}^{t_M}D\Phi(t,\bar{Y}^{s,x}_t)
\cdot(\sigma(\ell_t^s,\bar{Y}^{s,x}_{\ell_t^s})
-\sigma(t,\bar{Y}^{s,x}_{t}))\,dW_{t}
\right|^{m}\\
\leq{}&
C\mathbb{E}\left[
\int_{s}^{t_M}|D\Phi(t,\bar{Y}^{s,x}_t)|^{2}
\|\sigma(\ell_t^s,\bar{Y}^{s,x}_{\ell_t^s})
-\sigma(t,\bar{Y}^{s,x}_{t})\|^{2}\,dt
\right]^{\frac{m}{2}}\\
\leq{}&
C(M\eta)^{\frac{m-2}{2}}
\int_{s}^{t_M}\mathbb{E}\left[
(1+|\bar{Y}^{s,x}_t|^{mp})
\left((t-\ell_t^s)^{\frac{m\beta}{2}}
+|\bar{Y}^{s,x}_{t}
-\bar{Y}^{s,x}_{\ell_t^s}|^{m\gamma}\right)
\right]dt,
\end{align*}
and hence \eqref{eq:em-moment}, \eqref{eq:em-increment}
and the H\"older inequality yield
\begin{align*}
&\mathbb{E}\left|
\sum_{i=0}^{M-1}\int_{t_i}^{t_{i+1}}
D\Phi(t,\bar{Y}^{s,x}_t)
\cdot(\sigma(t_i,\bar{Y}^{s,x}_{t_i})
-\sigma(t,\bar{Y}^{s,x}_{t}))\,dW_{t}
\right|^{m}\\
\leq{}&
C(1+|x|^{m(p+1)})(M\eta)^{\frac{m-2}{2}}
\int_{s}^{t_M}
\left[(t-\ell_t^s)^{\frac{m\beta}{2}}
+(t-\ell_t^s)^{\frac{m\gamma}{2}}\right]dt\\
\leq{}&
C(1+|x|^{m(p+1)})(M\eta)^{\frac{m}{2}}
\left[\eta^{\frac{\beta m}{2}}
+\eta^{\frac{\gamma m}{2}}\right].
\end{align*}
Consequently, using the assumption $M\eta\geq1$,
we conclude that
\begin{align}\label{dis1}
\frac{1}{(M\eta)^{m}}
\mathbb{E}\left|
\sum_{i=0}^{M-1}\mathcal{R}_{\eta,i}
\right|^{m}
\leq C(1+|x|^{m(p+1)})
\left(\eta^{\frac{\beta m}{2}}
+\eta^{\frac{\gamma m}{2}}\right).
\end{align}

\medskip
\noindent\textbf{Conclusion.}
Combining \eqref{dis3}, \eqref{dis2} and \eqref{dis1}
with \eqref{disrep}, we obtain
\begin{align*}
\mathbb{E}\left|
\bar{\pi}_{M}^{s,x}(\phi)
-\frac{1}{M\eta}\int_{s}^{t_M}
\mu_{t}(\phi(t,\cdot))\,dt
\right|^{m}
\leq
C V_{m(p+1)}(x)
\left[(M\eta)^{-\frac{m}{2}}
+\eta^{\frac{\beta m}{2}}
+\eta^{\frac{\gamma m}{2}}\right],
\end{align*}
and the desired estimate then follows from
\eqref{M1-2} with $T=M\eta$.
\end{proof}

\begin{proof}[Proof of Theorem~\ref{disthm:WLLN}]
\emph{Part (i).}
Set $M=\lfloor\eta^{-1-\theta}\rfloor$. For any $m\geq1$, by the elementary inequality $|a+b|^m\le 2^{m-1}(|a|^m+|b|^m)$,
\begin{align*}
\mathbb{E}\left|\hat\pi_{\eta,\theta}^{s,x}(\phi)-\mu^{*}(\phi)\right|^m
\leq{}2^{m-1}\mathbb{E}\left|\hat\pi_{\eta,\theta}^{s,x}(\phi)-\bar{\pi}_{M}^{s,x}(\phi)\right|^{m}+2^{m-1}\mathbb{E}\left|\bar{\pi}_{M}^{s,x}(\phi)-\mu^{*}(\phi)\right|^{m}.
\end{align*}
By the weighted spatial H\"older--Lipschitz condition and \hyperref[test]{$(\mathbf{H}^{\phi}_{\vartheta})$}, we have
\begin{align*}
&\mathbb{E}\left|\hat\pi_{\eta,\theta}^{s,x}(\phi)-\bar{\pi}_{M}^{s,x}(\phi)\right|^{m}\\
={}&(M\eta)^{-m}\mathbb{E}\left|\sum_{i=0}^{M-1}\int_{t_i}^{t_{i+1}}\big(\phi(t,\bar{Y}_{t}^{s,x})-\phi(t_i,Y_{i}^{s,x})\big)\,dt\right|^{m}\\
\leq{}&\frac{C}{M\eta}\sum_{i=0}^{M-1}\int_{t_i}^{t_{i+1}}\mathbb{E}\left|\phi(t,\bar{Y}_{t}^{s,x})-\phi(t_i,Y_{i}^{s,x})\right|^{m}dt\\
\leq{}&\frac{C}{M\eta}\sum_{i=0}^{M-1}\int_{t_i}^{t_{i+1}}\mathbb{E}\Big[(1+|Y_{i}^{s,x}|^{mp}+|\bar{Y}_{t}^{s,x}|^{mp})\big((t-t_i)^{\frac{\vartheta m}{2}}+|\bar{Y}_{t}^{s,x}-Y_{i}^{s,x}|^{\alpha m}\big)\Big]dt.
\end{align*}
By the Cauchy--Schwarz inequality, \eqref{eq:em-moment} and
\eqref{eq:em-increment}, for $t\in[t_i,t_{i+1}]$ we obtain
\begin{align*}
&\mathbb E\Big[(1+|Y_i^{s,x}|^{mp}+|\bar Y_t^{s,x}|^{mp})
|\bar Y_t^{s,x}-Y_i^{s,x}|^{\alpha m}\Big]\\
&\leq
\left(\mathbb E(1+|Y_i^{s,x}|^{mp}+|\bar Y_t^{s,x}|^{mp})^2\right)^{1/2}
\left(\mathbb E|\bar Y_t^{s,x}-Y_i^{s,x}|^{2\alpha m}\right)^{1/2}\\
&\leq C V_{mp}(x)V_{m\alpha}(x)\eta^{\frac{\alpha m}{2}}
=C V_{m(p+\alpha)}(x)\eta^{\frac{\alpha m}{2}}.
\end{align*}
Moreover, \eqref{eq:em-moment} gives
\[
\mathbb E(1+|Y_i^{s,x}|^{mp}+|\bar Y_t^{s,x}|^{mp})
\leq C V_{mp}(x).
\]
Consequently,
\begin{align}\label{dis4}
\mathbb{E}\left|\hat\pi_{\eta,\theta}^{s,x}(\phi)
-\bar\pi_{M}^{s,x}(\phi)\right|^{m}
&\leq C V_{mp}(x)\eta^{\frac{\vartheta m}{2}}
+C V_{m(p+\alpha)}(x)\eta^{\frac{\alpha m}{2}}\nonumber\\
&\leq C V_{m(p+\alpha)}(x)
\left[\eta^{\frac{\vartheta m}{2}}+\eta^{\frac{\alpha m}{2}}\right].
\end{align}
In addition, by Lemma~\ref{dislem},
\begin{align*}
\mathbb{E}\left|\bar\pi_{M}^{s,x}(\phi)-\mu^{*}(\phi)\right|^{m}
\leq C V_{m(p+1)}(x)
\left[(M\eta)^{-\frac{m}{2}}+\eta^{\frac{\beta m}{2}}
+\eta^{\frac{\gamma m}{2}}\right].
\end{align*}
Since $0<\alpha\leq1$, we have
$V_{m(p+\alpha)}(x)\leq V_{m(p+1)}(x)$.
Substituting the two estimates into the initial decomposition and
using $M\eta\asymp\eta^{-\theta}$ and \eqref{eq:delta0}, we conclude that
\begin{align*}
\sup_{s\geq0}\mathbb E
\left|\hat\pi_{\eta,\theta}^{s,x}(\phi)-\mu^*(\phi)\right|^m
\leq C V_{m(p+1)}(x)\eta^{\frac{m(\theta\wedge\delta_0)}{2}},
\end{align*}
which proves Part (i).

\medskip
\noindent
\emph{Part (ii).}
Fix $s\geq 0$, $x\in\mathbb R^d$ and $0<\varepsilon<(\theta\wedge\delta_0)/2$. Choose $m>1$ sufficiently large so that
\begin{equation*}
m\left(\frac{\theta\wedge\delta_0}{2}-\varepsilon\right)>1.
\end{equation*}
By Part (i) and the identity $V_{m(p+1)}(x)=V_{p+1}(x)^m$,
there exist $\eta_0>0$ and $C>0$ such that, for every
$\eta\in(0,\eta_0]$,
\begin{equation*}
\mathbb E\left|\hat\pi_{\eta,\theta}^{s,x}(\phi)-\mu^*(\phi)\right|^m
\leq C V_{p+1}(x)^m\eta^{m(\theta\wedge\delta_0)/2}.
\end{equation*}
Set $K_0=\max\left\{1,\left\lceil\frac{\tau}{\eta_0}\right\rceil\right\}$. Then for every integer $K\geq K_0$, taking $\eta=\tau/K\in(0,\eta_0]$ yields
\begin{equation*}
\mathbb E\left|\hat\pi_{\tau/K,\theta}^{s,x}(\phi)-\mu^*(\phi)\right|^m
\leq C V_{p+1}(x)^m\left(\frac{\tau}{K}\right)^{m(\theta\wedge\delta_0)/2}.
\end{equation*}
Consequently,
\begin{align*}
\sum_{K=K_0}^{\infty}
\frac{\mathbb E\left|\hat\pi_{\tau/K,\theta}^{s,x}(\phi)-\mu^*(\phi)\right|^m}{V_{p+1}(x)^m(\tau/K)^{m\varepsilon}}\leq
C\tau^{m\left(\frac{\theta\wedge\delta_0}{2}-\varepsilon\right)}
\sum_{K=K_0}^{\infty}
\frac{1}{K^{m\left(\frac{\theta\wedge\delta_0}{2}-\varepsilon\right)}}
<\infty,
\end{align*}
where the finiteness follows from $m\big((\theta\wedge\delta_0)/2-\varepsilon\big)>1$.

Define
\begin{equation*}
R_{\phi,\varepsilon,\theta}^{s,x}
:=\left(
\sum_{K=K_0}^{\infty}
\frac{\left|\hat\pi_{\tau/K,\theta}^{s,x}(\phi)-\mu^*(\phi)\right|^m}{V_{p+1}(x)^m(\tau/K)^{m\varepsilon}}
\right)^{1/m},
\end{equation*}
which is non-negative and measurable. Hence by Tonelli's theorem,
\begin{align*}
\mathbb E\left[\left(R_{\phi,\varepsilon,\theta}^{s,x}\right)^m\right]
=\sum_{K=K_0}^{\infty}
\frac{\mathbb E\left|\hat\pi_{\tau/K,\theta}^{s,x}(\phi)-\mu^*(\phi)\right|^m}{V_{p+1}(x)^m(\tau/K)^{m\varepsilon}}
\leq C\tau^{m\left(\frac{\theta\wedge\delta_0}{2}-\varepsilon\right)}
\sum_{K=K_0}^{\infty}
\frac{1}{K^{m\left(\frac{\theta\wedge\delta_0}{2}-\varepsilon\right)}}
<\infty,
\end{align*}
we have $R_{\phi,\varepsilon,\theta}^{s,x}<\infty$ almost surely. Moreover, by H\"older's inequality,
\begin{equation*}
\mathbb E R_{\phi,\varepsilon,\theta}^{s,x}
\leq
\left(\mathbb E\left[\left(R_{\phi,\varepsilon,\theta}^{s,x}\right)^m\right]\right)^{1/m}<\infty.
\end{equation*}
Therefore, for fixed $s,x,\phi$, there exist $\Omega_1\subset\Omega$ with $\mathbb P(\Omega_1)=1$ and a constant $C>0$ such that, for every $\omega\in\Omega_1$, $R_{\phi,\varepsilon,\theta}^{s,x}<\infty$ and, for every $K\geq K_0$,
\begin{align*}
\frac{\left|\hat\pi_{\tau/K,\theta}^{s,x}(\phi)-\mu^*(\phi)\right|^m}{V_{p+1}(x)^m(\tau/K)^{m\varepsilon}}
\leq\sum_{j=K_0}^{\infty}
\frac{\left|\hat\pi_{\tau/j,\theta}^{s,x}(\phi)-\mu^*(\phi)\right|^m}{V_{p+1}(x)^m(\tau/j)^{m\varepsilon}}
=\left(R_{\phi,\varepsilon,\theta}^{s,x}\right)^m.
\end{align*}
Taking the $m$-th root and recalling that $K=\tau/\eta$ for period-compatible step sizes, we obtain
\begin{equation*}
\left|\hat\pi_{\eta,\theta}^{s,x}(\phi)-\mu^*(\phi)\right|
\leq R_{\phi,\varepsilon,\theta}^{s,x}V_{p+1}(x)\eta^\varepsilon,
\qquad\mathbb P\text{-a.s.},
\end{equation*}
simultaneously for all $\eta\in(0,\eta_0]$. This completes the proof.
\end{proof}

\begin{proof}[Proof of Theorem~\ref{discrete thm}]
For simplicity, we denote $M=M_{\eta,\theta}$, so that
$T_{\eta,\theta}=M\eta\asymp\eta^{-\theta}$.
Set $p_*:=p+1$. Recall that
\[
D_{s,M\eta}
=\int_s^{t_M}\mu_t(\phi(t,\cdot))\,\dif t
-M\eta\mu^*(\phi).
\]
Then, by \eqref{disrep}, we have
\begin{align}
&\sqrt{T_{\eta,\theta}}
\left(\hat\pi_{\eta,\theta}^{s,x}(\phi)
-\mu^{*}(\phi)\right)\nonumber\\
=&\frac{1}{\sqrt{M\eta}}
\bigg[\sum_{i=0}^{M-1}\mathcal{H}_{\eta,i}
+M\eta(\hat\pi_{\eta,\theta}^{s,x}(\phi)
-\bar{\pi}_{M}^{s,x}(\phi))
+\Phi(s,x)-\Phi(t_M,\bar{Y}_{t_M}^{s,x})
+\sum_{i=0}^{M-1}\mathcal{R}_{\eta,i}
+D_{s,M\eta}\bigg].
\label{disM3-1}
\end{align}

Now we use the same argument as in the proof of
Theorem \ref{thm:CLT}. If $\sigma_\phi^2>0$,
as a consequence of the decomposition \eqref{disM3-1},
we obtain the following bound for any \(q>0\):
\begin{align*}
&\sup_{z\in\mathbb{R}}
\left|\mathbb{P}\left(
\sqrt{M\eta}
\left(\hat\pi_{\eta,\theta}^{s,x}(\phi)
-\mu^{*}(\phi)\right)\leq z\right)
-\mathbb{P}(\sigma_{\phi}Z\leq z)\right|\\
\leq&
\sup_{z\in\mathbb{R}}
\left|\mathbb{P}\left(
\frac{1}{\sqrt{M\eta}}
\sum_{i=0}^{M-1}\mathcal{H}_{\eta,i}\leq z\right)
-\mathbb{P}(\sigma_{\phi}Z\leq z)\right|\\
&+\mathbb{P}\bigg(
\frac{1}{\sqrt{M\eta}}
\bigg|M\eta(\hat\pi_{\eta,\theta}^{s,x}(\phi)
-\bar{\pi}_{M}^{s,x}(\phi))
+\Phi(s,x)-\Phi(t_M,\bar{Y}_{t_M}^{s,x})+\sum_{i=0}^{M-1}\mathcal{R}_{\eta,i}
+D_{s,M\eta}\bigg|>q\bigg)
+c_{\sigma_{\phi}}q.
\end{align*}

Consequently, to establish the desired result
\eqref{disrate} for the case $\sigma_\phi^2>0$,
it suffices to show that for any \(\nu\in(0,1/4)\),
there exists a constant \(C_\nu>0\) satisfying
\begin{equation}
\begin{aligned}
&\mathbb{P}\bigg(
\frac{1}{\sqrt{M\eta}}
\bigg|M\eta(\hat\pi_{\eta,\theta}^{s,x}(\phi)
-\bar{\pi}_{M}^{s,x}(\phi))
+\Phi(s,x)-\Phi(t_M,\bar{Y}_{t_M}^{s,x})+\sum_{i=0}^{M-1}\mathcal{R}_{\eta,i}
+D_{s,M\eta}\bigg|>q\bigg)\\
\leq& C_\nu V_{p_*}(x)q
\end{aligned}
\end{equation}
with
$q=\eta^{\frac{(\delta_{0}-\theta)\wedge\theta}{4}}$
and
\begin{equation}\label{dislarge0}
\begin{aligned}
\sup_{z\in\mathbb{R}}
\left|\mathbb{P}\left(
\frac{1}{\sqrt{M\eta}}
\sum_{i=0}^{M-1}\mathcal{H}_{\eta,i}\leq z\right)
-\mathbb{P}(\sigma_{\phi}Z\leq z)\right|
\leq
C_\nu V_{p+\frac12}(x)
\eta^{\nu(\theta\wedge\beta\wedge\gamma)}.
\end{aligned}
\end{equation}

For the first inequality, by \eqref{dis3}, \eqref{dis1},
H\"older's inequality, \eqref{dis4} with $m=1$,
and \eqref{M1-2}, we obtain
\begin{align*}
&\EE\bigg[
\frac{1}{\sqrt{M\eta}}
\bigg|M\eta(\hat\pi_{\eta,\theta}^{s,x}(\phi)
-\bar{\pi}_{M}^{s,x}(\phi))
+\Phi(s,x)-\Phi(t_M,\bar{Y}_{t_M}^{s,x})+\sum_{i=0}^{M-1}\mathcal{R}_{\eta,i}
+D_{s,M\eta}\bigg|\bigg]\\
\lesssim&
V_{p+\alpha}(x)\sqrt{M\eta}
\left(\eta^{\frac{\vartheta}{2}}
+\eta^{\frac{\alpha}{2}}\right)
+V_p(x)(M\eta)^{-\frac12}+V_{p+1}(x)\sqrt{M\eta}
\left(\eta^{\frac{\beta}{2}}
+\eta^{\frac{\gamma}{2}}\right)
+(M\eta)^{-\frac12}\\
\lesssim&
V_{p_*}(x)
\left[\sqrt{M\eta}\eta^{\frac{\delta_0}{2}}
+(M\eta)^{-\frac12}\right]
\lesssim
V_{p_*}(x)
\left[\eta^{\frac{\delta_0-\theta}{2}}
+\eta^{\frac{\theta}{2}}\right]
\lesssim
V_{p_*}(x)
\eta^{\frac{(\delta_0-\theta)\wedge\theta}{2}}.
\end{align*}
Consequently, by Markov's inequality, we have
\begin{align*}
&\mathbb{P}\bigg(
\frac{1}{\sqrt{M\eta}}
\bigg|M\eta(\hat\pi_{\eta,\theta}^{s,x}(\phi)
-\bar{\pi}_{M}^{s,x}(\phi))
+\Phi(s,x)-\Phi(t_M,\bar{Y}_{t_M}^{s,x})+\sum_{i=0}^{M-1}\mathcal{R}_{\eta,i}
+D_{s,M\eta}\bigg|>q\bigg)\\
\leq&
q^{-1}\EE\bigg[
\frac{1}{\sqrt{M\eta}}
\bigg|M\eta(\hat\pi_{\eta,\theta}^{s,x}(\phi)
-\bar{\pi}_{M}^{s,x}(\phi))
+\Phi(s,x)-\Phi(t_M,\bar{Y}_{t_M}^{s,x})+\sum_{i=0}^{M-1}\mathcal{R}_{\eta,i}
+D_{s,M\eta}\bigg|\bigg]\\
\lesssim&
V_{p_*}(x)q^{-1}
\eta^{\frac{(\delta_0-\theta)\wedge\theta}{2}}
=
V_{p_*}(x)
\eta^{\frac{(\delta_0-\theta)\wedge\theta}{4}}.
\end{align*}

For the second inequality, recall
\eqref{eq:em-interpolation}. We have
\[
\bar M_{s,t_M}
:=\sum_{i=0}^{M-1}\mathcal{H}_{\eta,i}
=\int_s^{t_M}D\Phi(t,\bar{Y}^{s,x}_t)
\cdot\sigma(t,\bar{Y}^{s,x}_t)\,\dif W_t,
\]
where $\bar M$ is a continuous square-integrable martingale,
and the quadratic variation of \(\bar M\) is
\begin{equation}\label{diseq:continuous-bracket}
\langle\bar M\rangle_{s,t_M}
=\int_s^{t_M}Q_\phi(t,\bar{Y}^{s,x}_t)\,\dif t.
\end{equation}
Notice that $Q_\phi\in L^\infty_{{per,\tau}}
(H_{2p}^{\gamma}(\mathbb R^d)),$ by Lemma~\ref{dislem}, for every $r>1$,
\begin{equation}\label{eq:discrete-rate-bracket}
\begin{aligned}
\sup_{s\geq0}\mathbb E\left|
\frac{\langle\bar M\rangle_{s,t_M}}{M\eta}
-\sigma_\phi^2
\right|^r
\leq C V_{r(2p+1)}(x)
\left[(M\eta)^{-\frac{r}{2}}
+\eta^{\frac{\beta r}{2}}
+\eta^{\frac{\gamma r}{2}}\right]
\leq C V_{r(2p+1)}(x)
\eta^{\frac{r(\theta\wedge\beta\wedge\gamma)}{2}}.
\end{aligned}
\end{equation}
If $\sigma_\phi^2>0$, set
\begin{align*}
\bar L_u^{M\eta}
:=\frac{\bar M_{s,s+uM\eta}}
{\sigma_\phi\sqrt{M\eta}},
\quad 0\leq u\leq1.
\end{align*}
Then $\bar L^{M\eta}$ is a continuous square-integrable
martingale and $\bar L_0^{M\eta}=0$.
Therefore, by Lemma \ref{continu-martingale}
and \eqref{eq:discrete-rate-bracket},
\begin{align*}
\sup_{z\in\mathbb{R}}\left|
\mathbb{P}\left(
\frac{\bar M_{s,t_M}}{\sqrt{M\eta}}\leq z
\right)
-\mathbb{P}(\sigma_\phi Z\leq z)
\right|
&=\sup_{z\in\mathbb{R}}\left|
\mathbb{P}\left(
\frac{\bar M_{s,t_M}}
{\sigma_\phi\sqrt{M\eta}}\leq z
\right)
-\mathbb{P}(Z\leq z)
\right|\\
&\leq C_r\left(\mathbb E
\left|\langle\bar L^{M\eta}\rangle_1-1\right|^r
\right)^{\frac{1}{2r+1}}\\
&\leq C V_{\frac{r(2p+1)}{2r+1}}(x)
\eta^{\frac{r(\theta\wedge\beta\wedge\gamma)}{4r+2}}\\
&\leq C V_{p+\frac12}(x)
\eta^{\frac{r(\theta\wedge\beta\wedge\gamma)}{4r+2}}.
\end{align*}
Hence, given $\nu\in(0,\frac14)$, choose
$r>\max\{1,\frac{2\nu}{1-4\nu}\}$.
Then $\frac{r}{4r+2}>\nu$, which proves
\eqref{dislarge0} for the case $\sigma_\phi^2>0$.

Combining the above estimates and using
$p_*\geq p+\frac12$, we obtain
\begin{align*}
\sup_{s\geq0}\sup_{z\in\mathbb{R}}
\left|\mathbb P\left(
\sqrt{M\eta}
\left(\hat\pi_{\eta,\theta}^{s,x}(\phi)
-\mu^*(\phi)\right)\leq z\right)
-\mathbb P(\sigma_\phi Z\leq z)\right|
&\lesssim_\nu
V_{p_*}(x)
\left[
\eta^{\frac{(\delta_0-\theta)\wedge\theta}{4}}
+\eta^{\nu(\theta\wedge\beta\wedge\gamma)}
\right]\\
&\lesssim_\nu
V_{p_*}(x)
\left[
\eta^{\frac{\delta_0-\theta}{4}}
+\eta^{\nu(\theta\wedge\beta\wedge\gamma)}
\right],
\end{align*}
where the last inequality follows from
$0<\theta<\delta_0\leq\beta\wedge\gamma$
and $\nu<1/4$.

If $\sigma_\phi^2=0$, we have by It\^o's isometry
and Lemma \ref{dislem} that
\begin{align*}
\EE\left|
\frac{\bar M_{s,t_M}}{\sqrt{M\eta}}
\right|
\leq&
\left(
\frac{\mathbb{E}\left[
\int_s^{t_M}Q_\phi(t,\bar{Y}^{s,x}_t)\,\dif t
\right]}{M\eta}
\right)^{\frac12}\\
\leq&
C V_{p+\frac12}(x)
\left[(M\eta)^{-\frac12}
+\eta^{\frac{\beta}{2}}
+\eta^{\frac{\gamma}{2}}\right]^{\frac12}\\
\leq&
C V_{p+\frac12}(x)\eta^{\frac{\theta}{4}},
\end{align*}
where the last inequality follows from
$0<\theta<\delta_0\leq\beta\wedge\gamma$.
Hence we deduce from \eqref{disM3-1} that
\begin{align*}
&\sup_{z\in\mathbb{R}}(1\wedge|z|)
\left|\mathbb P\left(
\sqrt{M\eta}
\left(\hat\pi_{\eta,\theta}^{s,x}(\phi)
-\mu^*(\phi)\right)\leq z\right)
-\mathbb P(\sigma_\phi Z\leq z)\right|\\
\leq&
\EE\left|
\sqrt{M\eta}
\left(\hat\pi_{\eta,\theta}^{s,x}(\phi)
-\mu^*(\phi)\right)\right|\\
\lesssim&
V_{p+\frac12}(x)\eta^{\frac{\theta}{4}}
+V_{p_*}(x)
\left[
\eta^{\frac{\delta_0-\theta}{2}}
+\eta^{\frac{\theta}{2}}
\right]\\
\lesssim&
V_{p_*}(x)
\left[
\eta^{\frac{\delta_0-\theta}{4}}
+\eta^{\nu(\theta\wedge\beta\wedge\gamma)}
\right].
\end{align*}
This proves the desired estimate for the case
$\sigma_\phi^2=0$. The proof is complete.
\end{proof}

\section{Examples and Numerical Illustrations}\label{sec:example}

This section illustrates the main results in two complementary ways. Section~\ref{subsec:ou-example} considers a periodic Ornstein--Uhlenbeck (OU) process and verifies the limit theorems via direct analytical computations. Section~\ref{subsec:holder-example} treats a periodic diffusion with H\"older continuous coefficients and provides further numerical and Monte Carlo evidence for the theoretical results.

\subsection{Periodic Ornstein--Uhlenbeck Process}\label{subsec:ou-example}

Consider the scalar SDE
\begin{align}\label{scalar}
dX_t = \bigl(-X_t+\sin(t)\bigr)\,dt + dW_t,\qquad X_s=x\in\mathbb{R},
\end{align}
then Assumptions~\hyperref[HG]{$(\mathbf{H}^\sigma_{\gamma})$}, \hyperref[HB]{$(\mathbf{H}^b_{\gamma})$} \hyperref[HD]{$(\mathbf{H}^{b}_{\mathrm{dis}})$}, \hyperref[HP]{$(\mathbf{H}^{b,\sigma}_{\beta})$} and  \hyperref[HP]{$(\mathbf{H}^{b,\sigma}_{\mathrm{per}})$} are easily verified. For \(t\geq s\), variation of constants gives
\begin{align*}
X_{t}^{s,x}=e^{-(t-s)}x+\int_{s}^{t}e^{-(t-r)}\sin(r)dr+\int_{s}^{t}e^{-(t-r)}dW_{r}.
\end{align*}
Consequently, \(P_{s,t}(x,\cdot)\) is Gaussian with mean
\[
 a_{s,t}(x)
 :=e^{-(t-s)}x+\int_s^t e^{-(t-r)}\sin r\,\mathrm dr
\]
and variance \((1-e^{-2(t-s)})/2\).

We next construct the periodic measures without using negative times. Notice that the periodic $\tau=2\pi$, according to the construction of $P_{0,\tau}^{n}$ in Lemma \ref{LHM} and Definition \ref{Def}, it is easy to calculate that
\begin{align*}
\mu_{*}=N\left(m(0),\frac{1}{2}\right),\qquad
\mu_{t}=N\left(m(t),\frac{1}{2}\right)
\end{align*}
with
\[
m(t)=\int_{-\infty}^{t} e^{-(t-r)}\sin(r)dr=\frac{\sin t-\cos t}{2}.
\]

Take \(\phi(t,x)=x\).  To match the positive-weight convention in
Theorems~\ref{thm:WLLN}, \ref{thm:CLT}, \ref{disthm:WLLN} and \ref{discrete thm}, choose \(p=1\) and
\(\alpha=1\).  Then
\(\phi\in L^\infty_{{per,\tau}}(\operatorname{Lip}_1(\mathbb R))\), and since \(\phi\) is independent
of time, it satisfies \eqref{ph:t} with \(\vartheta=2\).  Moreover,
\[
 \mu_t(\phi(t,\cdot))=m(t),
 \qquad
 \mu^*(\phi)=\frac1{2\pi}\int_0^{2\pi}m(t)\,\mathrm dt=0,
\]
and the Poisson equation is
\begin{equation}\label{OUP}
\partial_t\Phi(t,x)+\mathcal{A}_t\Phi(t,x)=-H(t,x)=-(x-m(t)),\quad t\in\RR_+, \;x\in\RR^{d}
\end{equation}
with
\[
 \mathcal A_t f(x)=(-x+\sin t)f'(x)+\frac12 f''(x).
\]
Since
\[
 P_{t,r}H(r,\cdot)(x)=e^{-(r-t)}(x-m(t)),
 \qquad r\geq t,
\]
the solution to Poisson equation \eqref{OUP} is
\begin{equation}\label{eq:ou-poisson}
 \Phi(t,x)
 =\int_t^\infty P_{t,r}H(r,\cdot)(x)\,\mathrm dr
 =x-m(t).
\end{equation}
Hence, it is straightforward to calculate that
\begin{equation}\label{eq:ou-variance}
 D\Phi(t,x)=1,
 \qquad
 Q_\phi(t,x)=|\sigma^*(t,x)D\Phi(t,x)|^2=1,
 \qquad
 \sigma_\phi^2=1.
\end{equation}

Next, we verify the conclusions of Theorems~\ref{thm:WLLN}, \ref{thm:CLT}, \ref{disthm:WLLN} and \ref{discrete thm} through direct computation.

\textbf{LLNs and CLTs of CAFs:}  Recall \eqref{de:pm1}, for any $T\geq\frac{3}{2}$, we have
\begin{align*}
&\pi_T^{s,x}(\phi)=\frac{1}{T}\int^{s+T}_s\phi(t,X^{s,x}_t)dt=\frac{1}{T}\int^{s+T}_s X^{s,x}_t dt\\
=&\frac{1}{T}\int^{s+T}_s \left[e^{-(t-s)}x+\int^t_se^{-(t-r)}\sin(r)\,dr+ \int^{t}_s e^{-(t-r)}\,dW_r\right] dt\\
=&\frac{(1-e^{-T})x}{T}+\frac{\int_{s}^{s+T}[m(t)-e^{s-t}m(s)]dt}{T}+\frac{1}{T}\int_{s}^{s+T}\int_{r}^{s+T}e^{-(t-r)}dtdW_{r}\\
=&\frac{(1-e^{-T})(x-m(s))}{T}+\frac{\int_{s}^{s+T}m(t)dt}{T}+\frac{1}{T}\int_{s}^{s+T}(1-e^{-(s+T-r)})dW_{r}.
\end{align*}
Since $m(t)=\frac{\sin t-\cos t}{2}$ is bounded and $2\pi$-periodic, one can derive that
\begin{align*}
\left|\frac{(1-e^{-T})(x-m(s))}{T}+\frac{\int_{s}^{s+T}m(t)dt}{T}\right|\leq \frac{C(1+|x|)}{T}.
\end{align*}
For the last term, we have
\begin{align*}
\mathbb{E}\frac{1}{T}\int_{s}^{s+T}(1-e^{-(s+T-r)})dW_{r}=0,
\end{align*}
\begin{align*}
\mathbb{E}\left[\left(\frac{1}{T}\int_{s}^{s+T}(1-e^{-(s+T-r)})dW_{r}\right)^{2}\right]=T^{-2}\int_{s}^{s+T}(1-e^{-(s+T-r)})^{2}=\frac{T-\frac{3}{2}+2e^{-T}-\frac{1}{2}e^{-2T}}{T^{2}},
\end{align*}
and for any $m\geq1$, by the BDG inequality, we have
\begin{align*}
\mathbb{E}\left|\frac{1}{T}\int_{s}^{s+T}(1-e^{-(s+T-r)})dW_{r}\right|^{m}
\leq& CT^{-m}\left(\int_{s}^{s+T}(1-e^{-(s+T-r)})^{2}\right)^{\frac{m}{2}}
\leq CT^{-\frac{m}{2}}.
\end{align*}
Consequently,
\[
 \sup_{s\geq0}|\mathbb E\pi_T^{s,x}(\phi)|
 \leq CV_1(x)T^{-1},
 \qquad
 \sup_{s\geq0}
 \mathbb E|\pi_T^{s,x}(\phi)|^m
 \leq C V_m(x)T^{-m/2}.
\]
and
\begin{equation}\label{eq:ou-continuous-exact-rate}
 \sqrt T\,\pi_T^{s,x}(\phi)\xrightarrow{\mathrm d}N(0,1).
\end{equation}
These results coincide with those of Theorem~\ref{thm:WLLN} and Theorem~\ref{thm:CLT}.

\textbf{LLNs and CLTs of DAFs:}
To obtain a sample of \(X_t^{s,x}\), we consider the
following EM scheme with \(Y_0^{s,x}=x\):
\begin{align}\label{EMOU}
Y_{i+1}^{s,x}
=(1-\eta)Y_{i}^{s,x}
+\eta\sin(t_i)+W_{t_{i+1}}-W_{t_i},
\quad i\geq0.
\end{align}
The coefficients satisfy the assumptions with
\(\gamma=1\), \(\beta=2\), \(\alpha=1\),
\(\vartheta=2\), and \(p=1\),
so one can infer that \(\delta_0=1\).

Recall \eqref{def:discrete-average}.
For \(\theta>0\), write \(M=M_{\eta,\theta}\).
Since \(\phi(t,x)=x\), we have
\begin{align*}
\hat{\pi}_{\eta,\theta}^{s,x}(\phi)
=\frac{1}{M_{\eta,\theta}}
\sum_{i=0}^{M_{\eta,\theta}-1}
\phi(t_i,Y_i^{s,x})
=\frac{1}{M_{\eta,\theta}}
\sum_{i=0}^{M_{\eta,\theta}-1}Y_i^{s,x}.
\end{align*}
Hence, Theorem~\ref{disthm:WLLN} yields the rate
\(\eta^{(\theta\wedge1)/2}\).
For \(0<\theta<1\),
Theorem~\ref{discrete thm} gives
\[
\sqrt{\eta M_{\eta,\theta}}\,
\hat\pi_{\eta,\theta}^{s,x}(\phi)
\xrightarrow{\mathrm d}N(0,1).
\]

Next, we derive the conclusions of
Theorem~\ref{disthm:WLLN} and
Theorem~\ref{discrete thm} directly.
For $i\geq0$, by \eqref{EMOU}, we have
\begin{align*}
\eta Y_{i}^{s,x}
=\eta\sin(t_i)
-(Y_{i+1}^{s,x}-Y_{i}^{s,x})
+W_{t_{i+1}}-W_{t_i},
\end{align*}
which implies that
\begin{align*}
\eta\sum_{i=0}^{M_{\eta,\theta}-1}Y_{i}^{s,x}
=\eta\sum_{i=0}^{M_{\eta,\theta}-1}\sin(t_i)
+x-Y_{M_{\eta,\theta}}^{s,x}
+W_{t_M}-W_s.
\end{align*}
Thus we have
\begin{align*}
\hat{\pi}_{\eta,\theta}^{s,x}(\phi)
=\frac{1}{M_{\eta,\theta}}
\sum_{i=0}^{M_{\eta,\theta}-1}\sin(t_i)
+\frac{x-Y_{M_{\eta,\theta}}^{s,x}}
{\eta M_{\eta,\theta}}
+\frac{W_{t_M}-W_s}{\eta M_{\eta,\theta}}.
\end{align*}
Applying the sine summation formula \cite{Kna09},
we obtain
\begin{align}\label{dise1}
\frac{1}{M_{\eta,\theta}}
\left|\sum_{i=0}^{M_{\eta,\theta}-1}
\sin(t_i)\right|
={}&\left|
\frac{\sin\left(\eta M_{\eta,\theta}/2\right)}
{M_{\eta,\theta}\sin(\eta/2)}
\sin\left(\frac{s+t_{M-1}}{2}\right)
\right|\leq
\frac{1}{M_{\eta,\theta}|\sin(\eta/2)|}
\leq\frac{\pi}{\eta M_{\eta,\theta}}
\leq C\eta^{\theta}.
\end{align}
Moreover, for every $m>0$, it follows from
\eqref{dismom} that
\begin{align}\label{dise2}
\mathbb{E}\left|
\frac{x-Y_{M_{\eta,\theta}}^{s,x}}
{\eta M_{\eta,\theta}}
\right|^{m}
\leq C V_m(x)\eta^{m\theta}.
\end{align}
For the last term, since
\begin{align*}
\frac{W_{t_M}-W_s}{\eta M_{\eta,\theta}}
\sim N\left(0,\frac{1}{\eta M_{\eta,\theta}}\right),
\end{align*}
combining this with \eqref{dise1} and \eqref{dise2},
we immediately obtain
\begin{align*}
\sup_{s\geq0}
\mathbb E
\left|\hat\pi_{\eta,\theta}^{s,x}(\phi)-\mu^*(\phi)\right|^m
\leq C V_m(x)\eta^{m\theta/2}.
\end{align*}
and
\begin{align}\label{continuous}
\sqrt{\eta M_{\eta,\theta}}
\left[
\hat{\pi}_{\eta,\theta}^{s,x}(\phi)-\mu^*(\phi)
\right]
\longrightarrow N(0,1)
\end{align}
weakly as $\eta\to0$.

\subsection{A periodic diffusion with H\"older continuous coefficients}
\label{subsec:holder-example}

Motivated by the periodic mean-reverting models for seasonal data studied by
Mostafa and Allen \cite{MostafaAllen2025}, we consider the scalar SDE
\begin{equation}\label{eq:holder-ex}
 \begin{aligned}
 \mathrm dX_t={}&[m'(t)-a(t)(X_t-m(t))]\,\mathrm dt
  +\sqrt{a(t)}c(X_t-m(t))\,\mathrm dW_t, \qquad X_s^{s,x}=x,\quad t\geq s\geq0,
 \end{aligned}
\end{equation}
where $m(t)$ represents a seasonal reference temperature, $a(t)$ is the
mean-reversion rate, and $c$ determines the dependence of the fluctuation
intensity on the deviation from $m(t)$. Set
\begin{equation}\label{eq:seasonal-holder-coefficients}
 \begin{aligned}
 m(t)&=\tfrac14\sin(2\pi t),\qquad
 a(t)=4+2|\sin(\pi t)|^{1/2},\qquad
 c(u)&=1+\frac{|u|^{1/2}}{2(1+|u|^{1/2})},
 \end{aligned}
\end{equation}
then $\tau=1$. Since $4\leq a(t)\leq6$ and $1\leq c(u)\leq3/2$, the diffusion
coefficient is bounded and uniformly elliptic, with
$4\leq\sigma(t,x)^2\leq27/2$. Moreover,
\[
 |\sigma(t,x)-\sigma(t,y)|\leq\tfrac{\sqrt6}{2}|x-y|^{1/2},
 \qquad |b(t,x)-b(t,y)|\leq6|x-y|.
\]
Setting $B(t)=m'(t)+a(t)m(t)$, we have
\[
 \sup_{t\geq0}|b(t,0)|=\|B\|_{L^\infty_{{per,\tau}}(\mathbb R)}<\infty,
 \qquad xb(t,x)\leq-2x^2+\tfrac18\|B\|_{L^\infty_{{per,\tau}}(\mathbb R)}^2.
\]
Both coefficients are $1$-periodic. Since $a$ and $c$ are $1/2$-H\"older
continuous and $m$ is smooth and periodic, we also have
\[
 \begin{aligned}
 |b(t,x)-b(r,x)|&\leq C(1+|x|)|t-r|^{1/2},\qquad
 |\sigma(t,x)-\sigma(r,x)|&\leq C|t-r|^{1/2}.
 \end{aligned}
\]
Thus \assumptionlink{H}{$(\mathbf H)$}
holds with $\gamma=1/2$ and $\beta=1$.

\textbf{Periodic evolution system of measures:}
Let $U_t=X_t-m(t)$. By It\^o's formula,
\[
 \mathrm dU_t
 =-a(t)U_t\,\mathrm dt
 +\sqrt{a(t)}c(U_t)\,\mathrm dW_t,
 \qquad U_s=x-m(s).
\]
For $t\geq s$, let
\[
 A_s(t)=\int_s^t a(r)\,\mathrm dr,
 \qquad \kappa_s=A_s^{-1}.
\]
Set $V_r=U_{\kappa_s(r)}$ and
\[
 B_r=\int_s^{\kappa_s(r)}
 \sqrt{a(v)}\,\mathrm dW_v.
\]
Since $\langle B\rangle_r=r$, $B$ is a standard
Brownian motion by L\'evy's characterization.
By the time-change formula,
\[
 \mathrm dV_r=-V_r\,\mathrm dr+c(V_r)\,\mathrm dB_r,
 \qquad V_0=x-m(s).
\]
Thus $U_t=V_{A_s(t)}$, and the time-homogeneous
diffusion $V$ has generator
\[
 \mathcal{L}f(u)=-uf'(u)+\frac12c(u)^2f''(u).
\]
Its invariant probability density is
\begin{equation}\label{eq:holder-rho}
 \rho(u)=\frac{C_\rho}{c(u)^2}
 \exp\left(-\int_0^u\frac{2v}{c(v)^2}\,\mathrm dv\right),
\end{equation}
where $C_\rho$ is the normalizing constant.
Since $c$ is even and $1\leq c(u)\leq3/2$,
the density $\rho$ is even and satisfies
\[
 \frac49 C_\rho e^{-u^2}
 \leq \rho(u)
 \leq C_\rho e^{-4u^2/9}.
\]
In particular, $\rho$ has finite moments of all orders.

Let $\{S_r\}_{r\geq0}$ be the transition semigroup
of $V$, and set $\bar a=\int_0^1 a(r)\,\mathrm dr.$ By the time-change representation, for
$f\in \mathcal{B}_b(\mathbb R)$,
\[
 P_{s,t}f(x)
 =\mathbb E\left[
 f\left(V_{A_s(t)}^{x-m(s)}+m(t)\right)
 \right].
\]
Since $m(0)=m(1)=0$, we have
\[
 P_{0,1}=S_{\bar a},
 \qquad
 P_{0,1}^n=S_{n\bar a},
 \quad n\in\mathbb N_0.
\]
By the invariance of $\rho(u)\,\mathrm du$
under $\{S_r\}_{r\geq0}$,
\[
 \int_{\mathbb R}P_{0,1}f(x)\rho(x)\,\mathrm dx
 =\int_{\mathbb R}S_{\bar a}f(x)\rho(x)\,\mathrm dx
 =\int_{\mathbb R}f(x)\rho(x)\,\mathrm dx.
\]
Thus $\mu_0(\mathrm dx)=\rho(x)\,\mathrm dx$
is the invariant probability measure of the
one-period skeleton chain given by Lemma~\ref{LHM}.

Following the construction in Lemma~\ref{th:VE}, set
$\mu_t=P_{0,t}^*\mu_0$ for $t\geq0$.
Then
\[
\begin{aligned}
 \mu_t(f)
 =\mu_0(P_{0,t}f)
 &=\int_{\mathbb R}
   \mathbb E[f(V_{A_0(t)}^x+m(t))]
   \rho(x)\,\mathrm dx\\
 &=\int_{\mathbb R}
   f(x+m(t))\rho(x)\,\mathrm dx\\
 &=\int_{\mathbb R}
   f(y)\rho(y-m(t))\,\mathrm dy.
\end{aligned}
\]
Consequently, the periodic evolution system of
measures constructed in Lemma~\ref{th:VE} is explicitly
given by
\[
 \mu_t(\mathrm dx)=\rho(x-m(t))\,\mathrm dx,
 \qquad t\geq0.
\]

\textbf{Observables and their regularity:}
Set $v_\rho=\int_{\mathbb R}u^2\rho(u)\,\mathrm du$
and consider two observables
\[
 \phi_1(t,x)=x,\qquad
 \phi_2(t,x)=\frac{a(t)}{32}(x-m(t))^2.
\]
Both observables are $1$-periodic and satisfy the
weighted spatial Lipschitz condition with $\alpha=1$
and $p=1,2$, respectively.
Since $\phi_1$ is independent of time,
\eqref{ph:t} holds with $\vartheta=2$.
For $\phi_2$, noting that $\|m\|_{L^\infty_{{\rm Per}}(\mathbb R)}=1/4$ and
\[
 |a(t)-a(r)|\leq2\sqrt{\pi}|t-r|^{1/2},
 \qquad
 |m(t)-m(r)|\leq\frac{\sqrt{\pi}}{2}|t-r|^{1/2},
\]
we have
\[
\begin{aligned}
 32|\phi_2(t,x)-\phi_2(r,x)|
 &\leq |a(t)-a(r)|(|x|+1/4)^2+6|m(t)-m(r)|(2|x|+1/2)\\
 &\leq \frac{53\sqrt{\pi}}{8}V_2(x)|t-r|^{1/2}.
\end{aligned}
\]
Since $53\sqrt{\pi}/256<1$, condition \eqref{ph:t}
holds with $\vartheta=1$ and $p=2$.
Consequently, $\delta_0=1/2$ for both observables.

\textbf{Poisson equations and asymptotic variances:}
For $j=1,2$, set
\[
 H_j(t,x)
 :=\phi_j(t,x)-\mu_t(\phi_j(t,\cdot)).
\]
By Proposition~\ref{Regu2}, the centered periodic solution
of the Poisson equation
\[
 (\partial_t+A_t)\Phi_j(t,x)=-H_j(t,x)
\]
is given by
\[
 \Phi_j(t,x)
 =\int_t^\infty P_{t,r}H_j(r,\cdot)(x)\,\mathrm dr.
\]
For $\phi_1$, we have $\mu_t(\phi_1(t,\cdot))=m(t)$ and
$\mu^*(\phi_1)=0$. Define
\[
 \Phi_1(t,x)=k(t)(x-m(t)),\qquad
 k(t)=\int_t^\infty\exp\left(-\int_t^r a(v)\,\mathrm dv\right)\mathrm dr.
\]
Since $4\leq a(t)\leq6$, $k(t)$ is well defined
and satisfies $1/6\leq k(t)\leq1/4$.
Direct differentiation yields $k'(t)-a(t)k(t)=-1$.
By the periodicity of $a$, we have $k(t+1)=k(t)$ and
\[
 k(t)=\frac{\displaystyle\int_t^{t+1}
 \exp\left(-\int_t^r a(v)\,\mathrm dv\right)\mathrm dr}
 {\displaystyle1-\exp\left(-\int_0^1 a(v)\,\mathrm dv\right)}.
\]
Using the preceding identity, we obtain
\[
 (\partial_t+A_t)\Phi_1(t,x)
 =[k'(t)-a(t)k(t)](x-m(t))=-(x-m(t)).
\]
Moreover, $\mu_t(\Phi_1(t,\cdot))=0$ by symmetry of $\rho$.
Since $\Phi_1$ is $1$-periodic, belongs to $C^{1,2}(\mathbb R_+\times\mathbb R)$, and has at most
linear growth in $x$, it is the centered periodic solution. Hence
\[
 Q_{\phi_1}(t,x)=a(t)k(t)^2c(x-m(t))^2.
\]
Since $\rho$ is the invariant probability density
of $V$, taking $f(u)=u^2$ gives
\[
 \int_{\mathbb R}\mathcal{L}f(u)\rho(u)\,\mathrm du
 =\int_{\mathbb R}[c(u)^2-2u^2]\rho(u)\,\mathrm du=0.
\]
Moreover, multiplying $k'(t)-a(t)k(t)=-1$ by $k(t)$
and integrating over one period, we obtain
\[
 \int_{\mathbb R}c(u)^2\rho(u)\,\mathrm du=2v_\rho,
 \qquad
 \int_0^1a(t)k(t)^2\,\mathrm dt=\int_0^1k(t)\,\mathrm dt.
\]
Thus
\begin{equation}\label{eq:holder-var1}
\sigma_{\phi_1}^2=2v_\rho\int_0^1k(t)\,\mathrm dt.
\end{equation}

For $\phi_2$, we have
\[
 \mu_t(\phi_2(t,\cdot))=\frac{a(t)v_\rho}{32},
 \qquad
 \mu^*(\phi_2)=\frac{v_\rho}{32}
 \int_0^1a(r)\,\mathrm dr.
\]
To solve the corresponding NPE, we seek a solution
of the form $\Phi_2(t,x)=F(x-m(t))/32$, where $F$ satisfies
\[
 \mathcal{L}F(u)=-(u^2-v_\rho),\qquad
 \int_{\mathbb R}F(u)\rho(u)\,\mathrm du=0.
\]
Set $q(u)=c(u)^2\rho(u)$. By \eqref{eq:holder-rho},
$q\in C^1(\mathbb R)$ and $q'(u)=-2u\rho(u)$.
Using the identity $\mathcal{L}F=(qF')'/(2\rho)$, we rewrite
the equation for $F$ as
\[
 (qF')'(u)=-2(u^2-v_\rho)\rho(u).
\]
This motivates the following definition:
\[
 F(u)=2\int_0^u\frac{1}{q(r)}
 \left(\int_r^\infty(z^2-v_\rho)\rho(z)\,\mathrm dz\right)
 \mathrm dr-C_F,
\]
where $C_F$ is a constant to be determined by the
centering condition. It follows directly that
$F\in C^2(\mathbb R)$ and $\mathcal{L}F(u)=-(u^2-v_\rho)$.

By the symmetry of $\rho$ and the definition of $v_\rho$,
$F'$ is odd. Integration by parts yields
\[
 F'(u)=u+\frac{1}{q(u)}
 \int_u^\infty[q(z)-2v_\rho\rho(z)]\,\mathrm dz.
\]
Combining $\rho\leq q$ with
$q(z)/q(u)\leq e^{-8u(z-u)/9}$ for $z\geq u\geq1$,
we obtain $F'(u)=u+O(|u|^{-1})$ as $|u|\to\infty$.
This estimate, together with
\[
 F''(u)=\frac{2}{c(u)^2}
 [uF'(u)-u^2+v_\rho],
\]
implies that
\[
 |F(u)|\lesssim V_2(u),\qquad
 |F'(u)|\lesssim V_1(u),\qquad
 |F''(u)|\lesssim1.
\]
The growth bound for $F$ and the tail bound for $\rho$
ensure that $C_F$ can be uniquely chosen such that
$\int_{\mathbb R}F(u)\rho(u)\,\mathrm du=0$.

With this choice of $F$, a direct calculation gives
\[
\begin{aligned}
 (\partial_t+\mathcal{A}_t)\Phi_2(t,x)
 =\frac{a(t)}{32}\mathcal{L}F(x-m(t))
 =-[\phi_2(t,x)-\mu_t(\phi_2(t,\cdot))].
\end{aligned}
\]
Moreover, $\Phi_2$ is $1$-periodic, belongs to $C^{1,2}(\mathbb R_+\times\mathbb R)$,
has at most quadratic growth, and satisfies
$\mu_t(\Phi_2(t,\cdot))=0$.
By Proposition~\ref{Regu2}, it is the unique
centered periodic solution. Consequently,
\[
 Q_{\phi_2}(t,x)=\frac{a(t)}{32^2}
 c(x-m(t))^2|F'(x-m(t))|^2,
\]
and the corresponding asymptotic variance is
\begin{equation}\label{eq:holder-var2}
 \sigma_{\phi_2}^2
 =\frac{\int_0^1a(t)\,\mathrm dt}{32^2}
 \int_{\mathbb R}c(u)^2|F'(u)|^2\rho(u)\,\mathrm du.
\end{equation}

\textbf{Numerical setup:}
We next illustrate the results of Theorems \ref{thm:WLLN}, \ref{thm:CLT},
\ref{disthm:WLLN} and \ref{discrete thm} numerically.
To this end, we first evaluate $\mu^*(\phi_j)$
and $\sigma_{\phi_j}^2$ for $j=1,2$.
The spatial integrals are approximated on $[-12,12]$
using the composite trapezoidal rule with mesh size
$2.5\times10^{-4}$.
This gives $v_\rho\simeq0.723757$ and
\[
\begin{array}{ccc}
 &\mu^*(\phi)&\sigma_\phi^2\\
\hline
 \phi_1&0&0.262708\\
 \phi_2&0.124973&0.006870
\end{array}
\]

We take $s=x=0$ and generate $R=5000$ independent
realizations for each configuration.
The CAFs are approximated using the EM scheme with
step size $h=2^{-11}$ and left-endpoint quadrature
at $T=2,4,8,16,32,64$.
To assess the sensitivity to time discretization, we also perform
a coupled simulation with step size $2h=2^{-10}$, where each
coarse-grid Brownian increment is the sum of two consecutive
fine-grid increments.
Across the considered observation times, the paired root mean
square differences between the fine- and coarse-grid CAF
approximations range from $0.96\%$ to $1.00\%$ and from
$1.11\%$ to $2.17\%$ of the corresponding fine-grid RMSEs
for $\phi_1$ and $\phi_2$, respectively, indicating that the
numerical results are relatively insensitive to grid refinement.

For the DAFs, we use the EM scheme \eqref{EM} with
$\eta=1/K$, $K=2^5,2^6,\ldots,2^{11}$,
and $\theta\in\{0.25,0.4\}$.
Both choices of $\theta$ satisfy
$0<\theta<\delta_0=1/2$.

\begin{figure}[!htbp]
 \centering\includegraphics[width=.80\linewidth]{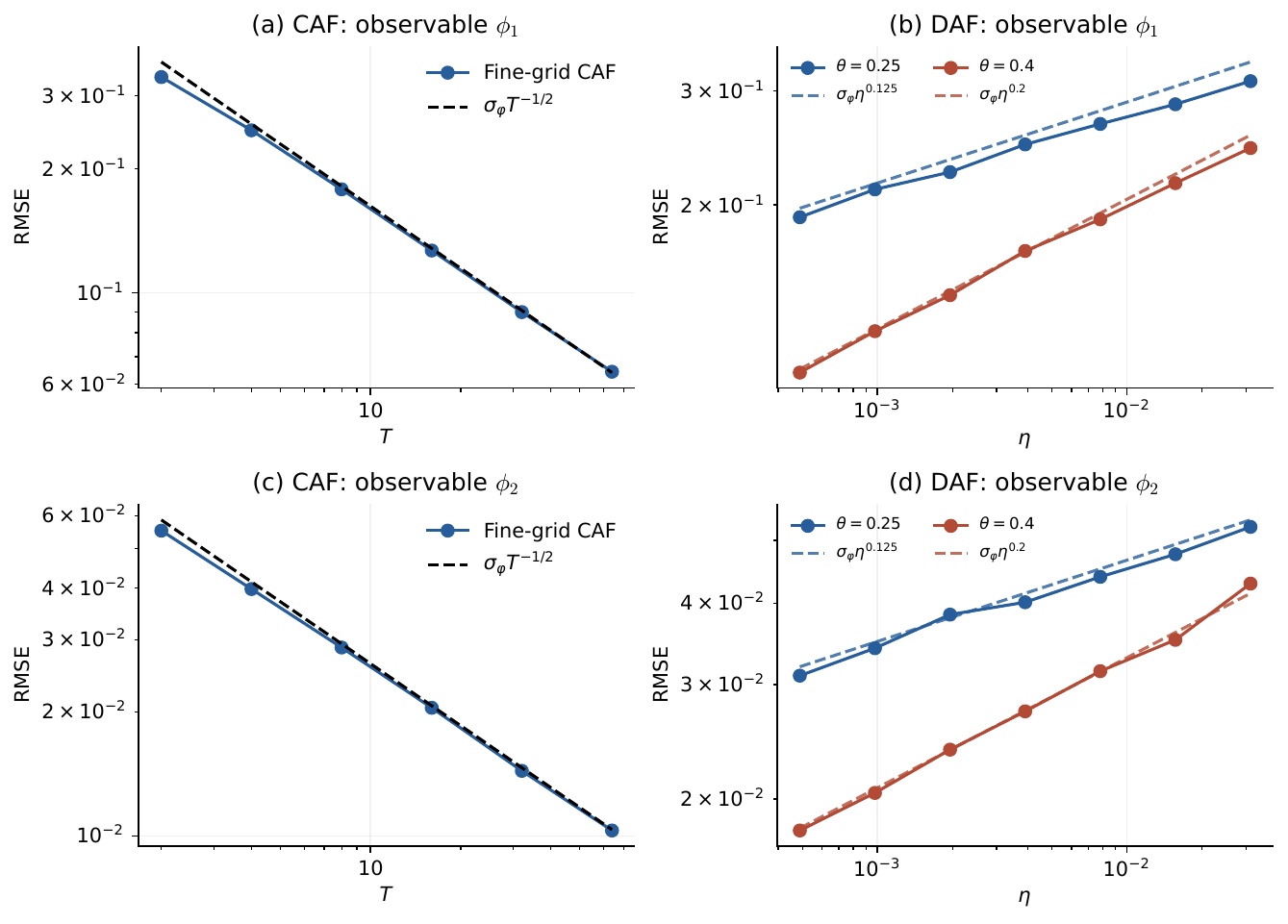}
 \caption{RMSEs of the CAF approximations and DAFs. The dashed lines
 indicate the reference rates $T^{-1/2}$ and $\eta^{\theta/2}$.}
 \label{fig:holder-lln}
\end{figure}

\textbf{LLNs of CAFs and DAFs:}
Figure~\ref{fig:holder-lln} shows the Monte Carlo
estimates of the root mean square errors (RMSEs)
\[
 \left(\mathbb E
 \left|\pi_T^{0,0}(\phi_j)-\mu^*(\phi_j)\right|^2
 \right)^{1/2},
 \qquad
 \left(\mathbb E
 \left|\hat{\pi}_{\eta,\theta}^{0,0}(\phi_j)
 -\mu^*(\phi_j)\right|^2
 \right)^{1/2},
\]
where the CAFs are approximated as described above.
By Theorems~\ref{thm:WLLN} and~\ref{disthm:WLLN}, the corresponding error bounds
are $O(T^{-1/2})$ and $O(\eta^{\theta/2})$, respectively.
The estimated convergence exponents obtained by linear
fitting on a logarithmic scale over $T=4,8,16,32,64$
and $K=2^7,2^8,\ldots,2^{11}$ are given below:
\[
\begin{array}{cccc}
 & \text{CAF (in $T$)}
 & \multicolumn{2}{c}{\text{DAF (in $\eta$)}}\\
 & & \theta=0.25 & \theta=0.4\\
\hline
 \text{Theoretical exponent} & -0.5 & 0.125 & 0.2\\
 \phi_1 & -0.4875 & 0.1187 & 0.1983\\
 \phi_2 & -0.4893 & 0.1244 & 0.2044
\end{array}
\]
The numerical results are consistent with the
theoretical bounds.

\begin{figure}[!htbp]
 \centering\includegraphics[width=.80\linewidth]{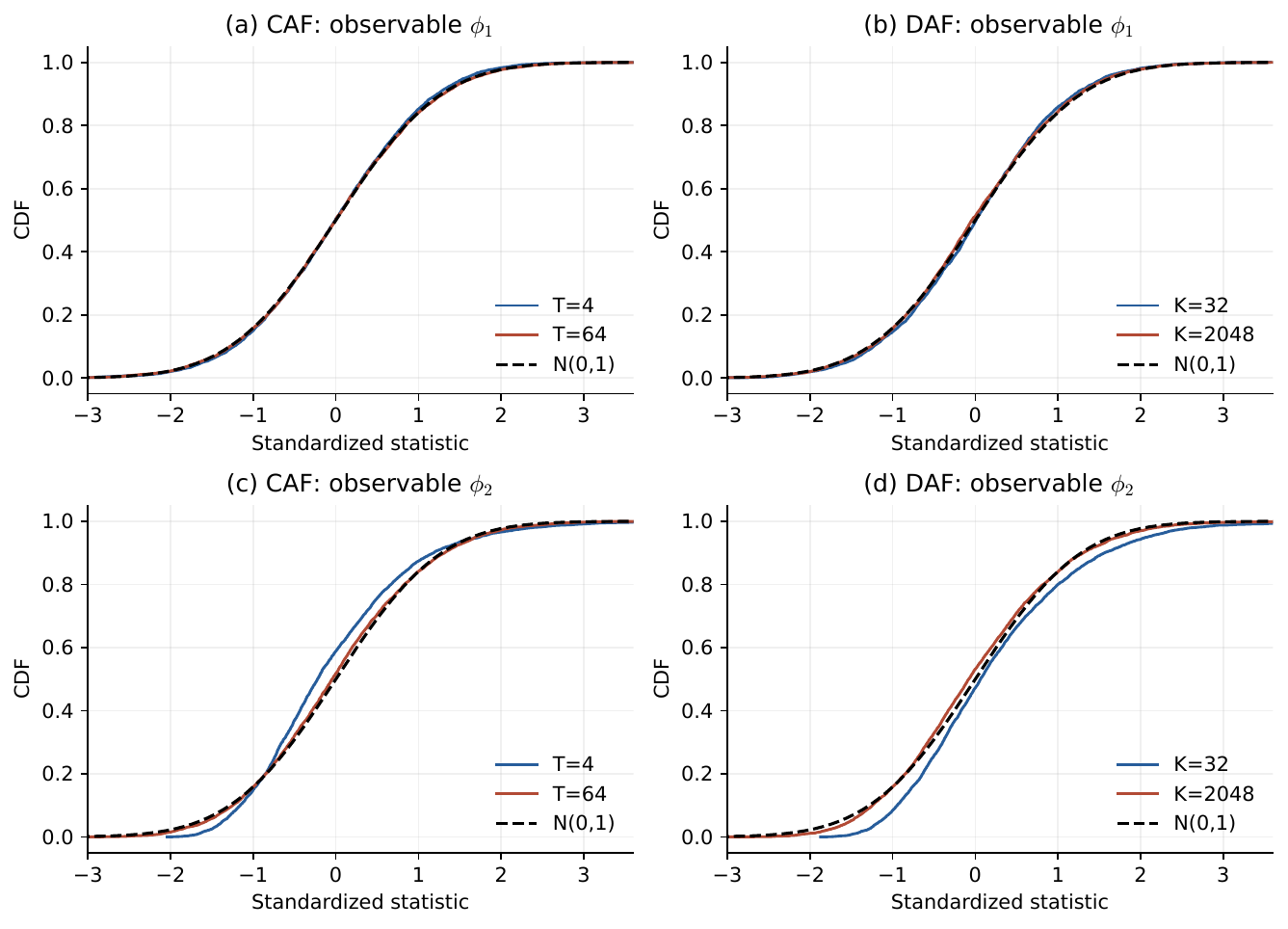}
 \caption{Empirical distribution functions of the standardized CAFs and
 DAFs and the standard normal distribution ($\theta=0.4$ for the DAFs).}
 \label{fig:holder-clt}
\end{figure}

\textbf{CLTs of CAFs and DAFs:}
To illustrate Theorems~\ref{thm:CLT} and~\ref{discrete thm}, we consider
\[
 \frac{\sqrt T}{\sigma_{\phi_j}}
 [\pi_T^{0,0}(\phi_j)-\mu^*(\phi_j)],
 \qquad
 \frac{\sqrt{T_{\eta,\theta}}}{\sigma_{\phi_j}}
 [\widehat\pi_{\eta,\theta}^{0,0}(\phi_j)
 -\mu^*(\phi_j)].
\]
Figure~\ref{fig:holder-clt} compares their empirical
distribution functions with that of $\mathcal N(0,1)$,
using the numerical approximations for the CAFs.
The distributions approach $\mathcal N(0,1)$ as
$T$ increases or $\eta$ decreases.
At $T=64$, the sample variances of the two standardized
CAF approximations are $1.0097$ and $0.9908$,
respectively.
For the DAFs with $K=2048$ and $\theta=0.4$,
the corresponding variances are $0.9757$ and $0.9843$.

\FloatBarrier
\appendix
\section{Forward and backward Kolmogorov equations}
\label{app:backward-kolmogorov}

We establish the forward and backward Kolmogorov equations
for polynomially growing functions. We use these equations in the
commutator estimates based on \eqref{eq:c} to obtain higher spatial
regularity of the transition semigroup.
The coefficients need only be measurable in time; the backward
equation applies to continuous functions $\varphi$ that need not be
differentiable.

\begin{proposition}\label{prop:app-backward-kolmogorov}
Assume \hyperref[HG]{$(\mathbf H^\sigma_\gamma)$} and
\hyperref[HB]{$(\mathbf H^b_\gamma)$}. For any $p\geq0$, it holds that
\begin{enumerate}
\item[$(i)$] For $\psi\in\mathbf C_p^2(\mathbb R^d)$,
$0\leq s\leq t_1\leq t_2$, and $x\in\mathbb R^d$,
\begin{equation}\label{eq:app-forward-integral}
 P_{s,t_2}\psi(x)-P_{s,t_1}\psi(x)
 =\int_{t_1}^{t_2}P_{s,r}\mathcal A_r\psi(x)\,\dif r.
\end{equation}
\item[$(ii)$] For $T>0$,
$\varphi\in C(\mathbb R^d)\cap L^\infty_p(\mathbb R^d)$,
$0\leq s_1\leq s_2<T$, and $x\in\mathbb R^d$,
\begin{equation}\label{eq:app-backward-integral}
 P_{s_2,T}\varphi(x)-P_{s_1,T}\varphi(x)
 =-\int_{s_1}^{s_2}\mathcal A_rP_{r,T}\varphi(x)\,\dif r.
\end{equation}
Moreover, for every compact $K\subset\mathbb R^d$ and $s\in[0,T)$,
\[
 \lim_{r\to s}\|P_{r,T}\varphi-P_{s,T}\varphi\|_{C^2(K)}=0,
 \qquad
 \lim_{r\uparrow T}\|P_{r,T}\varphi-\varphi\|_{C(K)}=0.
\]

\item[$(iii)$] For $\alpha>0$,
$\phi\in\mathbf C_p^\alpha(\mathbb R^d)$, $s\geq0$, $0<h\leq1$ and $0<|v|\leq1$,
\begin{equation}\label{eq:c}
[\delta_v,P_{s,s+h}]\phi
=-\int_0^h P_{s,s+r}[\mathcal A_{s+r},\delta_v]P_{s+r,s+h}\phi\,\dif r.
\end{equation}
\end{enumerate}
\end{proposition}

\begin{proof}
(i) Fix $\psi\in\mathbf C_p^2(\mathbb R^d)$.
The coefficient assumptions give
\begin{equation}\label{eq:app-weighted-generator}
 |\mathcal A_r\psi(x)|
 \leq C\|\psi\|_{\mathbf C_p^2(\mathbb R^d)}V_{p+1}(x),
 \qquad
 |\sigma(r,x)^*D\psi(x)|^2
 \leq C\|\psi\|_{\mathbf C_p^2(\mathbb R^d)}^2V_{2p}(x).
\end{equation}
By Lemma~\ref{lem:finite-time-moments} with
$m>3p+1$,
$\mathbb E\sup_{s\leq r\leq t_2}V_m(X_r^{s,x})<\infty$.
Together with \eqref{eq:app-weighted-generator}, this gives
\[
 \mathbb E\int_s^{t_2}
 \left(|\mathcal A_r\psi(X_r^{s,x})|
       +|\sigma(r,X_r^{s,x})^*D\psi(X_r^{s,x})|^2\right)\,\dif r
 <\infty.
\]
Applying It\^o's formula with localization and then taking
expectations, we obtain
\[
 P_{s,t}\psi(x)-\psi(x)
 =\int_s^tP_{s,r}\mathcal A_r\psi(x)\,\dif r,
 \qquad s\leq t\leq t_2,
\]
an identity that directly implies \eqref{eq:app-forward-integral}.

(ii) We first prove \eqref{eq:app-backward-integral} for regularized
coefficients. We then pass to the original coefficients for a continuous
terminal function of polynomial growth
and establish the two continuity assertions.

\emph{Step 1.}
For $\varphi\in C(\mathbb R^d)\cap L^\infty_p(\mathbb R^d)$ and
$0\leq s_1\leq s_2<T$, our aim is to prove
\[
 P_{s_2,T}\varphi(x)-P_{s_1,T}\varphi(x)
 =-\int_{s_1}^{s_2}\mathcal A_rP_{r,T}\varphi(x)\,\dif r.
\]
Set $a=\sigma\sigma^*$ and define
\[
 b_n=b*\rho_n,\qquad a_n=a*\rho_n,\qquad \sigma_n=a_n^{1/2},
\]
where $(\rho_n)$ is a standard sequence of spatial mollifiers.
The regularized coefficients have the following properties:
\begin{itemize}[leftmargin=3.2em,labelsep=0.5em,topsep=3pt,itemsep=2pt,parsep=0pt]
\item[\hypertarget{app-reg-bounds}{\textbf{(R1)}}]
$(b_n,\sigma_n)$ satisfy
\hyperref[HG]{$(\mathbf H^\sigma_\gamma)$} and
\hyperref[HB]{$(\mathbf H^b_\gamma)$} with possibly enlarged constants
independent of $n$.
\item[\hypertarget{app-reg-convergence}{\textbf{(R2)}}]
For every compact set $K$,
\begin{equation}\label{eq:app-coeff-limit}
 \sup_{r\in[0,T]}
 \left(\|b_n(r,\cdot)-b(r,\cdot)\|_{L^\infty(K)}
 +\|a_n(r,\cdot)-a(r,\cdot)\|_{L^\infty(K)}\right)\longrightarrow0.
\end{equation}
\end{itemize}
For the SDE with coefficients $(b_n,\sigma_n)$, write $P^n_{s,t}$, $p^n$
and $\mathcal A_r^n$ for its transition semigroup, densities and generators,
respectively.
As the coefficients $(b_n,\sigma_n)$ are smooth in space,
\cite[Remark~2.2, equation~(2.5)]{MPZ21} gives the backward kernel
equation, that is,
\begin{equation}\label{eq:app-backward-kernel}
 \partial_s p^n(s,x,T,y)
 +[\mathcal A_s^n p^n(s,\cdot,T,y)](x)=0,
 \qquad s\in(0,T),\quad x,y\in\mathbb R^d.
\end{equation}
Here the derivative in $s$ is understood in the distributional sense.
By \hyperlink{app-reg-bounds}{(R1)} and
Lemma~\ref{le:he}, for $\varepsilon\in(0,T)$ and compact $K$,
\[
 \begin{split}
 &\sup_{n\geq1,\,0\leq s\leq T-\varepsilon,\,x\in K}
 \int_{\mathbb R^d}\!\bigl(p^n(s,x,T,y)
   +|[\mathcal A_s^n p^n(s,\cdot,T,y)](x)|\bigr)|\varphi(y)|\,\dif y\\
 &\qquad\leq C_{\varepsilon,T,K}\|\varphi\|_{L^\infty_p(\mathbb R^d)}
       \int_{\mathbb R^d}e^{-c_T|y|^2}V_p(y)\,\dif y<\infty.
 \end{split}
\]
This integrability bound allows us to test
\eqref{eq:app-backward-kernel} in time and integrate against $\varphi(y)$.
By Fubini's theorem, we obtain
\begin{equation}\label{eq:app-backward-distribution}
 \partial_sP^n_{s,T}\varphi(x)
 =-\mathcal A_s^nP^n_{s,T}\varphi(x)
 \quad\text{in distributions on }(0,T).
\end{equation}
The right-hand side is locally bounded in $s$. For
$0\leq s_1\leq s_2\leq T-\varepsilon$, by the proof of (i) and the
semigroup property, we have
\[
 P^n_{s_1,T}\varphi(x)-P^n_{s_2,T}\varphi(x)
 =\int_{s_1}^{s_2}P^n_{s_1,r}
       \bigl(\mathcal A_r^nP^n_{s_2,T}\varphi\bigr)(x)\,\dif r.
\]
By \hyperlink{app-reg-bounds}{(R1)},
\eqref{eq:c3-local-semigroup}--\eqref{eq:c3-rough-derivatives} and
Lemma~\ref{lem:finite-time-moments}, we have
\begin{equation}\label{eq:app-smooth-time-increment}
 |P^n_{s_1,T}\varphi(x)-P^n_{s_2,T}\varphi(x)|
 \leq C_{\varepsilon,T,p}\|\varphi\|_{L^\infty_p(\mathbb R^d)}
       (s_2-s_1)V_{p+1}(x).
\end{equation}
By \eqref{eq:app-smooth-time-increment},
$s\mapsto P^n_{s,T}\varphi(x)$ is locally Lipschitz on $[0,T)$,
and \eqref{eq:app-backward-distribution} identifies its derivative almost
everywhere. Integrating \eqref{eq:app-backward-distribution} over
$[s_1,s_2]\subset[0,T)$, we obtain
\begin{equation}\label{eq:app-mollified}
 P^n_{s_2,T}\varphi(x)-P^n_{s_1,T}\varphi(x)
 =-\int_{s_1}^{s_2}\mathcal A_r^nP^n_{r,T}\varphi(x)\,\dif r.
\end{equation}

\emph{Step 2.}
To pass to the limit in \eqref{eq:app-mollified}, it suffices to prove,
for every compact set $K$,
\begin{equation}\label{eq:app-approximation-limits}
 P^n_{r,T}\varphi\longrightarrow P_{r,T}\varphi\ \text{in }C^2(K),\quad r<T,
 \qquad
 \sup_{n\geq1,\,r\in[s_1,s_2]}
 \|\mathcal A_r^nP^n_{r,T}\varphi\|_{C(K)}\leq C\|\varphi\|_{L^\infty_p(\mathbb R^d)}.
\end{equation}
Indeed, \eqref{eq:app-approximation-limits} and
\eqref{eq:app-coeff-limit} imply
\[
 \mathcal A_r^nP^n_{r,T}\varphi(x)
 \longrightarrow\mathcal A_rP_{r,T}\varphi(x),\qquad r\in[s_1,s_2].
\]
By \eqref{eq:app-mollified} and the dominated convergence theorem,
we then obtain
\[
 P_{s_2,T}\varphi(x)-P_{s_1,T}\varphi(x)
 =-\lim_{n\to\infty}\int_{s_1}^{s_2}\mathcal A_r^nP^n_{r,T}\varphi(x)\,\dif r
 =-\int_{s_1}^{s_2}\mathcal A_rP_{r,T}\varphi(x)\,\dif r.
\]

We now verify \eqref{eq:app-approximation-limits}.
Let $X^{n,s,x}$ denote the diffusion with coefficients $(b_n,\sigma_n)$.
By \cite[Section~3.4]{MPZ21}, we have
\[
 P^n_{s,T}\psi(x)\longrightarrow P_{s,T}\psi(x),
 \qquad \psi\in C_c^\infty(\mathbb R^d).
\]
By \hyperlink{app-reg-bounds}{(R1)} and
Lemma~\ref{lem:finite-time-moments}, we have
\[
 \sup_n\mathbb P\bigl(|X_T^{n,s,x}|>R\bigr)
 \leq C_{m,T-s}R^{-m}V_m(x)\longrightarrow0,
 \qquad m>0.
\]
Thus the laws of $X_T^{n,s,x}$ are tight on $\mathbb R^d$.
Since $C_c^\infty(\mathbb R^d)$ determines probability measures,
the preceding convergence identifies every weak limit as the law of
$X_T^{s,x}$. Consequently, we have
\[
 \mathcal L(X_T^{n,s,x})\Longrightarrow\mathcal L(X_T^{s,x}),
 \qquad
 P^n_{s,T}\psi(x)\longrightarrow P_{s,T}\psi(x),
 \quad\psi\in C_b(\mathbb R^d).
\]
For $\varphi\in C(\mathbb R^d)\cap L^\infty_p(\mathbb R^d)$, by
\hyperlink{app-reg-bounds}{(R1)} and
Lemma~\ref{lem:finite-time-moments}, we have
\[
 \sup_n\mathbb E\!\left[|\varphi(X_T^{n,s,x})|^2\right]
 \leq\|\varphi\|_{L^\infty_p(\mathbb R^d)}^2
       \sup_n\mathbb E\!\left[V_{2p}(X_T^{n,s,x})\right]<\infty.
\]
Applying the convergence for $C_b(\mathbb R^d)$ functions to the clipped
functions $(-M)\vee(\varphi\wedge M)$ and then letting $M\to\infty$
by uniform integrability, we obtain
\[
 P^n_{s,T}\varphi(x)\longrightarrow P_{s,T}\varphi(x),
 \qquad \varphi\in C(\mathbb R^d)\cap L^\infty_p(\mathbb R^d).
\]
Fix $\varepsilon\in(0,T)$ and a compact set $K$.
By \hyperlink{app-reg-bounds}{(R1)}, the estimates in
\eqref{eq:c3-local-semigroup} and \eqref{eq:c3-rough-derivatives}
hold uniformly for the regularized coefficients, and we have
\begin{equation}\label{eq:app-uniform-c2}
 \sup_{n\geq1,\,0\leq s\leq T-\varepsilon}
 \|P^n_{s,T}\varphi\|_{C^2(K)}
 \leq C_{\varepsilon,T,K,p}\|\varphi\|_{L^\infty_p(\mathbb R^d)}.
\end{equation}
By \cite[Lemma~A.1(C1)--(C2)]{MPZ21} and
$|\varphi(y)|\leq\|\varphi\|_{L^\infty_p(\mathbb R^d)}V_p(y)$, we obtain, for
$j=0,1,2$, $0<\zeta<\gamma$ and $|x-z|\leq1$,
\begin{equation}\label{eq:app-uniform-holder}
 \sup_{n\geq1,\,0\leq s\leq T-\varepsilon}
 |D^jP^n_{s,T}\varphi(x)-D^jP^n_{s,T}\varphi(z)|
 \leq C_{\varepsilon,T,K,p,\zeta}\|\varphi\|_{L^\infty_p(\mathbb R^d)}|x-z|^\zeta,
 \quad x,z\in K.
\end{equation}
By the Arzel\`a--Ascoli theorem, we have
\[
 P^n_{r,T}\varphi\longrightarrow P_{r,T}\varphi
 \quad\text{in }C^2(K),\qquad r<T.
\]
For the second assertion in \eqref{eq:app-approximation-limits}, the
local coefficient bounds give, with $\varepsilon=T-s_2>0$,
\[
 \sup_{n\geq1,\,r\in[s_1,s_2]}
 \|\mathcal A_r^nP^n_{r,T}\varphi\|_{C(K)}
 \leq C_K\sup_{n\geq1,\,r\in[s_1,s_2]}
                  \|P^n_{r,T}\varphi\|_{C^2(K)}
 \leq C_{\varepsilon,T,K,p}\|\varphi\|_{L^\infty_p(\mathbb R^d)}.
\]
This proves \eqref{eq:app-approximation-limits} and hence
\eqref{eq:app-backward-integral}.
\par

\emph{Step 3.}
Fix $\varphi\in C(\mathbb R^d)\cap L^\infty_p(\mathbb R^d)$,
$\varepsilon\in(0,T)$ and $R>0$. The local coefficient bounds and
\eqref{eq:app-approximation-limits}--\eqref{eq:app-uniform-c2} yield
\[
 \sup_{0\leq r\leq T-\varepsilon}
 \|\mathcal A_rP_{r,T}\varphi\|_{C(\overline B_{R+1})}
 \leq C_R\sup_{0\leq r\leq T-\varepsilon}
 \|P_{r,T}\varphi\|_{C^2(\overline B_{R+1})}
 \leq C_{\varepsilon,R,T,p}\|\varphi\|_{L^\infty_p(\mathbb R^d)}.
\]
By \eqref{eq:app-backward-integral}, we therefore have, for
$0\leq s_1\leq s_2\leq T-\varepsilon$,
\begin{equation}\label{eq:app-time-increment}
 \|P_{s_2,T}\varphi-P_{s_1,T}\varphi\|_{C(\overline B_{R+1})}
 \leq\int_{s_1}^{s_2}\|\mathcal A_rP_{r,T}\varphi\|_{C(\overline B_{R+1})}\,\dif r
 \leq C_{\varepsilon,R,T,p}\|\varphi\|_{L^\infty_p(\mathbb R^d)}(s_2-s_1).
\end{equation}
By \eqref{eq:app-approximation-limits}, letting
$n\to\infty$ in \eqref{eq:app-uniform-c2}--\eqref{eq:app-uniform-holder}
gives, for $0<\zeta<\gamma$,
\[
 \sup_{0\leq r\leq T-\varepsilon}
 \|P_{r,T}\varphi\|_{C^{2+\zeta}(\overline B_{R+1})}
 \leq C_{\varepsilon,R,T,p,\zeta}\|\varphi\|_{L^\infty_p(\mathbb R^d)}.
\]
By the Arzel\`a--Ascoli theorem,
for any $r_\ell\in[0,T-\varepsilon]$ there exist a subsequence $(r_{\ell_k})$
and $f\in C^2(\overline B_R)$ such that
\[
 \max_{0\leq j\leq2}
 \|D^jP_{r_{\ell_k},T}\varphi-D^jf\|_{C(\overline B_R)}
 \longrightarrow0.
\]
The fundamental theorem of calculus on $B_{R+1}$ identifies
the limits as derivatives of the limiting function.
Let $s_\ell\to s$ in $[0,T-\varepsilon]$. Every subsequence of $P_{s_\ell,T}\varphi$
has a further subsequence converging in $C^2(\overline B_R)$.
By \eqref{eq:app-time-increment},
$\|P_{s_\ell,T}\varphi-P_{s,T}\varphi\|_{C(\overline B_R)}\to0$,
so each $C^2$ limit is $P_{s,T}\varphi$. The full sequence therefore satisfies
\[
 \|P_{s_\ell,T}\varphi-P_{s,T}\varphi\|_{C^2(\overline B_R)}
 \longrightarrow0,\qquad s_\ell,s\in[0,T-\varepsilon].
\]
Since $R>0$ and $\varepsilon\in(0,T)$ are arbitrary,
\[
 P_{\cdot,T}\varphi\in C\bigl([0,T);C^2_{\mathrm{loc}}(\mathbb R^d)\bigr).
\]
To prove convergence at $T$, let $0\leq\chi_R\leq1$
be smooth, equal to one on $B_R$ and zero outside $B_{2R}$. For every compact $K\subset\mathbb R^d$ and $m>0$,
Lemma~\ref{lem:finite-time-moments} gives
\[
 \sup_{0\leq s\leq T}\sup_{x\in K}
 P_{s,T}|(1-\chi_R)\varphi|(x)
 \leq C_{T,K,p,m}R^{-m}\|\varphi\|_{L^\infty_p(\mathbb R^d)}.
\]
For fixed $R$, set $f_R=\chi_R\varphi$ and let
$\omega_R(\delta):=\sup_{|x-y|\leq\delta}|f_R(x)-f_R(y)|$.
Since $f_R$ is continuous with compact support,
$\omega_R(\delta)\to0$ as $\delta\downarrow0$. By
Lemma~\ref{lem:finite-time-moments},
\hyperref[HG]{$(\mathbf H^\sigma_\gamma)$} and
\hyperref[HB]{$(\mathbf H^b_\gamma)$}, we have
\[
 \sup_{x\in K}\mathbb E\!\left[|X_T^{s,x}-x|^2\right]
 \leq C_{T,K}(T-s),\qquad 0<T-s\leq1.
\]
On $\{|X_T^{s,x}-x|\leq\delta\}$, the difference
$|f_R(X_T^{s,x})-f_R(x)|$ is at most $\omega_R(\delta)$;
on its complement, it is at most $2\|f_R\|_{L^\infty(\mathbb R^d)}$.
Taking expectations and applying Markov's inequality, we obtain
\[
 \|P_{s,T}f_R-f_R\|_{C(K)}
 \leq\omega_R(\delta)+2C_{T,K}\|f_R\|_{L^\infty(\mathbb R^d)}\delta^{-2}(T-s).
\]
First let $s\uparrow T$ and then $\delta\downarrow0$ to obtain convergence
for $f_R$. For $K\subset B_R$, we have $f_R=\varphi$ on $K$;
the cutoff estimate therefore gives
\[
 \limsup_{s\uparrow T}\|P_{s,T}\varphi-\varphi\|_{C(K)}
 \leq C_{T,K,p,m}R^{-m}\|\varphi\|_{L^\infty_p(\mathbb R^d)}
 \longrightarrow0\qquad(R\to\infty).
\]

(iii) It suffices to consider $\alpha\in(0,1)$.
Fix $s\geq0$, $0<h\leq1$ and $0<|v|\leq1$.
Applying \eqref{eq:app-forward-integral}--\eqref{eq:app-backward-integral}
after time mollification on compact subintervals of $(0,h)$ and
localization as in (i), and passing to the limit by
\eqref{eq:c3-local-semigroup} and \eqref{PES4}, we obtain
\begin{equation}\label{eq:app-commutator-time}
\frac{\dif}{\dif r}\big[P_{s,s+r}(\delta_vP_{s+r,s+h}\phi)(x)\big]
=P_{s,s+r}[\mathcal A_{s+r},\delta_v]P_{s+r,s+h}\phi(x)
\end{equation}
in distributions on $(0,h)$.
By \hyperref[HG]{$(\mathbf H^\sigma_\gamma)$} and
\hyperref[HB]{$(\mathbf H^b_\gamma)$}, we have
\[
\sup_{t\geq0}\left(\|\delta_vb(t,\cdot)\|_{L^\infty(\mathbb R^d)}
+\|\delta_v(\sigma\sigma^*)(t,\cdot)\|_{L^\infty(\mathbb R^d)}\right)
\lesssim |v|^\gamma,\qquad 0<|v|\leq1.
\]
By \eqref{eq:c1}, \eqref{PES4} and
\eqref{eq:c3-local-semigroup}, we obtain
\[
\int_0^h\big\|P_{s,s+r}\big|[\mathcal A_{s+r},\delta_v]
P_{s+r,s+h}\phi\big|\big\|_{L^\infty_p(\mathbb R^d)}\,\dif r
\lesssim |v|^\gamma h^{\alpha/2}\|\phi\|_{\mathbf C_p^\alpha(\mathbb R^d)}.
\]
By \eqref{eq:app-commutator-time}, for each $x$ the continuous map
$r\mapsto P_{s,s+r}(\delta_vP_{s+r,s+h}\phi)(x)$ has an integrable
distributional derivative and is locally absolutely continuous.
For $0<\varepsilon<h/2$, we have
\[
\int_\varepsilon^{h-\varepsilon}
P_{s,s+r}[\mathcal A_{s+r},\delta_v]P_{s+r,s+h}\phi\,\dif r
=\big[P_{s,s+r}(\delta_vP_{s+r,s+h}\phi)\big]_{r=\varepsilon}^{r=h-\varepsilon}
\longrightarrow -[\delta_v,P_{s,s+h}]\phi.
\]
By (ii), \eqref{eq:c3-local-semigroup} and Lemma~\ref{lem:finite-time-moments},
taking $\varepsilon\downarrow0$, we have \eqref{eq:c}.
\end{proof}

\section*{Acknowledgements}
 The research of Peng Chen is supported by the National NSF of China
(No. 12301176) and the International (Regional) Cooperation and Exchange Program of the National NSF of China
under the NSFC-RS Joint Program (W2521122). The research of Xiaobin Sun is supported by the National NSF of China (Nos. 12271219 and 12671173). The research of Xiaolong Zhang is supported by the National NSF of China (No. 12401172). The research of Yingchao Xie is supported by the National NSF of China (No. 12471139) and the Priority Academic Program Development of Jiangsu Higher Education Institutions.

\section*{Declaration of generative AI Use}
This work was initiated in October 2025, with its main ideas and mathematical approach developed by the authors.
During the preparation of the manuscript, ChatGPT (OpenAI) was employed as an auxiliary tool for language refinement, reference and notation checks, identifying potential issues in the proofs, and numerical implementation.
%The authors also used OpenAI Codex to adapt the manuscript to the journal's \LaTeX{} template, format the references and check the typeset document.
The authors are fully responsible for the theoretical developments, numerical results, and final manuscript.

\setlength{\bibsep}{1pt plus .2pt minus .2pt}
\renewcommand{\bibfont}{\fontsize{8.5}{10}\selectfont\raggedright}

\end{document}